\documentclass[11pt,a4paper]{article}
\usepackage[margin=26mm,top=24mm,bottom=25mm]{geometry}
\usepackage[T1]{fontenc}
\usepackage{lmodern,microtype,amsmath,amssymb,amsthm,booktabs,tabularx,array,tikz}
\usetikzlibrary{arrows.meta,positioning,calc}
\usepackage{float}
\usepackage{hyperref}
\definecolor{inkblue}{RGB}{26,69,101}
\definecolor{treered}{RGB}{145,61,38}
\definecolor{softteal}{RGB}{29,99,93}
\hypersetup{colorlinks=true,linkcolor=inkblue,citecolor=softteal,urlcolor=inkblue,
 pdftitle={Rota's basis conjecture in dimension and characteristic p},pdfauthor={Eren Ercan},bookmarksnumbered=true,bookmarksdepth=2}
\newtheorem{theorem}{Theorem}
\newtheorem{mainthm}{Theorem}
\newtheorem{lemma}[theorem]{Lemma}
\newtheorem{corollary}[theorem]{Corollary}
\newtheorem{proposition}[theorem]{Proposition}
\newcommand{\sgn}{\operatorname{sgn}}
\newcommand{\tr}{\operatorname{tr}}
\newcommand{\End}{\operatorname{End}}
\newcommand{\eps}{\varepsilon}
\title{Rota's basis conjecture in dimension and characteristic $p$}
\author{Eren Ercan}
\date{}
\begin{document}
\maketitle

\begin{abstract}
We prove Rota's basis conjecture in dimension $p$ over every field of characteristic $p$. Given $p-1$ bases with one marked vector each and distinct prescribed columns, a single placement respects the marks and accepts every last basis over every extension field. In rank $n\ge2$, independent column normals ensure completion in every rank-preserving matroid extension after adjoining at most $n-2$ projective points. This bound is sharp over every infinite field.

Let $q$ be the first prime above the rank $r$. In characteristic zero or $q$, fixed incidence graphs give online rainbow partitions of vector bases at every width $m\ge q-1$. The gcd of signed $1$-factorization counts on connected simple $r$-regular bipartite graphs stabilizes with width. For $m>(r-1)^2$, a prime $\ell$ divides it exactly when $r\ge2\ell-1$, and $\ell^2$ divides it exactly when $r\ge3\ell-2$ or $(\ell,r)=(2,3)$. The Gram content of an integral Specht lattice is bounded in terms of its height alone.

With rank queries alone, $\lfloor n/2\rfloor+1$ whole rows are optimal in every odd rank $n$ and through rank thirteen. For regular matroids, at least $s-1$ rows can be placed, where $s$ is the largest prime at most $n+1$. If the counts of even and odd Latin squares of order $n$ differ, a regular prefix of $n-1$ bases can be placed online to accept every last basis in every characteristic-zero representable extension of the same rank. In arbitrary matroids, $n-1$ bases adapted to a common flag with rank increments one or two can be placed online to accept every last basis in every rank-preserving extension.
\end{abstract}

\section{Introduction}\label{sec:intro}

Arrange $n$ bases of a rank-$n$ matroid as the rows of a square. Rota's basis conjecture asks whether each row can be permuted so that the columns are also bases~\cite{HR}. Such a column is called \emph{rainbow} because it uses one element from each row. Suppose we have seen only the first $n-1$ bases. Can we place them once, before learning anything about the last basis?

\begin{mainthm}[A universal last basis in prime characteristic]\label{th:hidden}
Let $p$ be prime and let $V$ have dimension $p$ over a field $K$ of characteristic $p$. Given $p-1$ labelled bases, prescribe one entry in each of any number of these rows, in distinct output columns. The rows admit a placement respecting every prescription in which the $p$ columns span hyperplanes with linearly independent normals. Every last basis, over $K$ or any extension field, can be matched to these columns to give $p$ transversal bases.
\end{mainthm}

The normals measure how much of an unknown basis the columns can accept. Write them as the rows of $H$, and write the last basis as the columns of $B$. An entry $(HB)_{cj}$ is nonzero precisely when vector $j$ can complete column $c$. If $\nu(A)$ denotes the largest number of nonzero entries of $A$ in distinct rows and columns, then
\[
             \min_{B\in\mathrm{GL}_p(K)}\nu(HB)=\operatorname{rank} H.
\]
Indeed, a nonzero minor of order $\operatorname{rank}H$ gives that many matches for every $B$. A basis containing a basis of $\ker H$ attains equality. The matroid form, Proposition~\ref{prop:last-basis-deficiency}, measures the same loss by ranks of intersections of column flats. Thus the task in Theorem~\ref{th:hidden} is to make $H$ invertible. Section~\ref{sec:core-identity} does this by computing a signed sum over the placements that respect the marks.

\begin{samepage}For spanning trees the conclusion has a concrete form. Given $p-1$ trees on $p+1$ vertices, send one marked edge of each to a different prescribed column. The other edges can be distributed so that the columns are two-component forests. The edges of every last spanning tree on those vertices can then be matched bijectively to the cuts, each edge crossing its assigned cut (Section~\ref{sec:trees-prescribed}).\par\end{samepage}

The $p-1$ prescriptions are sharp even for coordinate bases. Prescribing $e_1$ in cells $(i,i)$ for $i<p$ forces the last $e_1$ into column $p$. Prescribing $e_2$ in $(p,p)$ then prevents completion. For coordinate bases the underlying problem is Latin-square completion, where the Evans theorem permits $n-1$ consistently filled cells in arbitrary positions~\cite{AH,Sm}.

\paragraph{Bases placed on arrival.} At width $m$, each of $m$ input bases contains $r$ vectors and each of $m$ output columns must receive a rainbow basis. Choose a simple $r$-regular bipartite graph before play. Its edges specify the columns available to each row. The player assigns the $r$ vectors as soon as their row arrives, and later inputs may depend on that assignment.

\begin{mainthm}[Online rainbow partitions at the next-prime bound]\label{th:allranks-front}
Let $r\ge1$, let $q$ be the least prime greater than $r$, and let $m\ge q-1$. There exists an incidence graph on $m$ inputs and $m$ outputs on which every sequence of bases of a rank-$r$ space in characteristic zero or $q$ has an online rainbow partition. The entire first assignment may be prescribed. More strongly, every simple $(q-1)$-regular bipartite graph on these vertex classes contains such an incidence graph. If $r$ itself is prime, an incidence graph also exists at every width $m>r$ in characteristic zero or $r$.
\end{mainthm}

An unordered decomposition of an ordered bipartite graph $D$ into perfect matchings has a sign, the product of the signs of its matching permutations. Let $U(D)$ be the sum of these signs. Whenever $U(D)$ is nonzero in the ground field, a signed determinant expansion gives an online strategy on $D$. The next theorem determines which characteristics this argument can reach. Throughout, width $m$ means $m$ vertices in each class of a bipartite graph.

\begin{mainthm}[Prime and prime-square divisors of signed factorizations]\label{th:common-primes}
For each $r\ge2$ there is a positive integer $g_r$ such that for every sufficiently large $m$,
\[
 g_r(m)=\gcd\bigl\{|U(D)|:D\text{ connected, simple, $r$-regular of width }m\bigr\}=g_r.
\]
For every $m>(r-1)^2$ and every prime $\ell$,
\[
 \begin{aligned}
    \ell   \mid g_r(m)&\iff r\ge 2\ell-1,\\
    \ell^2 \mid g_r(m)&\iff r\ge 3\ell-2\quad\text{or}\quad (\ell,r)=(2,3).
 \end{aligned}
\]
Each forced prime or prime square divides $U(D)$ at every feasible width, including for disconnected graphs. If $r\le 2\ell-2$, there is also a connected witness with $\ell\nmid U(D)$ at width $\ell^2$.

\end{mainthm}

For example, every signed count of a simple cubic bipartite graph is divisible by four; for the prime three the first threshold is degree five and the second is degree seven. At degrees five and six there is a graph whose count is divisible by three exactly once at each width $m>(r-1)^2$. Juenemann's theorem on coefficients of determinant powers gives the forced prime divisors~\cite[Theorem~2.4]{JuenemannDiv}. The converse requires graphs that attain the bounds.

\begin{mainthm}[Whole rows determined by rank queries]\label{th:oracle-half}
Let $K(n)$ be the largest number of successive bases of a rank-$n$ matroid that can always be placed as whole rows with all columns independent, when only the rank function on the entries disclosed so far is given. Then
\[
        \left\lceil\frac n2\right\rceil\le K(n)\le\left\lfloor\frac n2\right\rfloor+1.
\]
Thus $K(2m+1)=m+1$ for all $m\ge0$. In even ranks $2,4,6,8,10,12$ the upper value is attained.
\end{mainthm}

\par\medskip\noindent\begin{minipage}{\linewidth}
\begingroup
\setcounter{tocdepth}{1}
\small
\makeatletter
\renewcommand*\l@section{\@dottedtocline{1}{0em}{2.1em}}
\makeatother
\pdfbookmark[1]{Contents}{front-contents}\tableofcontents
\endgroup
\end{minipage}\par\smallskip

\begin{table}[H]
\pdfbookmark[1]{Table of results}{front-results}
\centering\small
\caption{Table of results. The letters refer to Theorems A through D.}\label{tab:results}
\renewcommand{\arraystretch}{1.14}
\begin{tabularx}{\linewidth}{@{}>{\raggedright\arraybackslash}p{.225\linewidth} >{\raggedright\arraybackslash}X >{\raggedleft\arraybackslash}p{.117\linewidth}@{}}
\toprule
Input or invariant & Conclusion & Proofs\\
\midrule
Marked bases in characteristic $p$ & One placement accepts every last basis. After $k$ last-row vectors arrive, the nonzero maximal minors of their pairing matrix count the necessary partial assignments. & \hyperref[thm:prime-identity]{A}, \ref{th:last-stream}\\
Vector bases on arrival & In characteristic zero or $q$, all widths $m\ge q-1$ work for the next prime $q>r$. Alon--Tarsi nonvanishing in order $n-1$ gives $n-1$ whole rows in dimension $n$. & \hyperref[thm:online-surplus]{B}, \ref{th:whole-prefix}\\
Signed factorizations & The gcd stabilizes, with sharp cutoffs for prime and prime-square divisibility. Its values in degrees $3,4,5$ are $4,8,384$. Specht Gram content is bounded at fixed height. & \hyperref[th:stable-content]{C}, \ref{cor:bounded-specht}, App.~\ref{sec:low-degree}\\
Matroid rank queries & $K(2m+1)=m+1$. In every even rank a paving restriction on the first $\lceil n/4\rceil$ rows guarantees the upper value. The Alon--Tarsi condition gives all rows for regular matroids. & \hyperref[sec:rank-oracle]{D}, \ref{cor:even-connected-prefix}, \ref{cor:regular-online}\\
Bases adapted to a flag & Increments at most two allow any balanced grade schedule and an unrestricted last basis in every rank-preserving extension. In characteristic zero, increments one less than a prime permit an unrestricted tail. & \ref{th:small-grades}, \ref{th:coarse-flag}\\
Normal bases and repeated bases & In Galois degree $p^e$ and characteristic $p$, the first $p^e-1$ normal bases can be placed on arrival. Over $\mathbb R$, any independent placement of $n-2$ projectively equal bases leaves two unrestricted rows. & \ref{th:orbit-regular}, \ref{th:two-final-fourier}\\
Spanning trees on arrival & Bollen's test is sufficient online through five vertices and with foreknowledge through six. On $5b+1$ vertices, one penultimate tree can require $5^b$ placements. & \ref{th:graphic-persistence}, \ref{th:graphic-offline-six}, \ref{th:graphic-product}\\
Representations and valuations & With independent normals, $n-2$ projective points ensure completion in every matroid extension, sharply. For lattice bases the optimal complex volume denominator is $p^{p/2}$. & \ref{th:extension}, \ref{cor:lattice-volume}\\
\bottomrule
\end{tabularx}
\end{table}

\paragraph{What the rank function determines.} Bollen and Draisma posed the question of Theorem~\ref{th:oracle-half} for bases disclosed through their growing matroid restriction~\cite[Problem~5.1]{BD}. Pebody obtained $k+1$ rows in rank $3k$ and the upper bound in Theorem~\ref{th:oracle-half}~\cite{Pebody}. For the lower bound we keep pairs of columns whose joint ranks are large enough to split the next basis by matroid union. A uniform restriction with a real-representable continuation gives the upper bound. In every even rank $n$, the player can guarantee the upper value if the first $\lceil n/4\rceil$ rows form a paving restriction on their labelled occurrences, with all later bases unrestricted (Corollary~\ref{cor:even-connected-prefix}). For regular matroids, compatible rational representations recover the vector strategy from ranks alone. In particular the whole square can be played online whenever $E_n\ne O_n$, where $E_n$ and $O_n$ count even and odd Latin squares (Corollary~\ref{cor:regular-online}).

\paragraph{A common flag.}
Suppose the first $n-1$ bases are adapted to a fixed flag, meaning that each meets every flat of the flag in a basis. If the rank increments of the flag are one or two, those bases can be placed on arrival with prescribed grades. Every last basis in every rank-preserving matroid extension then completes the same square (Theorem~\ref{th:small-grades}). Each necessary rank drop has a witness in the original matroid. More generally, when the column closures are modular hyperplanes, the number of guaranteed matches for a partial last row survives every rank-preserving extension (Proposition~\ref{prop:last-basis-deficiency}). For vector spaces in characteristic zero, if each flag increment $d_j$ is one less than a prime, as many as $\min_j d_j$ later bases may be arbitrary (Theorem~\ref{th:coarse-flag}).

\paragraph{Relation to earlier work.}
Onn's colourful determinant identity connects Rota's question to signed enumeration of Latin squares~\cite{Onn}. Glynn and Drisko give the classical even-dimensional families $p-1$ and $p+1$ under their respective field hypotheses~\cite{Glynn,DriskoPlus}. In odd dimension Aharoni and Kotlar deduced $n-1$ disjoint real transversal bases from a signed enumeration conjecture~\cite{AK}. Aharoni and Loebl proved this conclusion unconditionally in odd prime dimension and obtained all $p$ bases under additional sign conditions~\cite[Theorems 1.4 and 1.5]{AL}. For arbitrary matroids Montgomery and Sauermann proved that $n$ given bases have $(1-o(1))n$ disjoint transversal bases~\cite{MS}. Maezawa and Yazawa proved the graphic square for spanning stars in every rank~\cite{MY}.

In the proof of Theorem~\ref{th:hidden}, exchanging two unmarked rows reverses the sign in odd dimension. Fixing the $p-1$ indicated entries removes that symmetry. The surviving contraction is a scalar times a product of traces, and Drisko's prime-order Latin-square congruence determines the scalar~\cite{Drisko}. For rectangular tables, Proposition~\ref{prop:zappa-widths} gives a graph-theoretic equivalent of Zappa's extended Alon--Tarsi conjecture. If it holds, every complex rank $r$ admits every width $m\ge r$, with precisely the odd squares $m=r\ge3$ excluded. Bollen's proposed test for winning spanning-tree positions~\cite[Conjecture~5.9]{Bollen} leads to a different order of choice: the same penultimate tree may require different placements against different last trees.

\section{The signed identity and the last basis}
\label{sec:core-identity}

Write $[n]=\{1,\ldots,n\}$ and let $S_n$ be its symmetric group.
Let $A_i=(v_{i1},\ldots,v_{in})$ be $n$ matrices of order $n$, with the
vectors as columns, and put $D=\prod_{i=1}^n\det A_i$. Index a
placement by permutations $\sigma_i\in S_n$, so that row $i$ puts
$v_{i,\sigma_i(c)}$ in column $c$. After renumbering the rows and
columns, a full set of prescriptions takes the form $\sigma_i(i)=a_i$
for $i<n$. Thus $a=(a_1,\ldots,a_{n-1})\in[n]^{n-1}$ specifies the
label in each marked position. Define the integral polynomial
\begin{equation}\label{eq:prescribed-polynomial}
 P_a(A)=\!
 \sum_{\substack{\sigma_1,\ldots,\sigma_n\in S_n\\
                   \sigma_i(i)=a_i\ (i<n)}}
 \left(\prod_{i=1}^n\sgn\sigma_i\right)
 \prod_{c=1}^n
 \det\bigl(v_{1,\sigma_1(c)},\ldots,v_{n,\sigma_n(c)}\bigr).
\end{equation}

\begin{theorem}[Prescribed determinant identity]\label{thm:prime-identity}
If $n=p$ is an odd prime, then for every $a\in[p]^{p-1}$,
\begin{equation}\label{eq:main-identity}
 P_a(A)=(-1)^{(p+1)/2}\prod_{i=1}^p\det A_i
 \qquad\text{in }\mathbb F_p[\text{entries of } A_1,\ldots,A_p].
\end{equation}
\end{theorem}

\begin{proof}[Proof of Theorem~\ref{th:hidden} from the identity]
Complete any missing prescriptions by choosing a label in each
remaining early row and assigning these labels to distinct unused
columns. For a placement $\sigma=(\sigma_1,\ldots,\sigma_{p-1})$
respecting the resulting prescriptions, let $h_c$ be its cofactor
in column $c$,
\[
 h_c(x)=\det\bigl(v_{1,\sigma_1(c)},\ldots,
                     v_{p-1,\sigma_{p-1}(c)},x\bigr).
\]
Write $H_\sigma$ for the matrix with rows $h_c$ in the coordinate
dual basis. For any last basis with matrix $B$,
\[
 \sum_{\tau\in S_p}\sgn(\tau)\prod_{c=1}^p h_c(B e_{\tau(c)})
    =\det(H_\sigma B)=\det H_\sigma\det B.
\]
Thus the entire dependence on the last basis is the factor $\det B$.
Set $B=I$ in \eqref{eq:main-identity} to obtain
\begin{equation}\label{eq:cofactor-sum}
 \sum_{\substack{\sigma_1,\ldots,\sigma_{p-1}\in S_p\\
                 \sigma_i(i)=a_i\ (i<p)}}
       \left(\prod_{i<p}\sgn\sigma_i\right)\det H_\sigma
  =(-1)^{(p+1)/2}\prod_{i<p}\det A_i .
\end{equation}
Since the right side is nonzero, some permitted placement has $\det H_\sigma\ne0$.
Fix that placement. For every last basis $B$, also after extending scalars,
a nonzero permutation term of $\det(H_\sigma B)$ completes all columns.

For $p=2$, either permitted ordering of the first basis works:
$y\mapsto\det(y,\cdot)$ carries that basis to a basis of the dual plane.
\end{proof}

\paragraph{Local rings.}
The same conclusion holds over a commutative local ring of residue
characteristic $p$. The field theorem chooses a placement modulo the
maximal ideal. Its cofactor determinant lifts to a unit, so for every
last basis $\det(H_\sigma B)$ is a unit. Some permutation term is
therefore a unit, and every column in that term is a basis.

\subsection{Reconstruction from a missing diagonal position}
\label{sec:core-reconstruction}

We prove Theorem~\ref{thm:prime-identity} by allowing an arbitrary
linear map at each diagonal position. A rank-one projection will
impose the mark and the identity map will leave the position free.

For the coordinate basis of $E=\mathbb Z^n$, let
\[
 \Omega=\sum_{\pi\in S_n}\sgn(\pi)\,
      e_{\pi(1)}\otimes\cdots\otimes e_{\pi(n)}.
\]
Place a copy of $\Omega$ in each row, with its factors ordered by
column. Apply $X_i\in\End(E)$ to the factor in position $(i,i)$.
Apply the determinant to each column, taking its vectors in row order,
and multiply the column determinants. This defines a multilinear form
$F_n(X_1,\ldots,X_n)$ with integer coefficients. Put
\[
 G_n(X_1,\ldots,X_{n-1})=F_n(X_1,\ldots,X_{n-1},I).
\]
Simultaneously permuting row and column indices by $\pi$ permutes
the arguments of $F_n$. Reordering all the row factors contributes
$(\sgn\pi)^n$, and reordering the vectors in all the column
determinants contributes the same sign. Hence $F_n$ is symmetric.
It is also invariant under simultaneous conjugation $X_i\mapsto
gX_i g^{-1}$. Indeed, changing basis in every row alternator and
every column determinant gives the factors $(\det g)^{-n}$ and
$(\det g)^n$.

For invertible $A_i$ over a field, let $v_{ij}^*$ denote the basis
dual to the columns of $A_i$, and put
$Q_i=v_{i,a_i}\otimes v_{i,a_i}^*$ for $i<n$. The alternator of row
$i$ in its own basis is $A_i^{\otimes n}\Omega=(\det A_i)\Omega$.
Applying $Q_i$ in slot $i$ kills each term whose entry there has a
label other than $a_i$, and fixes every surviving term. It follows that
\begin{equation}\label{eq:core-filter}
 P_a(A)=D\,G_n(Q_1,\ldots,Q_{n-1}),\qquad \tr Q_i=1.
\end{equation}
It therefore suffices to compute $G_p$ on arbitrary endomorphisms
modulo $p$.

\begin{lemma}[Integral reconstruction from one free slot]\label{lem:integral-reconstruction}
For odd $n\ge3$, the following is an identity of multilinear forms
over $\mathbb Z$.
\begin{equation}\label{eq:integral-reconstruction}
 nF_n(X_1,\ldots,X_n)=
  \sum_{i=1}^n\tr(X_i)\,
       G_n(X_1,\ldots,\widehat X_i,\ldots,X_n).
\end{equation}
\end{lemma}
\begin{proof}
Work first over $\mathbb Q$. For $Z=\operatorname{diag}(z_1,\ldots,z_n)$ put $f(z)=F_n(Z,\ldots,Z)$ and $s=\sum_i z_i$. A placement of coordinate vectors has nonzero determinant in every column precisely when its labels form a Latin square $L$. Write $\eps(L)$ for the product of its row and column signs and $M_L(z)=(z_{L_{ij}})_{ij}$. Then
\[
 f(z)=\sum_L\eps(L)\prod_i z_{L_{ii}},
 \qquad n!\, f(z)=\sum_L\eps(L)\det M_L(z).
\]
Indeed, in the determinant expansion indexed by $\pi\in S_n$, permuting the columns of $L$ multiplies its sign by $(\sgn\pi)^n=\sgn\pi$. Thus each of the $n!$ terms, summed over $L$, contributes $f$.

Every row and column sum of $M_L$ is $s$. This gives the same invariant splitting for every Latin square:
\[
 \mathbb Q^n=\langle\mathbf1\rangle\oplus\mathbf1^\perp,
 \qquad M_L=s\oplus M_L|_{\mathbf1^\perp},
 \qquad M_L(z+c\mathbf1)=M_L(z)+c\mathbf1\mathbf1^{\mathsf T}.
\]
Consequently $f=sh$, where the quotient has the explicit form
\[
 h(z)=\frac{1}{n!}\sum_L\eps(L)
            \det\bigl(M_L(z)|_{\mathbf1^\perp}\bigr).
\]
Since $\mathbf1\mathbf1^{\mathsf T}$ kills $\mathbf1^\perp$, the quotient
is unchanged by $z\mapsto z+c\mathbf1$. Conjugation by permutation
matrices makes $h$ symmetric. Expressing it through the elementary
symmetric functions of the eigenvalues extends it to a polynomial on
matrices for which
\[
 F_n(X,\ldots,X)=\tr(X)h(X),\qquad h(X+cI)=h(X).
\]
Both identities hold on matrices diagonalizable over $\overline{\mathbb Q}$ and hence on all matrices.

Polarize $h$ over $\mathbb Q$ to a symmetric $(n-1)$-linear form
$H$. Translation invariance gives
$(n-1)H(I,X,\ldots,X)=0$ by taking the coefficient of $c$ in
$h(X+cI)$. Polarizing the remaining slots shows that $H$ vanishes
whenever one slot contains $I$. Now polarize $\tr(X)h(X)$:
\[
 nF_n(X_1,\ldots,X_n)=\sum_i\tr(X_i)H(X_1,\ldots,\widehat X_i,\ldots,X_n).
\]
Substitute $X_n=I$. The first $n-1$ summands vanish and $\tr I=n$, so $H=G_n$. The resulting identity has integer coefficients on both sides.
\end{proof}

\subsection{The surviving tensor in characteristic \texorpdfstring{$p$}{p}}
\label{sec:core-congruence}

\begin{figure}[htbp]
\centering
\begingroup
\definecolor{tracenavy}{RGB}{28,68,103}
\definecolor{traceteal}{RGB}{8,101,94}
\definecolor{traceochre}{RGB}{153,77,18}
\begin{tikzpicture}[x=1cm,y=1cm,
  head/.style={anchor=west,font=\small\bfseries,text=tracenavy},
  sub/.style={anchor=west,font=\footnotesize},
  datum/.style={font=\small},
  axislabel/.style={font=\scriptsize,text=black!67},
  ebox/.style={draw=traceteal!75,fill=traceteal!8,minimum width=.40cm,
               minimum height=.40cm,inner sep=0pt,font=\small},
  otherbox/.style={draw=black!45,fill=white,minimum width=.40cm,
               minimum height=.40cm,inner sep=0pt,font=\small}]
% For L_ij = j-i in F_5, the symbol labels name the diagonal weights.
\node[head] at (0,0) {The determinant over $\mathbb Q$};
\node[sub] at (0,-.48) {$L_{ij}=j-i$ on $\mathbb F_5$, \quad $M_{ij}=z_{L_{ij}}$};
\foreach \i in {0,...,4} {
  \node[axislabel] at (.30,{-1.30-.45*\i}) {$\i$};
  \node[axislabel] at ({.77+.45*\i},-.89) {$\i$};
  \foreach \j in {0,...,4} {
    \pgfmathtruncatemacro{\symbolindex}{mod(\j-\i+5,5)}
    \ifnum\symbolindex=0
      \fill[traceteal!17] ({.545+.45*\j},{-1.525-.45*\i}) rectangle ++(.45,.45);
    \fi
    \node[datum] at ({.77+.45*\j},{-1.30-.45*\i}) {$z_{\symbolindex}$};
  }}
\draw[black!45] (.545,-1.075) rectangle (2.795,-3.325);
\node[axislabel] at (.30,-.89) {$i\backslash j$};
\draw[->,black!60] (2.86,-1.30) -- (3.16,-1.30);
\node[sub] at (3.23,-1.30) {row sum $s$};
\draw[->,black!60] (2.57,-3.38) -- (2.57,-3.66);
\node[sub] at (2.85,-3.60) {column sum $s$};
\node[sub] at (0,-4.12) {$M\mathbf 1=s\mathbf 1,\qquad\mathbf 1^{\mathsf T}M=s\mathbf 1^{\mathsf T}$};
\node[sub] at (0,-4.56) {$M(z+c\mathbf 1)=M(z)+c\mathbf 1\mathbf 1^{\mathsf T}$};
\node[sub] at (0,-5.00) {$\det M=s\,\det(M|_{\mathbf 1^\perp})$};
\draw[black!22] (6.36,.13) -- (6.36,-5.06);
\begin{scope}[xshift=6.72cm]
\node[head] at (0,0) {The insertion map over $\mathbb F_5$};
\node[sub] at (0,-.48) {Target word in an orbit with three copies of $e$.};
\foreach \i/\q in {0/e,1/u,2/e,3/e,4/v} {
  \def\etrace{e}
  \ifx\q\etrace
    \node[ebox] at ({1.00+.55*\i},-1.12) {$\q$};
  \else
    \node[otherbox] at ({1.00+.55*\i},-1.12) {$\q$};
  \fi}
\foreach \i in {0,2,3} {
  \draw[->,traceteal,semithick] ({1.00+.55*\i},-1.76) -- ({1.00+.55*\i},-1.41);}
\node[sub] at (0,-2.10) {Each arrow is one possible insertion of $e$.};
\node[sub] at (0,-2.60) {Source copies of $e$};
\node[sub] at (0,-3.12) {Multiplicity};
\foreach \i in {0,...,4} {
  \node[datum] at ({3.35+.56*\i},-2.60) {$\i$};
  \pgfmathtruncatemacro{\coeff}{mod(\i+1,5)}
  \ifnum\i=4
     \draw[traceochre,semithick] ({3.35+.56*\i},-3.12) circle[radius=.20cm];
  \fi
  \node[datum] at ({3.35+.56*\i},-3.12) {$\coeff$};}
\draw[black!35] (0,-2.86) -- (5.90,-2.86);
\node[sub] at (0,-4.12) {$J_e(e^{\otimes4})=5e^{\otimes5}=0$};
\node[sub] at (0,-4.56) {$\ker J_e=\mathbb F_5\,e^{\otimes4}$};
\node[sub] at (0,-5.00) {$G_5=-e^{\otimes4},\qquad e=\operatorname{tr}$};
\end{scope}
\end{tikzpicture}
\endgroup
\caption{How the trace survives in dimension five. On the left, adding a constant to the five weights changes the eigenvalue on the constant line and fixes the restriction to the sum-zero hyperplane. The same splitting holds for every Latin square. Summing the signed determinants and polarizing gives~\eqref{eq:integral-reconstruction}. Its reduction modulo five says $J_e(G_5)=0$. On the right, the coefficient of the displayed word is three because deleting any marked $e$ gives a word of its source orbit. Only the orbit containing four copies of $e$ maps to zero. The array at left is also one of the $4!$ translation-fixed squares with zero diagonal. Each has positive Latin sign, giving $\lambda=4!\equiv-1$.}
\label{fig:trace-insertion}
\end{figure}
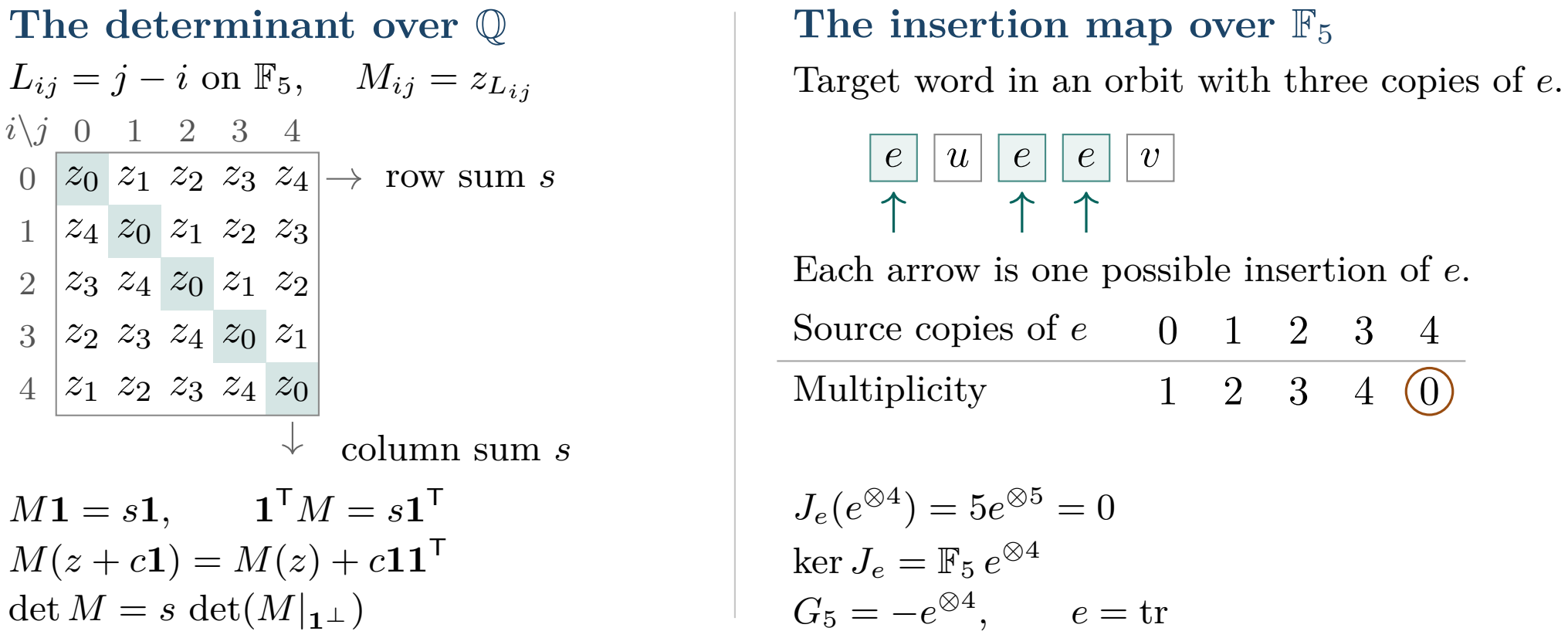

\begin{proof}[Proof of Theorem~\ref{thm:prime-identity}]
Let $W=\End(\mathbb F_p^p)^*$ and $e=\tr\in W$, which takes
value one on a coordinate rank-one projection. View the symmetric multilinear
form $G_p$ as a tensor in $(W^{\otimes(p-1)})^{S_{p-1}}$.
Reducing \eqref{eq:integral-reconstruction} modulo $p$ gives
$J_e(G_p)=0$, where $J_e$ sums the $p$ insertions of $e$:
\[
 J_e:(W^{\otimes(p-1)})^{S_{p-1}}\longrightarrow
                         (W^{\otimes p})^{S_p}.
\]
Extend $e$ to a basis of $W$. The sums over the orbits of basis
words, with each distinct word taken once, form a basis of the
invariants. A target word with $a+1$ copies of $e$ can arise by
inserting $e$ in exactly those $a+1$ positions. Deleting any of them
recovers the same source orbit. Thus insertion carries its orbit sum
to $a+1$ times the target orbit sum, and different source orbits
have disjoint images. Only $a=p-1$ has $a+1=0$ in
$\mathbb F_p$, so $\ker J_e=\mathbb F_p e^{\otimes(p-1)}$. Thus
\[
 G_p(X_1,\ldots,X_{p-1})=\lambda\prod_{i<p}\tr(X_i)
 \quad\text{over }\mathbb F_p .
\]

Figure~\ref{fig:trace-insertion} illustrates both steps for $p=5$. To compute $\lambda$, index rows, columns and symbols by $\mathbb F_p$,
and evaluate every argument at the projection onto the coordinate
labelled $0$. In each contributing Latin square the first $p-1$
diagonal entries equal $0$. Its remaining diagonal entry must also
be $0$, since every row and column contains $0$ exactly once. Hence
$\lambda$ is the signed count of Latin squares with constant diagonal
$0$. We give the prime-order orbit count of Drisko
\cite[Theorem~4]{Drisko} in the present sign convention.

Simultaneous translation $(i,j)\mapsto(i+1,j+1)$ preserves the
diagonal condition and the sign. The nonfixed orbits have size $p$.
The fixed squares are precisely $L_{ij}=f(j-i)$, with $f$ a
permutation fixing $0$. Translations in $\mathbb F_p$ have even sign.
Each row has sign $\sgn f$, and each column has sign
$(\sgn f)(-1)^{(p-1)/2}$, since negation interchanges $(p-1)/2$
pairs. Wilson's theorem now yields
\[
 \lambda=(p-1)!(-1)^{(p-1)/2}=(-1)^{(p+1)/2}\quad\text{in }\mathbb F_p.
\]
Apply \eqref{eq:core-filter} to the generic frames over the rational
function field of their entries. Each $\tr Q_i=1$, so
$P_a=(-1)^{(p+1)/2}D$. Both sides are polynomials over $\mathbb F_p$,
which proves \eqref{eq:main-identity} for arbitrary frames as well.
\end{proof}

\begin{proposition}[The number of marked cells]\label{prop:marked-cells}
In the integral $n$-by-$n$ determinant contraction for odd $n$, apply arbitrary endomorphisms at a set of marked cells and the identity elsewhere. A nonzero contraction requires at least $n-1$ marked cells. At equality they must lie in distinct rows and columns. For $n=p$ odd prime every such pattern gives a nonzero form in characteristic $p$.
\end{proposition}
\begin{proof}
Two unmarked rows carry identical alternating tensors. Exchanging them changes the sign of every column determinant and fixes the input, so the integral contraction is zero. Similarly, interchanging two unmarked columns changes the sign of each row alternator while permuting the determinant factors. With at most $n-1$ marks the only pattern that avoids both cancellations is a matching of size $n-1$. Relabel its rows and columns to identify the contraction up to sign with $G_p$, which the trace evaluation shows to be nonzero.
\end{proof}

In dimension two the two coordinate Latin squares give $G_2(E_{11})=1$. Conjugation invariance, or direct expansion on the four matrix units, gives $G_2(X)=\tr X$ over $\mathbb Z$.

\paragraph{All matrix coefficients in odd prime dimension.}
The trace evaluation also determines the signed sums with an omitted and a repeated label. Let $v_{ij}^*$ denote the dual basis in row $i$, and fix tuples $a,b\in[p]^{p-1}$. Put $Q_i^{a,b}=v_{i,b_i}\otimes v_{i,a_i}^*$. In the marked slot it selects label $a_i$ and replaces its vector by the vector with label $b_i$. The sum of these signed products is
\[
  D\,G_p(Q_1^{a,b},\ldots,Q_{p-1}^{a,b})
   =(-1)^{(p+1)/2}D\prod_{i<p}\delta_{a_i b_i}.
\]
Thus the entire matrix of signed sums is a scalar identity of order $p^{p-1}$. In particular the constrained products in~\eqref{eq:prescribed-polynomial} generate the unit ideal for invertible frames over any commutative $\mathbb F_p$-algebra. For arbitrary frames in characteristic $p$, $D$ lies in the algebra generated by the determinants using one vector from each row.

\begin{proposition}[The characteristic of the trace identity]\label{prop:trace-range}
For odd $n\ge3$ over a field, $G_n$ is a nonzero multiple of
$\tr^{\otimes(n-1)}$ precisely when the characteristic is $n$.
When $n=p^k$ for an odd prime $p$ and $k\ge2$, $G_n$ and every
prescribed polynomial $P_a$ vanish identically in characteristic $p$.
\end{proposition}
\begin{proof}
Complete $e=\tr$ to an integral basis of $\End(\mathbb Z^n)^*$. Its
 coefficient on the first diagonal matrix unit is one. In the
orbit-sum bases of the symmetric tensors, write $b$ for a coefficient
of $G_n$ on words containing $a$ copies of $e$, and $c$ for the
corresponding coefficient of $F_n$ after one further insertion of $e$.
The reconstruction formula gives
\[
          nc=(a+1)b,\qquad \frac{n}{\gcd(n,a+1)}\mid b .
\]
In particular, if $n=p^k$ and $a<n-1$, then
$p^{k-v_p(a+1)}\mid b$. Thus the only coefficient
that can survive modulo $p$ is the coefficient of $e^{\otimes(n-1)}$.

Evaluate at $n-1$ copies of $E_{11}$. The contributing Latin squares
have constant diagonal $1$. Permuting the other $n-1$ symbols acts
freely and preserves the product of the row and column signs. The
evaluation is therefore divisible by $(n-1)!$. For $k\ge2$ it vanishes
modulo $p$, which proves $G_n=0$ there. Equation~\eqref{eq:core-filter}
on generic invertible frames then gives $P_a=0$ polynomially.

Finally, $G_n(I,X_2,\ldots,X_{n-1})=0$ integrally: exchanging
the two unfiltered rows reverses the $n$ column determinants. A
nonzero trace product therefore requires $n=0$ in the field.
A prime divisor of $n$ smaller than $n$ divides $(n-1)!$, so the
evaluation at $E_{11}$ excludes it. Theorem~\ref{thm:prime-identity}
and its proof give the converse.
\end{proof}

\subsection{Revealing the last basis in parts}

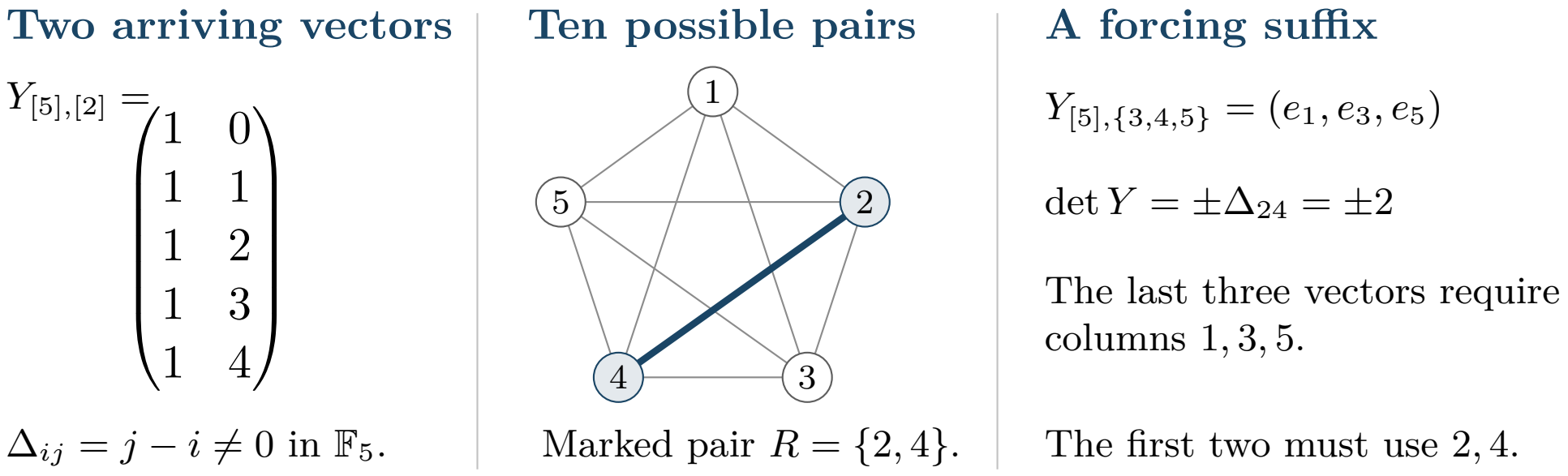
\begin{figure}[htbp]
\centering
\begin{tikzpicture}[x=1cm,y=1cm,
 shead/.style={font=\small\bfseries,text=inkblue,anchor=west},
 stext/.style={font=\footnotesize,anchor=west},
 sc/.style={circle,draw=black!63,fill=white,font=\scriptsize,inner sep=1.7pt}]
\node[shead] at (0,0) {Two arriving vectors};
\node[stext] at (0,-.6) {$Y_{[5],[2]}=$};
\node at (1.77,-1.8) {$\begin{pmatrix}1&0\\1&1\\1&2\\1&3\\1&4\end{pmatrix}$};
\node[stext] at (0,-3.42) {$\Delta_{ij}=j-i\ne0$ in $\mathbb F_5$.};
\draw[black!24] (3.98,.12)--(3.98,-3.6);
\begin{scope}[xshift=4.25cm]
\node[shead] at (0,0) {Ten possible pairs};
\coordinate (c1) at (1.65,-.52);
\coordinate (c2) at (2.89,-1.42);
\coordinate (c3) at (2.42,-2.85);
\coordinate (c4) at (.88,-2.85);
\coordinate (c5) at (.41,-1.42);
\foreach \a in {1,...,4}{\pgfmathtruncatemacro{\firstidx}{\a+1}
\foreach \b in {\firstidx,...,5}{\draw[black!45] (c\a)--(c\b);}}
\draw[inkblue,line width=1.6pt] (c2)--(c4);
\foreach \i in {1,3,5}{\node[sc] at (c\i){$\i$};}
\foreach \i in {2,4}{\node[sc,draw=inkblue,fill=inkblue!12] at (c\i){$\i$};}
\node[stext] at (.12,-3.42) {Marked pair $R=\{2,4\}$.};
\end{scope}
\draw[black!24] (8.22,.12)--(8.22,-3.6);
\begin{scope}[xshift=8.47cm]
\node[shead] at (0,0) {A forcing suffix};
\node[stext] at (0,-.68) {$Y_{[5],\{3,4,5\}}=(e_1,e_3,e_5)$};
\node[stext] at (0,-1.42) {$\det Y=\pm\Delta_{24}=\pm2$};
\node[stext] at (0,-2.17) {The last three vectors require};
\node[stext] at (0,-2.55) {columns $1,3,5$.};
\node[stext] at (0,-3.42) {The first two must use $2,4$.};
\end{scope}
\end{tikzpicture}
\caption{The Pl\"ucker coordinates of the first two columns of $Y=HB$
index the possible continuations. Force any pair by appending
the coordinate vectors on its complement to $Y$, or their preimages
under $H$ to the arriving basis. The ten edges therefore require ten
different partial assignments at this stage.}\label{fig:last-stream}
\end{figure}

\begin{theorem}[Revealing the last basis one vector at a time]\label{th:last-stream}
Fix a placement with invertible cofactor matrix $H$ in any dimension
$n$ over any field $K$. After the first $k$ vectors $b_1,\ldots,b_k$
of the last basis have arrived, $1\le k\le n$, put $Y_k=H[b_1\ \cdots\ b_k]$ and
\[
      \mathcal B(Y_k)=\{R\subseteq[n]:|R|=k,\ \det (Y_k)_{R,[k]}\ne0\}.
\]
The least number of simultaneous partial assignments that suffice for
every basis completion of this prefix is $|\mathcal B(Y_k)|$. An
assignment at each step must extend one retained at the preceding step.
One strategy attains the minimum at every step.

For two batches of sizes $k,n-k$, the least size of an advice
alphabet permitting one irrevocable assignment per batch is
$\max_{Y_k}|\mathcal B(Y_k)|$, over all rank-$k$ matrices
$Y_k\in K^{n\times k}$. The sender knows the two batches and
chooses the message before the first is placed. If $|K|\ge n-1$,
this maximum is $\binom nk$, so the two batches require precisely
$\lceil\log_2\binom nk\rceil$ bits of fixed-length advice.
\end{theorem}
\begin{proof}
Retain one matching of the first $k$ vectors to each
$R\in\mathcal B(Y_k)$. If $R'\in\mathcal B(Y_{k+1})$, expansion
in the last column has a nonzero term
\[
       \pm (Y_{k+1})_{i,k+1}\det(Y_k)_{R'\setminus\{i\},[k]}.
\]
The assignment already retained on $R'\setminus\{i\}$ extends by
sending $b_{k+1}$ to $i$. At $k=n$ the determinant is nonzero.
Conversely, fix $R\in\mathcal B(Y_k)$ and append $H^{-1}e_j$
for $j\notin R$. This completes the basis since expansion in the
coordinate columns gives $\pm\det(Y_k)_{R,[k]}$. The appended
vectors each require their own column, so the first $k$ assignments
must occupy $R$. Figure~\ref{fig:last-stream} exhibits the obstruction
at $(n,k)=(5,2)$.

For two batches, expand the full determinant by the first $k$ columns.
A nonzero term specifies a feasible $R$, whose index in the ordered
list $\mathcal B(Y_k)$ is a sufficient message. The forcing suffixes
just constructed require a distinct message for every member of this
list. To attain $\binom nk$, evaluate $1,t,\ldots,t^{k-1}$ at $n-1$
distinct field elements and take the coefficient of $t^{k-1}$ as the
final coordinate. A polynomial of degree $<k$ annihilated by any $k$ of
these functionals vanishes, by root counting. All maximal minors are
therefore nonzero.
\end{proof}

In matroid terms the alphabet is the largest number of bases of a
rank-$k$ matroid on $n$ labelled elements representable over $K$:
the rows of $Y_k$ are its representing vectors.
For $K=\mathbb F_q$ and $k=2$, write $n=a(q+1)+b$ with $0\le b<q+1$.
The maximum is
\[
 \binom n2-(q+1)\binom a2-ab.
\]
Indeed the $q+1$ projective directions split the nonzero rows into
parallel classes. A zero row can be replaced by a nonzero row, and
the number of dependent pairs is smallest when the class sizes
differ by at most one. Taking the orthogonal complement of the
column space complements the index sets of nonzero minors, giving
the same value at $k=n-2$ whenever $n-2\ge1$.

Over a valued field, choose a Laplace term of valuation at most that
of the minor at each step. The assignment retained on $R$ then has
cost at most $v(\det(Y_k)_{R,[k]})$. Thus the same strategy preserves
the bound of Theorem~\ref{th:valued} through the final arrival.

\section{Online partitions and signed factorizations}\label{sec:online-surplus}

Fix the incidence graph before the first row arrives. Each of its $m$ input vertices receives a basis of an $r$-space, and its $r$ incident edges receive the vectors of that basis. The edges at every output must receive a basis. The adversary may choose both the next input vertex and its basis after seeing all earlier placements.

\begin{theorem}[Prime rank and prescribed incidences]\label{thm:online-surplus}
Let $q$ be prime. In each of the following cases there is a fixed incidence graph on which arbitrary bases can be placed irrevocably over every field of characteristic zero or $q$. The first arriving basis may be assigned to its positions in any order.
\begin{enumerate}
\item If $r=q$ and $m>q$, the graph can be chosen so that each column uses $q$ consecutive colours in cyclic order whenever $q\nmid m$.
\item If $1\le r\le q-1$ and $m\ge q-1$, every simple $(q-1)$-regular bipartite graph $H$ on the given rows and columns contains such an $r$-regular graph. More generally, any partition of the incidences at one specified row extends to an edge partition of $H$ into regular graphs of the corresponding degrees. Each graph supports an online partition over the same fields.
\end{enumerate}
\end{theorem}

Thus in characteristic zero, for every rank $r$, the least prime $q>r$ gives a partition at \emph{every} width $m\ge q-1$. The $mr$ original occurrences are all used. Writing $\theta=0.52-c$ for the absolute computable $c>0$ in Li~\cite[Theorem~3]{LiGap}, the bound is $q-1=r+O(r^\theta)$: apply the prime-interval estimate at $x=r+2r^\theta$. The earlier theorem of Baker, Harman and Pintz~\cite{BHP} gives the numerical exponent $0.525$. In a regular matroid the same conclusions follow from a representation in the indicated prime characteristic. For spanning trees, $r$ is one less than the number of vertices.

For a simple $d$-regular graph $D$ on the two ordered vertex sets, write
\[
 U(D)=\sum_{\mathcal M}\ \prod_{M\in\mathcal M}\sgn(M),
\]
where $\mathcal M$ runs over unordered decompositions into perfect matchings and each matching is a permutation from rows to columns. Write $U(\varnothing)=1$. Fixing the names of the $d$ edges at one row labels the matchings uniquely, even in characteristics dividing $d!$.

\begin{lemma}[Online placement from a signed count]\label{lem:rooted-board}
If $U(D)\ne0$ in $K$, arbitrary bases in dimension $d$ can be placed online on $D$ over $K$, with any prescribed assignment of the first arriving basis.
\end{lemma}
\begin{proof}
Fix local orders at the vertices and the assignment at the first row. Multiply the $m$ column determinants and sum over placements at the other rows, weighting each by the product of the row permutation signs. Alternation gives $C(B_1)\prod_{i>1}\det B_i$, where $B_i$ is the matrix of basis $i$. Over $\mathbb Q$, a simultaneous change of coordinates by $g$ multiplies the sum by $(\det g)^m$. Thus $C(gB_1)=(\det g)C(B_1)$ and $C(B_1)=C(I)\det B_1$. This polynomial identity has integral coefficients.

At coordinate bases each surviving placement colours the graph by its coordinate vectors. The colour classes are exactly the matchings of a decomposition, named by their edges at the first row. Its weight equals the product of their signs up to a fixed sign. Indeed, reorder all edges from row order to column order in two ways: directly, or first by coordinate colour, then along each matching, then back from colour order at the columns. The variable local signs in this second reordering are precisely those of the row permutations and column determinants. Hence $C(I)=\pm U(D)$.

For a partial placement $P$, the sum over its continuations has the form $A_P\prod_{i\text{ unseen}}\det B_i$ by alternation in the unseen rows. After the prescribed first assignment the coefficient is $A_P=\pm U(D)\det B_1$. If basis $B$ arrives next, expansion at that row gives
\[
             A_P\det B=\sum_{\sigma\in S_d}\sgn(\sigma)\, A_{P,\sigma}.
\]
Here $A_{P,\sigma}$ is the coefficient after assigning $B$ by $\sigma$. Some successor is nonzero whenever $A_P$ is nonzero, irrespective of which row arrives. With all rows placed the coefficient is the product of the column determinants. This is the alternating continuation argument of Bollen and Draisma~\cite{BD}.
\end{proof}

\begin{lemma}[The determinant cofactor modulo $q$]\label{lem:board-cofactor}
Let $q$ be prime. For every simple $(q-1)$-regular graph $H$ of width $m$,
\begin{equation}\label{eq:regular-glynn}
           (q-1)!\,U(H)\equiv(-1)^m\pmod q.
\end{equation}
If $D$ is $q$-regular and $D_{ij}=1$, then
\begin{equation}\label{eq:rooted-cofactor}
 U(D)\equiv \frac{(-1)^m}{(q-1)!}\,(-1)^{i+j}
                       \det D_{\widehat i,\widehat j}\pmod q.
\end{equation}
In particular, $U(D)\not\equiv0\pmod q$ exactly when $D$ has corank one over $\mathbb F_q$.
\end{lemma}
\begin{proof}
The squarefree case of Glynn's determinant congruence~\cite{Glynn} follows from the identity
\[
 \det(Z)^{q-1}=(-1)^m\sum_{v\in\mathbb F_q^m}\prod_{a=1}^m(Zv)_a^{q-1}.
\]
At an invertible matrix the change of variables $v\mapsto Zv$ gives one. At a singular matrix each nonempty fibre has size divisible by $q$. Each variable has degree less than $q$, so equality on matrices proves the polynomial identity. For the squarefree monomial with support $H$, the multinomial factors on the right give $((q-1)!)^m$ and the coordinate sums give $(\sum_{x\in\mathbb F_q}x^{q-1})^m$. Their product is one modulo $q$. On the left this coefficient is $(q-1)!U(H)$.

Expose the unique matching through $(i,j)$ in each decomposition of $D$. Its complement satisfies \eqref{eq:regular-glynn}, so summing the matching signs gives the cofactor in \eqref{eq:rooted-cofactor}. All row and column sums of $D$ vanish modulo $q$. At corank one its adjugate is a nonzero multiple of the all-ones matrix, since both kernels consist of constants. At higher corank every cofactor vanishes.
\end{proof}

\begin{proof}[Proof of Theorem~\ref{thm:online-surplus}]
For $r=q$ we construct a $q$-regular graph of corank one. If $q\nmid m$, take the sum of the first $q$ powers of the cyclic shift. On $\mathbb F_q[x]/(x^m-1)$ this is multiplication by $(x-1)^{q-1}$, whose kernel has dimension one. The same construction works for $q=2$ and even $m$, since the multiplier then has degree one. For odd $q$ and $m=2q$, take the offsets of
\[
 f=1+x+\cdots+x^{q-2}+x^q.
\]
Here $f(1)=0$, $f'(1)=1$ and $f(-1)=-1$ modulo $q$, so $\gcd(f,x^{2q}-1)=x-1$. In the remaining case $q\mid m$, $m\ge3q$, use two cyclic graphs of coprime-to-$q$ widths $q+1$ and $m-q-1$. Replace one edge $(a,c)$ of the first and one edge $(b,e)$ of the second by $(a,e),(b,c)$. If the new matrix kills $x$, summing its rows in the first block yields $x_c=x_e$. The switch therefore vanishes on $x$, which is constant on each of the old blocks. Its two constants agree. Lemmas~\ref{lem:rooted-board} and~\ref{lem:board-cofactor} prove the first assertion.

For the second, fix a row $u$ of $H$ and its desired set $S$ of $r$ incidences. Each decomposition of $H$ determines a unique subgraph $R$ by taking the union of those matchings that meet $S$. Conversely, decompositions of $R$ and $H\setminus R$ combine uniquely. The matching signs multiply, so, over the integers,
\begin{equation}\label{eq:factor-split}
 U(H)=\sum_{\substack{R\subseteq H\ r\text{-regular}\\
                         R\cap\delta(u)=S}}U(R)U(H\setminus R).
\end{equation}
Here $\delta(u)$ is the set of edges incident with $u$. By \eqref{eq:regular-glynn} at least one summand is nonzero modulo $q$. Both factors in that summand are nonzero. Apply~\eqref{eq:factor-split} again to the complement for the next prescribed part. This partitions $H$ before play, and Lemma~\ref{lem:rooted-board} applies separately to every part.
\end{proof}

\begin{figure}[htbp]
\centering
\begin{tikzpicture}[x=.52cm,y=.52cm,labeltext/.style={font=\small}]
\foreach \shift/\which in {0/0,8.3/1,16.6/2}{
\begin{scope}[shift={(\shift,0)}]
\foreach \i in {0,...,4}{\foreach \j in {0,...,4}{
\pgfmathtruncatemacro{\off}{mod(\j-\i+5,5)}
\ifnum\off>0
 \ifnum\off<3
  \ifnum\which<2 \fill[inkblue!22] (\j,-\i) rectangle ++(1,-1);
   \node[inkblue,font=\scriptsize] at (\j+.5,-\i-.5){\off};\fi
 \else
  \ifnum\which=1\else \fill[treered!14] (\j,-\i) rectangle ++(1,-1);
   \node[treered,font=\scriptsize] at (\j+.5,-\i-.5){\off};\fi
 \fi
\fi}}
\draw[step=1,black!45,thin] (0,0) grid (5,-5);
\draw[line width=.8pt,black!78] (0,0) rectangle (5,-1);
\ifcase\which
\node[labeltext] at (2.5,-5.82) {$H=K_{5,5}\setminus I$};
\or\node[labeltext] at (2.5,-5.82) {$R$};
\else\node[labeltext] at (2.5,-5.82) {$H\setminus R$};\fi
\end{scope}}
\node at (6.65,-2.5){$\longrightarrow$};\node at (14.97,-2.5){$\sqcup$};
\end{tikzpicture}
\caption{Splitting a fixed incidence graph at its first row. Each digit $j$ denotes the matching of cyclic offset $j$. The prescribed root incidences $1,2$ select two entire matchings from this decomposition of $H$. The two degree-two graphs are each a ten-cycle with one unordered matching decomposition. This gives a summand $U(R)U(H\setminus R)=1$ in~\eqref{eq:factor-split}. For an arbitrary host the sum over all admissible $R$ is nonzero modulo $q$ by~\eqref{eq:regular-glynn}.}\label{fig:boards}
\end{figure}
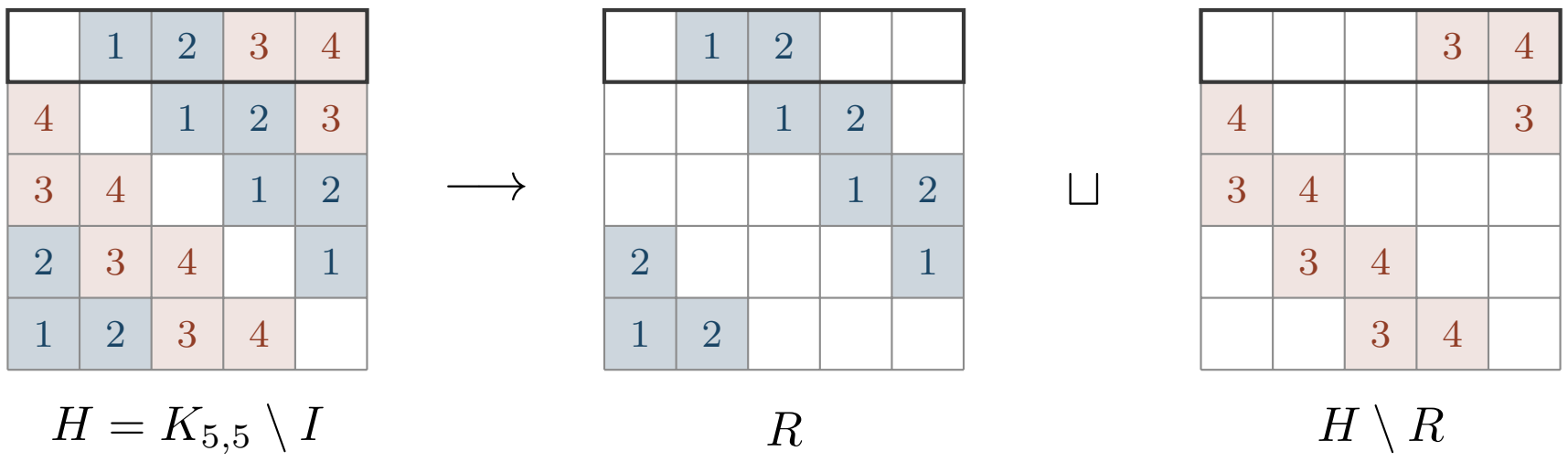

Figure~\ref{fig:boards} shows one summand of~\eqref{eq:factor-split} when the four root edges are prescribed in pairs.

For fixed $r$, let $q$ be the least prime greater than $r$. Every width $m\ge q-1$ admits a fixed incidence graph giving the online partition outside a finite set of positive characteristics depending only on $r$. To see this, put $w=q-1$ and choose one graph with nonzero integer count at each width $w,\ldots,2w-1$. Every $m\ge w$ is a sum of such widths: use copies of $w$ and one part $w+(m\bmod w)$. Run the strategies independently on the disjoint blocks. One need only exclude the primes dividing one of the chosen integer counts.

\begin{corollary}[Sharp width thresholds]\label{cor:online-threshold}
Over $\mathbb C$, for each odd $r\ge3$ such that $r$ or $r+2$ is prime, the least width beyond which all widths admit an online partition, including the threshold itself, is $r+1$. In rank $q-1$ for prime $q$ the threshold is $q-1$ and every prescribed simple $(q-1)$-regular graph works.
\end{corollary}
\begin{proof}
The two alternatives in Theorem~\ref{thm:online-surplus} give all widths $m\ge r+1$. Bollen and Draisma~\cite[Theorem~2.3]{BD} give an adversary at width $r$ over $\mathbb C$. At the single width $r+1$ for prime $r$, the positive result also follows by adding a common coloop and using their even-dimensional theorem with Drisko's nonvanishing in order $r+1$~\cite{DriskoPlus}. For $r=q-1$, use \eqref{eq:regular-glynn} directly. A rainbow basis needs at least $r$ colours.
\end{proof}

\begin{corollary}[Column ranks in the square]\label{cor:near-square}
Let $q$ be the largest prime at most $n+1$. In characteristic zero or $q$, prescribe any $q-1$ cells in every row and column of the $n$-square. From each arriving basis of an $n$-space, choose any $q-1$ entries. They can fill its prescribed cells irrevocably so that the chosen entries in every column are independent. If $q<n$, some fixed pattern admits the same conclusion with $q$ entries. The remaining entries may fill the other cells on arrival.

In particular, the rank deficiency of every column is $O(n^{0.52-c})$ in characteristic zero. In odd prime dimension $n$ over $\mathbb C$, the optimal guaranteed minimum column rank is $n-1$. One specified entry from each arriving row may be placed in a specified cell of any fixed permutation matrix. All entries off that matrix are independent in their respective columns.
\end{corollary}
\begin{proof}
For the chosen degree $d$, project each selected independent tuple by the same generic $d$-by-$n$ matrix. Its image is a basis over the rational function field, and independent projected outputs lift to independent original outputs. Corollary~\ref{cor:ambient} proves this projection assertion for arbitrary future inputs. Apply Theorem~\ref{thm:online-surplus} to the projected rows. Apply Li~\cite[Theorem~3]{LiGap} at $x=n+1$ for the gap estimate. At $n=q$ take as graph the complement of the specified permutation matrix. The upper bound follows from the same odd-dimensional adversary~\cite{BD}.
\end{proof}

For general $r$, Baker, Harman and Pintz give $q-1-r=O(r^{0.525})$~\cite{BHP}; Li improves the exponent to $0.52-c$ for a computable $c>0$~\cite[Theorem~3]{LiGap}.

\begin{proposition}[Zappa's conjecture at every degree]\label{prop:zappa-widths}
Zappa's extended Alon--Tarsi conjecture is equivalent to the following assertion about signed counts: for every $m\ge2$ and $1\le r\le 2\lfloor m/2\rfloor$, some simple $r$-regular graph of width $m$ has $U(D)\ne0$ over $\mathbb Q$. Consequently the conjecture implies that over $\mathbb C$ every even dimension admits all widths $m\ge r$, and every odd dimension $r\ge3$ admits precisely the widths $m>r$.
\end{proposition}
\begin{proof}
Write $J$ for the all-ones matrix of order $m$. At the largest indicated degree the only graph up to relabelling is $J$ if $m$ is even and $J-I$ if $m$ is odd. Ordering the matchings of $J$ gives all Latin squares. Ordering the matchings of $J-I$ and inserting a fixed new symbol on the diagonal gives all Latin squares with that constant diagonal. The reordering of incidences in Lemma~\ref{lem:rooted-board} identifies the product of the matching signs with the Latin-square sign up to a fixed sign. The signed sums are therefore $\pm m!U(J)$ and $\pm(m-1)!U(J-I)$, respectively. In even order each possible support of the fixed symbol gives the same signed sum, since permuting columns preserves the Latin-square sign. Nonvanishing at the largest degree is thus exactly the extended conjecture in order $m$~\cite{Zappa,Drisko}. Formula~\eqref{eq:factor-split} gives all smaller degrees. The online conclusions follow from Lemma~\ref{lem:rooted-board} and the odd-square obstruction of Bollen and Draisma~\cite{BD}.
\end{proof}

For example, every even width $m\le118$ admits all ranks $r\le m$ over $\mathbb C$, by Juenemann~\cite[Theorems~1.1--1.3]{Juenemann}. Every odd width $3\le m\le25$ admits all ranks $r<m$: each such $m$ is prime or equals $p+2$ with $p$ prime, where Berndsen's congruence and the computed residues give the nonvanishing at $J-I$~\cite[Theorem~2.25]{Berndsen}. More generally the same conclusion holds for $m=p+2$ with prime $3\le p<2^{20}$, $p\ne234781$. The residue at the excluded prime is zero. Together with Theorem~\ref{thm:online-surplus}, this gives the complete width classification over $\mathbb C$ in every dimension $r\le23$. For $r\le22$ the next prime is at most $23$, and for $r=23$ the prime-dimensional theorem applies at every $m>23$.

\subsection{The characteristic cutoff}\label{sec:char}
\begin{figure}[tbp]
\centering
\begingroup
\definecolor{cutblue}{RGB}{32,72,105}
\definecolor{cutteal}{RGB}{15,99,91}
\definecolor{cutrust}{RGB}{153,69,38}
\begin{tikzpicture}[
  head/.style={anchor=west,font=\small\bfseries,text=cutblue},
  body/.style={anchor=west,font=\footnotesize},
  lab/.style={font=\scriptsize,text=black!74},
  digit/.style={font=\scriptsize\bfseries,inner sep=0pt}]
\node[head] at (0,0) {Four shifts modulo nine};
\node[body] at (0,-.45) {$i\to i+d\pmod9$,\quad $d\in\{0,3,1,4\}$};
\begin{scope}[shift={(.72,-1.04)},x=.42cm,y=-.42cm]
  \foreach \i in {0,...,8}{
    \node[lab] at (-.61,{\i+.5}) {$\i$};
    \node[lab] at ({\i+.5},-.51) {$\i$};
    \foreach \d in {0,3,1,4}{
      \pgfmathtruncatemacro{\j}{mod(\i+\d,9)}
      \pgfmathtruncatemacro{\res}{mod(\d,3)}
      \ifnum\res=0
        \fill[cutteal!20] (\j,\i) rectangle ++(1,1);
        \node[digit,text=cutteal] at ({\j+.5},{\i+.5}) {\d};
      \else
        \fill[cutrust!14] (\j,\i) rectangle ++(1,1);
        \node[digit,text=cutrust] at ({\j+.5},{\i+.5}) {\d};
      \fi}}
  \foreach \k in {0,...,9}{
    \draw[black!30,line width=.27pt] (0,\k) -- (9,\k);
    \draw[black!30,line width=.27pt] (\k,0) -- (\k,9);
  }
  \draw[black!62,line width=.5pt] (0,0) rectangle (9,9);
  \node[lab] at (-.61,-.51) {$i\backslash j$};
\end{scope}
\node[body] at (0,-5.42) {Offsets modulo $3$: \textcolor{cutteal}{$0,0$},
  \textcolor{cutrust}{$1,1$}.};
\node[body] at (0,-5.81) {Any three sum to $1$ or $2$ modulo $3$.};
\draw[black!26] (5.89,.12) -- (5.89,-5.88);
\begin{scope}[xshift=6.32cm]
\node[head] at (0,0) {Five minor factors modulo three};
\node[body] at (0,-.45) {A term with exponents $(u,v)$ is $L^uM^v$.};
\begin{scope}[shift={(.63,-4.45)},x=.58cm,y=.58cm]
  \fill[cutteal!10] (-.43,-.43) rectangle (2.5,2.5);
  \fill[cutrust!8] (2.5,-.43) rectangle (5.43,5.43);
  \fill[cutrust!8] (-.43,2.5) rectangle (2.5,5.43);
  \draw[black!30,densely dotted,step=1] (0,0) grid (5,5);
  \draw[cutteal!78,densely dashed] (2.5,-.43) -- (2.5,2.5) -- (-.43,2.5);
  \draw[cutblue,semithick] (0,4) -- (4,0);
  \draw[cutrust,semithick,dashed] (0,5) -- (5,0);
  \foreach \i in {0,...,4}
    \fill[cutblue] (\i,{4-\i}) circle[radius=1.55pt];
  \foreach \i in {0,...,5}{
    \draw[cutrust,fill=white,line width=.8pt]
      (\i,{5-\i}) circle[radius=2pt];
    \node[lab,anchor=north] at (\i,-.43) {$\i$};
    \node[lab,anchor=east] at (-.44,\i) {$\i$};
  }
  \fill[cutteal] (2,2) circle[radius=2.5pt];
  \node[lab,anchor=north east,text=cutteal] at (1.96,1.92) {$(2,2)$};
  \draw[-{Latex[length=3.2pt]},black!70] (-.43,-.43) -- (5.70,-.43);
  \draw[-{Latex[length=3.2pt]},black!70] (-.43,-.43) -- (-.43,5.73);
  \node[lab,anchor=west] at (5.66,-.43) {$u$};
  \node[lab,anchor=south] at (-.43,5.65) {$v$};
\end{scope}
\node[body] at (0,-5.42) {\textcolor{cutblue}{Degree $4$}: $L^2M^2$ can survive.};
\node[body] at (0,-5.81) {\textcolor{cutrust}{Degree $5$}: every term contains $L^3$ or $M^3$.};
\end{scope}
\end{tikzpicture}
\endgroup
\caption{The two sides of the characteristic cutoff at $\ell=3$.
The digits in the incidence matrix give the shifts of four disjoint
perfect matchings. Translation could move a matching in a three-element
orbit only if three distinct offsets summed to zero modulo three.
Thus only the four constant shifts give a translation-invariant
factorization. On the right, the shaded lower square contains the
exponents $u,v<3$. In degree five every term contains a cube, whose
monomials in the last row of the generic matrix are cubes of individual
variables. Its squarefree coefficient vanishes at every width.}
\label{fig:incidence-characteristics}
\end{figure}
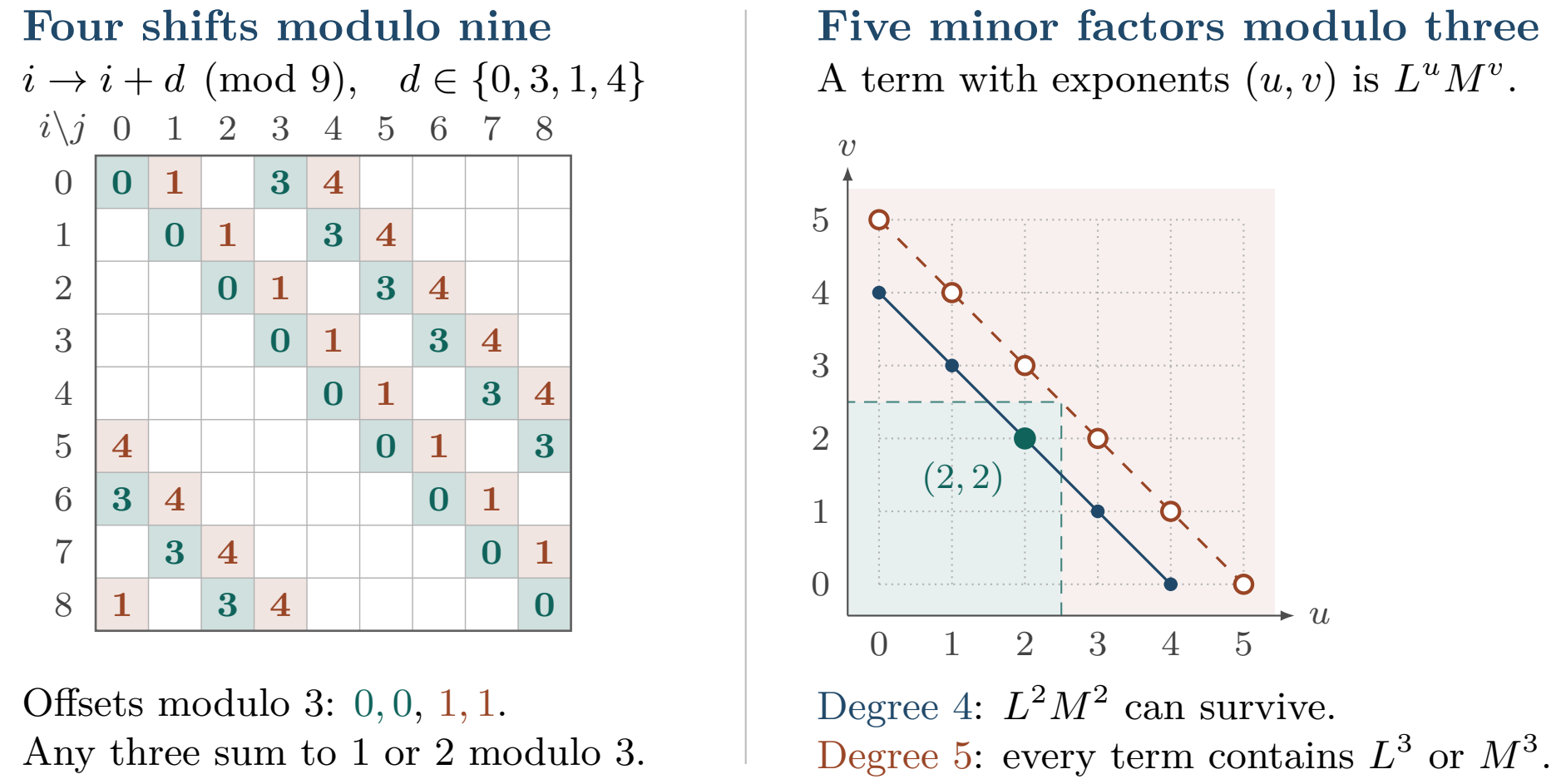

\begin{theorem}[Nonvanishing in a prescribed characteristic]\label{th:incidence-characteristics}
Let $\ell$ be prime. A simple $r$-regular bipartite graph $D$ of some
width has $U(D)\ne0$ in characteristic $\ell$ if and only if
$r\le 2\ell-2$. For $2\le r\le2\ell-2$, there is a connected circulant witness at width $\ell^2$ and, by Theorem~\ref{th:stable-content}, a connected witness at every $m>(r-1)^2$. Each witness supports online
partitions in characteristic $\ell$, with any first assignment.
\end{theorem}
\begin{proof}
In degree one the unique matching gives $U(D)=\pm1$ at every width. Assume $r\ge2$. Root a width-$m$ graph $D$ at its first row and write $S$ for its
neighbourhood. In the generic $(m-1)$-by-$m$ matrix $X$, let
$C_j=(-1)^{1+j}\det X_{\widehat j}$ be the signed maximal minor deleting
column $j$. The squarefree monomial on the remaining edges of $D$ has
coefficient $U(D)$ in $\prod_{j\in S}C_j$: expansion names each matching
by its unique edge at the root and gives its permutation sign.

Pass to the rational function field of the first $m-2$ rows of $X$.
The column vector $(C_j)_j$ lies in the two-dimensional nullspace of
these rows. Its coordinates are therefore $a_jL+b_jM$, where $L,M$
are linear forms in the last row variables $x_k$ and $a_j,b_j$
belong to the function field. If $r\ge2\ell-1$, every term of the
product in $L,M$ is a multiple of $L^\ell$ or $M^\ell$. Frobenius places
the product in $(x_1^\ell,\ldots,x_m^\ell)$, so its squarefree
last-row coefficients vanish. This proves necessity at every width.

Figure~\ref{fig:incidence-characteristics} illustrates both directions for $\ell=3$. For sufficiency put $a=\ell^2$. On two copies of $\mathbb Z/a\mathbb Z$
take a circulant incidence graph with $r$ distinct offsets, chosen in
residue classes zero and one modulo $\ell$, using at most $\ell-1$
offsets in either class. For $r\ge2$ include offsets zero and one,
so the graph is connected. Simultaneous translation of the two vertex
classes preserves the sign of a matching. Modulo $\ell$ only the
factorizations fixed by the cyclic translation group contribute.
In a fixed factorization, a nonfixed matching must have orbit length
$\ell$, since $r\le2\ell-2<\ell^2$. Its offset $d_i$ at input $i$ is
periodic modulo $\ell$. The $\ell$ translated matchings are disjoint,
so $d_0,\ldots,d_{\ell-1}$ are distinct. The induced map
$i\mapsto i+d_i$ permutes residues modulo $\ell$, by bijectivity on
the original vertex sets and periodicity. Hence $\sum_i d_i=0$
modulo $\ell$. Yet between one and $\ell-1$ of these offsets are one
modulo $\ell$. The contradiction forces every matching to be a constant
shift. The translation-invariant factorization is unique, so $U(D)=\pm1$
modulo $\ell$. Theorem~\ref{th:stable-content} will give the assertions at all widths above $(r-1)^2$ by an integral exchange at fixed width.
\end{proof}

\paragraph{Joining incidence graphs.}
Two operations on simple $r$-regular bipartite graphs $D_1,D_2$
of widths $a,b$ have the following effect on $U$, with the original vertex orders on each part.
\[
\begin{array}{c|c|l}
 &\text{width}&\text{signed count}\\ \hline
 \text{join opposite neighbourhoods}
     &a+b-1&\pm U(D_1)U(D_2)\\
 \text{exchange $j$ input edges}
     &a+b&(-1)^j j!(r-j)!\,U(D_1)U(D_2).
\end{array}
\]
For the first operation delete an output of $D_1$ and an input of $D_2$
and join their neighbours by a bijection. The difference between the
two class sizes on either side forces each perfect matching to use
exactly one joining edge. That edge pairs the local matchings uniquely.
With the deleted vertices ordered last and first, respectively, let
$i,j$ be the positions of their matched partners. Relative to the two
minor signs, the joined matching contributes $(-1)^{a+j-1-i}$ and the
original pair contributes $(-1)^{a+i+1+j}$. Their parities agree.

For the second operation swap the input endpoints of $j$ selected edges
at one input of each graph. Counting outputs in an old component
shows that a matching uses either two exchanged edges or none.
A bijection of the $j$ selected matching names and a bijection of
the $r-j$ remaining names therefore determine the joined factorization.
Each of the $j$ exchanged matchings transposes two images.

Both joins preserve connectedness for connected factors when $0<j<r$
in the second. Indeed deleting one vertex of a connected regular bipartite
graph leaves a connected remainder: a component with $s$ edges to the
deleted vertex has class-size difference $s/r$, so $s=r$. The first
join connects the two remainders, and in the second both old input
vertices meet both remainders. When $2\le r\le2\ell-2$, taking
$j=\lfloor r/2\rfloor$ makes $j!(r-j)!$ a unit modulo $\ell$.
From $t$ copies of a connected width-$a$ witness the joins then give
every width in $[t(a-1)+1,ta]$. These intervals cover every width
from $(a-1)^2+1$ onward. In particular the width-$\ell^2$
circulant gives an explicit construction throughout that range.

\subsection{The common integer divisor and its prime valuations}

\begin{theorem}[Stabilization of the signed counts]\label{th:stable-content}
For $r\ge2$ and $m>(r-1)^2$, the width-$m$ gcd is the same for
connected simple graphs, for all simple graphs and for labelled
bipartite multigraphs with the normalized count~\eqref{eq:normalized-contraction}.
These gcds form a divisibility chain and have prime divisors exactly
the $\ell$ with $2\ell-1\le r$. Their stable value $g_r$ satisfies
\[
            r!\,g_r\mid\operatorname{lcm}(1,2,\ldots,N_r),
            \qquad N_r=\prod_{k=1}^{r-1}\binom rk .
\]
\end{theorem}
\begin{proof}[Proof of Theorem~\ref{th:stable-content}]
On a bipartite multigraph $G$ with labelled edges, order the $r$ ports
at each vertex. For a colouring $\kappa$, let $\varepsilon_v(\kappa)$
be the sign of the incident colour list in port order, and zero when
colours repeat. The normalized alternating contraction is
\begin{equation}\label{eq:normalized-contraction}
             W(G)=\frac1{r!}\sum_{\kappa:E(G)\to[r]}
                                  \prod_v\varepsilon_v(\kappa).
\end{equation}
Permuting the $r$ colours acts freely on proper colourings and
preserves their sign, since there are $2m$ vertices. Thus $W(G)$ is
integral. For a simple graph $W(G)=\pm U(G)$ by the incidence
reordering in Lemma~\ref{lem:rooted-board}. Write $h_r(m)$ for the gcd
of $W(G)$ over all width-$m$ multigraphs. The disjoint union of $m$
pairs of vertices joined by $r$ parallel edges has
$|W(G)|=(r!)^{m-1}$, so $h_r(m)>0$.

When an input and an output share $k\ge1$ edges, contract their two
tensors on those edges. This gives $k!$ times the signed sum of all
bijections of their $r-k$ remaining ports: the common $k$ colours can
appear in any order, and permuting the residual colours gives the
permutation sign. Each bijection gives a width-$(m-1)$ multigraph.
This proves the contraction formula and the divisibility chain
\begin{equation}\label{eq:content-chain}
   W(G)=k!\sum_{\pi\in S_{r-k}}\pm W(G_\pi),
   \qquad h_r(m-1)\mid h_r(m)\quad(m\ge2).
\end{equation}
Let $M_{uw}$ be the edge multiplicity from input $u$ to output $w$,
and contract $u,v$. Permuting the $M_{uw}$ residual ports to any
one $w\ne v$ acts freely on the bijections in~\eqref{eq:content-chain}.
A transposition reverses both the bijection sign and the port order
at $w$, so its signed summand is unchanged. Including $k!=M_{uv}!$
gives the row factor $\prod_w M_{uw}!$. The analogous column factor
follows by reversing the two vertex classes. Consequently
\[
 \left(\prod_w M_{uw}!\right)h_r(m-1)\mid W(G),\qquad
 b_m(r)h_r(m-1)\mid h_r(m),\qquad
 b_m(r)=\gcd_{\substack{a_1+\cdots+a_m=r\\a_i\ge0}}\prod_i a_i! .
\]
This is the contraction in Juenemann's determinant-coefficient bound
\cite[Theorem~2.4]{JuenemannDiv}: if $M!=\prod_{u,w}M_{uw}!$,
then $M![x^M]\det(X)^r=\pm r!W(G)$ because every ordered matching
decomposition has $M!$ lifts to labelled edges. His Lemma~2.3 gives
\[
 v_\ell(b_s(r))=\sum_{j\ge1}
   \max\left(0,\left\lfloor\frac{r+s-1}{\ell^j}\right\rfloor-s+1\right).
\]
As $h_r(1)=1$ and every row has an entry at least $\lceil r/m\rceil$,
\begin{equation}\label{eq:factorial-content}
 \lceil r/m\rceil!\,h_r(m-1)\mid h_r(m),\qquad
 \prod_{s=2}^m\lceil r/s\rceil!\ \mid\ \prod_{s=2}^m b_s(r)\ \mid\ h_r(m).
\end{equation}
In particular $r>(t+1)(\ell-1)$ forces $\ell^t\mid h_r(m)$
for $m\ge t+1$, since the first $t$ factorials each contain $\ell$.

We next remove parallel edges without changing width or introducing a
denominator. For two input tensors the determinant exchange identity is
\[
 \det(u_1,\ldots,u_r)\det(x_1,\ldots,x_r)
   =\sum_{j=1}^r
       \det(x_j,u_2,\ldots,u_r)
       \det(x_1,\ldots,x_{j-1},u_1,x_{j+1},\ldots,x_r).
\]
Expand $u_1$ in the basis $(x_j)$ to prove the identity when the
second determinant is nonzero; polynomial identity extends it over
the integers. If input $u$ has a repeated edge to an output $v$,
then $s=|N(u)|\le r-1$. The columns in $N(u)$ have $rs-r$ stubs
left after accounting for all the edges at $u$. Thus at most
$1+r(s-1)\le(r-1)^2$ inputs meet $N(u)$. When $m>(r-1)^2$ choose
an input $x$ with disjoint neighbourhood. In the exchange identity,
distinguish one copy of $uv$. Each summand exchanges $uv$ and
one $xw$ for $uw$ and $xv$. Both new edges are absent from the
old graph, so the excess of the total number of edges above the
number of occupied cells decreases. Iteration expresses $W(G)$
as an integer combination of values on simple graphs.

If a resulting graph is disconnected, choose the two inputs in
different components and apply the exchange identity again. Every
term joins those components and stays simple: removing one edge
leaves each old component connected, since a bridge in an $r$-regular
bipartite graph would give a class-size discrepancy $1/r$ on one
side of its cut. Iteration proves equality of the three gcds at the
claimed widths.

In fact the prime divisors are exact already at every such width.
For $m\ge2$, take a multigraph with $a=\lfloor r/2\rfloor$ copies
of offset zero and $b=\lceil r/2\rceil$ copies of offset one.
Every matching uses one offset throughout, by the requirement at
successive outputs. Once the matching names are fixed on the first
row, the $a$ and $b$ parallel edges at each other row can be named
independently, and their signs only depend on their offsets. Thus
\[
                  |W(G)|=(a!\,b!)^{m-1}.
\]
For $\ell$ with $r\le2\ell-2$ this is a unit modulo $\ell$. The
same-width exchange argument therefore yields a connected simple
witness in every eligible characteristic at every $m>(r-1)^2$.
At width two every multigraph has $j$ copies of each diagonal
edge and $r-j$ of each off-diagonal edge for some $0\le j\le r$.
Its normalized absolute count is $j!(r-j)!$, by the same labelling
argument. Thus $h_r(2)=(r+1)!/\operatorname{lcm}(1,\ldots,r+1)$,
by Farhi's identity for the least common multiple of the binomial
coefficients $\binom rj$~\cite[Theorem~1]{Farhi}. This exact $h_r(2)$ may replace the first factorial in
\eqref{eq:factorial-content}. If $r\ge2\ell-1$, every
$j!(r-j)!$ is divisible by $\ell$.
Thus~\eqref{eq:content-chain} gives the opposite implication at
every multigraph width $m\ge2$. In particular the prime divisors of $h_r(m)$ are the same at every $m\ge2$.

To bound every term of the chain, it suffices to find, for each prime
$\ell$, signed counts at arbitrarily large widths whose $\ell$-adic
valuations stay bounded. The consecutive cyclic offsets give such
counts: their transfer matrix is independent of the width.
On two ordered
copies of $\mathbb Z/m\mathbb Z$, let $D_m$ use offsets
$0,\ldots,r-1$, with $m\ge r$. In an ordered edge-colouring, the
next $r-1$ output columns have already received sets
$S_0,\ldots,S_{r-2}$ of sizes $r-1,\ldots,1$ just before an input
row arrives. These give $N_r$ states. Put $S_{r-1}=\varnothing$.
An admissible permutation $(a_0,\ldots,a_{r-1})$ of the colours
satisfies $a_j\notin S_j$ and advances to
$(S_1\cup\{a_1\},\ldots,S_{r-1}\cup\{a_{r-1}\})$. Give this
transition the permutation sign times
\[
             (-1)^{\sum_j|\{b\in S_j:b>a_j\}|}.
\]
The second factor records the inversions added to the output columns,
ordered by decreasing offset. Summing transition weights defines
an integer matrix $T$. A closed walk of length $m$, with its first row
specified, is exactly an ordered edge-colouring. Hence
\begin{equation}\label{eq:cyclic-transfer}
           |\operatorname{tr}(T^m)|=r!\,|U(D_m)| .
\end{equation}

Every transition preserves the total number of occurrences of each
colour in the state, because one completed column leaves and one
whole row enters. Assign the distinct multiplicities
$0,1,\ldots,r-1$ to the $r$ colours. This gives a single state:
the colour of multiplicity $r-1$ lies in every set, after which one
repeats the argument for the remaining sets and colours. Exactly
one permutation advances this state to itself. Therefore $T$ has
a one-dimensional block with entry $1$ or $-1$.

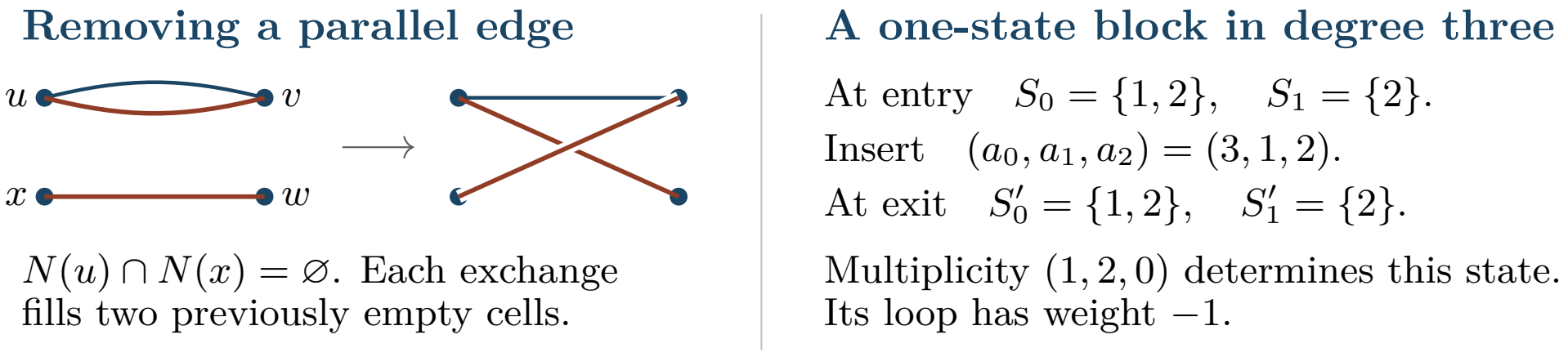
\begin{figure}[tbp]
\centering
\begin{tikzpicture}[head/.style={anchor=west,font=\small\bfseries,text=inkblue},
smalltxt/.style={anchor=west,font=\footnotesize},vertex/.style={circle,inner sep=1.45pt,fill=inkblue},
edge/.style={inkblue,line width=.85pt},change/.style={treered,line width=1.05pt}]
\node[head] at (0,0) {Removing a parallel edge};
\foreach \x/\y/\name in {.32/-.56/u,.32/-1.36/x,2.1/-.56/v,2.1/-1.36/w}
  {\node[vertex] at (\x,\y) {}; }
\draw[edge] (.32,-.56) to[bend left=14] (2.1,-.56);
\draw[change] (.32,-.56) to[bend right=14] (2.1,-.56);
\draw[change] (.32,-1.36)--(2.1,-1.36);
\node[left,font=\footnotesize] at (.32,-.56) {$u$};\node[left,font=\footnotesize] at (.32,-1.36) {$x$};
\node[right,font=\footnotesize] at (2.1,-.56) {$v$};\node[right,font=\footnotesize] at (2.1,-1.36) {$w$};
\draw[->,black!65] (2.73,-.96)--(3.31,-.96);
\foreach \x/\y in {3.67/-.56,3.67/-1.36,5.45/-.56,5.45/-1.36}
  {\node[vertex] at (\x,\y) {}; }
\draw[edge] (3.67,-.56)--(5.45,-.56);
\draw[change] (3.67,-.56)--(5.45,-1.36);
\draw[change,preaction={draw=white,line width=3pt}] (3.67,-1.36)--(5.45,-.56);
\node[smalltxt] at (0,-1.98) {$N(u)\cap N(x)=\varnothing$. Each exchange};
\node[smalltxt] at (0,-2.32) {fills two previously empty cells.};
\draw[black!24] (6.12,.12)--(6.12,-2.60);
\begin{scope}[xshift=6.49cm]
\node[head] at (0,0) {A one-state block in degree three};
\node[smalltxt] at (0,-.55) {At entry\quad $S_0=\{1,2\},\quad S_1=\{2\}$.};
\node[smalltxt] at (0,-.99) {Insert\quad $(a_0,a_1,a_2)=(3,1,2)$.};
\node[smalltxt] at (0,-1.43) {At exit\quad $S'_0=\{1,2\},\quad S'_1=\{2\}$.};
\node[smalltxt] at (0,-1.98) {Multiplicity $(1,2,0)$ determines this state.};
\node[smalltxt] at (0,-2.32) {Its loop has weight $-1$.};
\end{scope}
\end{tikzpicture}
\caption{Two steps in the proof of stabilization. At left, the determinant exchange sums over the choice of the port at $x$; the picture shows the summand for the port $xw$, with the changed incidences in red. At right, the multiplicities force the inserted permutation. It is even, and inserting $1$ after $2$ gives exactly one output inversion. The block contributes $1$ to the factorial-power trace for every exponent $j!$ with $j\ge2$.}\label{fig:stable-exchange}
\end{figure}

Figure~\ref{fig:stable-exchange} shows a single-state block in degree
three. Fix $\ell$ and split the characteristic polynomial of $T$ in a
finite extension of $\mathbb Q_\ell$. Its roots are integral. If $\alpha$
is a unit, its image modulo any prescribed power of the maximal ideal
has finite order, so $\alpha^{j!}\to1$. All other roots tend to zero
under the same powers. Thus
\[
 \operatorname{tr}(T^{j!})\longrightarrow d_\ell,\qquad
 d_\ell=\#\{\text{unit roots, with multiplicity}\},\qquad
 1\le d_\ell\le N_r .
\]
The lower bound uses the single-state block. Equivalently,
$d_\ell=\operatorname{rank}_{\mathbb F_\ell}((T\bmod\ell)^{N_r})$,
since that power kills the nilpotent summand and stays invertible on
the other summand. For fixed $m$ the integer $r!h_r(m)$ divides all
these traces once $j!\ge\max(m,r)$, by~\eqref{eq:content-chain}
and~\eqref{eq:cyclic-transfer}. Its $\ell$-part still divides their
limit, whence
\[
   v_\ell(r!h_r(m))\le v_\ell(d_\ell)
                   \le v_\ell(\operatorname{lcm}(1,\ldots,N_r)).
\]
This holds for every prime, proving the stated bound at every width.
A positive divisibility chain whose terms divide one fixed integer
is eventually constant.
\end{proof}

\paragraph{Rectangular Specht modules.}
For the partition $(m^r)$ with $r$ equal rows of length $m$, the gcd
of inner products of integral polytabloids is exactly $r!\,h_r(m)$.
This is Fayers's graph interpretation of the Gram form
\cite[Proposition 3.6]{Fayers}; see also
\cite[Propositions 2.2--2.4]{JolliffeMartin}. The two classes of
vertices are the columns of the two tableaux. Each entry is a
labelled edge joining its two columns, and the row numbers in a
common tabloid give a proper edge-colouring. Conversely every regular
bipartite multigraph admits a perfect-matching decomposition, so
its edges can be put in rows of two tableaux in this way. The
signed colouring sum is the inner product up to sign. Thus the
$\ell$-Schaper number of $(m^r)$ is $v_\ell(r!\,h_r(m))$.
For rectangles the divisibility chain is Fayers's column-removal
inequality \cite[Theorem 3.7]{Fayers}. The stabilization theorem
bounds the index of the first nonzero $\ell$-Schaper layer independently of the width. For $m>(r-1)^2$ the index is $v_\ell(r!\,g_r(m))$, and for all sufficiently large $m$ it equals $v_\ell(r!\,g_r)$.

\begin{theorem}[Common prime squares of the signed counts]\label{th:first-valuation-band}
Let $r\ge2$ and let $\ell$ be prime. At every multigraph width $m\ge3$,
\[
 \ell^2\mid h_r(m)
 \quad\Longleftrightarrow\quad
 r\ge3\ell-2\ \text{ or }\ (\ell,r)=(2,3).
\]
The same criterion holds for the connected simple gcd $g_r(m)$
at every $m>(r-1)^2$. At width two one has
$\ell^2\mid h_r(2)$ exactly when $r\ge3\ell-1$.

In particular, for odd $\ell$ and $2\ell-1\le r\le3\ell-3$ one has
$v_\ell(h_r(m))=1$ at every $m\ge2$. The rectangular Specht lattice
of shape $(m^r)$ has $\ell$-Schaper number $2$ when $r=2\ell-1$
and $3$ when $2\ell\le r\le3\ell-3$.
\end{theorem}
\begin{proof}
First let $\ell$ be odd and $2\ell-1\le r\le3\ell-3$.
At width two the absolute counts are $j!(r-j)!$, $0\le j\le r$.
At least one factorial is divisible by $\ell$. Since
$h_r(2)\mid h_r(m)$, it suffices to exhibit a count of valuation
one at each $m\ge4$. The divisibility chain then gives the upper
bound also at widths two and three.

Distribute the degree among three parallel classes of sizes
$a=r-2\ell+2$, $b=c=\ell-1$. All three sizes are less than $\ell$,
so the number $F=a!b!c!$ of local port orders is a unit. The
valuation will come from the signed sum over the colour sets
assigned to these classes.
On the two copies of $\mathbb Z/m\mathbb Z$ give offsets $0,1,2$
respectively $a,b,c$ labelled edges per input. Order the input ports
by increasing offset, and the output ports by decreasing offset.
Within each parallel class use the same order at both ends.
Before processing an input, let $I$ be the $a$ colours missing at
the current output and $J$ the $c$ colours already present at the
next output. The input sends the sets $I,Y,V$ along the three offsets.
Write
\[
 K=I\cap J,\qquad P=I\setminus J,\qquad Q=J\setminus I,\qquad
 H=[r]\setminus(P\cup Q),\qquad k=|K|.
\]
Because $Y$ must avoid $I\cup J$, one has $V=Q\cup L$ and
$Y=H\setminus(K\cup L)$ for a $k$-subset $L$ disjoint from $K$.
The transition is therefore
\[
 (P\cup K,Q\cup K)\longmapsto(P\cup L,Q\cup L),
 \qquad |K|=|L|=k,\quad K\cap L=\varnothing .
\]
For fixed $P,Q$, only the common part changes. Since $|H|=b+2k$,
the underlying matrix tests disjointness of two $k$-subsets of $H$.
At $k=0$ it is a single loop. Figure~\ref{fig:three-offset-valuation}
shows the $k=1$ transitions when $(\ell,r)=(3,6)$.

\begin{figure}[tbp]
\centering
\begin{tikzpicture}[
 head/.style={anchor=west,text=inkblue,font=\small\bfseries},
 body/.style={anchor=west,font=\footnotesize},
 state/.style={circle,draw=inkblue,fill=white,text=inkblue,inner sep=2.4pt,font=\small}]
\node[head] at (0,0) {One block of the transfer};
\node[body] at (0,-.45) {$I=\{1,2\}$ and $J=\{2,3\}$ give $K=\{2\}$.};
\coordinate (A) at (.96,-1.17); \coordinate (B) at (2.74,-1.17);
\coordinate (C) at (.96,-2.33); \coordinate (D) at (2.74,-2.33);
\draw[inkblue!40] (B)--(C)--(D)--(B);
\draw[treered,thick] (A)--(B) (A)--(C) (A)--(D);
\node[state,draw=treered,text=treered] at (A) {$2$};
\node[state] at (B) {$4$}; \node[state] at (C) {$5$}; \node[state] at (D) {$6$};
\node[body] at (0,-2.96) {$P=\{1\}$ and $Q=\{3\}$ stay fixed.};
\node[body] at (0,-3.34) {$L=\{4\}$ gives $I'=\{1,4\}$, $J'=\{3,4\}$.};
\draw[black!24] (6.11,.15)--(6.11,-3.46);
\begin{scope}[xshift=6.48cm]
\node[head] at (0,0) {The unit part at $\ell=3$, $r=6$};
\node[body,anchor=north west] at (0,-.33) {$\begin{array}{crrl}
 k&\text{blocks}&\text{size}&\text{eigenvalues per block}\\ \hline
 0&90&1&1\\
 1&30&4&1^{[3]},\ {-3}\\
 2&1&15&1^{[9]},\ {-3}^{[5]},\ 6
 \end{array}$};
\node[body] at (0,-2.21) {$d=90+30\cdot3+9=189=7\cdot3^3$.};
\node[body] at (0,-2.65) {$v_3(W)=v_3(189)-v_3(6!)=3-2=1$ for $m\ge4$.};
\end{scope}
\end{tikzpicture}
\caption{Parallel classes of sizes $2,2,2$ give the first new height at
the prime three. The vertices on the left name the possible singleton intersections. The red edges are the three permitted transitions from the old intersection $\{2\}$. Conjugation turns its signed matrix into the negative adjacency
matrix of $K_4$, after removal of the common factor $2!^3$.
Bracketed exponents on the right give multiplicities. The $m$th power of the full
normalized matrix has trace $189+35(-3)^m+6^m$.}
\label{fig:three-offset-valuation}
\end{figure}

For disjoint sets let $\varepsilon(X_1,\ldots,X_t)$ be the sign of
sorting their concatenated increasing lists. Each allowed transition
has $F$ port assignments of the same sign: permuting parallel labels
contributes the same sign at both ends. With each group in increasing
order, the input sign and the two output insertion signs give
\[
\begin{split}
 \varepsilon(I,Y,V)\,\varepsilon(I^c,I)\,\varepsilon(J,Y)
 &=(-1)^{a(r-a)+b(c-k)}\varepsilon(Y,L)\varepsilon(K,Y)\\
 &=(-1)^{a(r-a)+bc+k}\,\eta(K)\eta(L),\qquad
 \eta(K)=\varepsilon(K,H\setminus K).
\end{split}
\]
In the first equality move $I$ past its complement, then cancel the
two factors involving $Q$ by moving its $c-k$ elements past $Y$.
For the second, $\eta(K)\eta(L)$ is the product of the signs for
sorting $(K,Y,L)$ and $(L,K,Y)$, times
$\varepsilon(Y,L)\varepsilon(K,Y)$. Moving $L$ across $(K,Y)$
costs $(-1)^{k(k+b)}$. Diagonal conjugation by $\eta$ removes both
state signs. Up to the common factor
$(-1)^{a(r-a)+bc}F$, the block is $(-1)^k$ times the Kneser
disjointness matrix.

The Kneser spectrum~\cite[Theorem~9.4.3]{GR} before multiplication by $(-1)^k$ is
\[
 (-1)^j\binom{b+k-j}{k-j}
 \quad\text{with multiplicity}\quad
 \binom{b+2k}{j}-\binom{b+2k}{j-1},\qquad 0\le j\le k,
\]
where $\binom n{-1}=0$. To see which level contributes a unit,
consider the indicator that the state contains a fixed $j$-subset.
The disjointness matrix maps it to $\binom{b+k-j}{k-j}$ times the
indicator of disjointness from that subset. Inclusion--exclusion
contributes $(-1)^j$ on level $j$ modulo the indicators of smaller
subsets. On subsets of the $N$-set $H$, the map $U$ summing
one-element extensions satisfies $U^*U-UU^*=(N-2j)\operatorname{Id}$
at level $j$, by counting two-step paths. Hence $U$ is injective for
$j<N/2$. The level-$j$ indicators on $k$-sets have rank $\binom Nj$
and the successive quotient gives the displayed multiplicity.
At level $k$ the eigenvalue cancels the sign $(-1)^k$ from the port orders.

Every lower level vanishes modulo $\ell$, since
$\ell\mid\binom{\ell-1+k-j}{k-j}$ for $1\le k-j<\ell$. All unit
eigenvalues of the normalized blocks are therefore $+1$. Their total multiplicity is
\begin{equation}\label{eq:valuation-band-dimension}
 d=\binom ra\binom rc-\binom r{a-1}\binom r{c-1}
  =\binom ra\binom rc\,\frac{(r+1)(b+1)}{(r-a+1)(r-c+1)}.
\end{equation}
Indeed the first product counts all states. In each block one
subtracts $\binom{b+2k}{k-1}$ for the lower levels. Taken together,
these subtracted states are the pairs of sizes $a-1,c-1$: keep
$P,Q$ and choose their common part of size $k-1$ in $H$.
Taking the trace of the $m$th power now gives
\[
                 r!\,|W(G)|=F^m\,|d+\ell^m z_m|,
                 \qquad z_m\in\mathbb Z .
\]
A closed sequence counts each ordered colouring with its first input
fixed; the port factors above give its full alternating sign.

The two denominators in~\eqref{eq:valuation-band-dimension} are
$2\ell-1$ and $\ell+a$, both units. If $a=1$, both binomial
coefficients are units, $r+1=2\ell$ and $b+1=\ell$, so $v_\ell(d)=2$.
If $2\le a\le\ell-1$, each binomial coefficient has valuation one:
the top is $2\ell+a-2<\ell^2$, and both subtracted arguments
$a,c$ exceed its units digit $a-2$. Now $r+1$ is a unit and
$v_\ell(d)=3$. In the two cases $v_\ell(r!)$ is respectively one
and two. Since $F$ is a unit and $m\ge4$, the displayed trace has
valuation $v_\ell(d)$, proving the required upper bound.
For $r\ge3\ell-2$ the two factors at widths two and three in
\eqref{eq:factorial-content} are each divisible by $\ell$.
For $r\le2\ell-2$ the two-shift graph has unit count.
These implications and the valuation just proved give the odd-prime-square
criterion. At $\ell=2$ the same lower argument covers $r\ge4$,
the cubic multigraph bound in the proof of
Proposition~\ref{prop:cubic-divisor} covers $r=3$, and an even cycle
has unit count for $r=2$. For width two a split of $3\ell-2$ as $(\ell-1)+(2\ell-1)$
has factorial product of valuation one. Decreasing either part
gives the upper bound at smaller ranks. In any split of $r\ge3\ell-1$
both parts are at least $\ell$ or one is at least $2\ell$, so
each factorial product is divisible by $\ell^2$.
Theorem~\ref{th:stable-content} and the Gram identity give the
simple-graph and Specht assertions.
\end{proof}
At $(\ell,r)=(3,5)$ and $(3,6)$ the width-four witnesses have
$|W|=960$ and $24576$. The two-shift counts at the same width are
$12^3$ and $36^3$, respectively. At the first excluded rank
$r=2\ell-1$ the stated rectangular Schaper value also follows from
Fayers's second-layer criterion~\cite[Theorem~3.8]{Fayers} and
the necessary conditions for a third layer in \cite[Theorem~4.1]{JolliffeMartin}. At width two the full elementary divisors are known by K\"unzer and Nebe~\cite{KN}.

For $\ell=2,r=3$ the exact exponent is two by
Proposition~\ref{prop:cubic-divisor}; the corresponding rectangular
Schaper number three for $m\ge3$ also follows from
\cite[Theorems 3.3 and 3.4]{JolliffeMartin}.
For four rows Jolliffe and Martin obtained the lower bound
$\nu_2((4^4))\ge6$ in the proof of their Theorem~3.4
\cite{JolliffeMartin}; their use of column removal propagates this
bound to wider rectangles. Proposition~\ref{prop:quartic-divisor}
gives equality for all $m\ge4$ by the explicit cyclic witness.

\begin{corollary}[Specht lattices of bounded height]\label{cor:bounded-specht}
Let $G_\lambda$ be the gcd of the Gram entries of the integral Specht
lattice of shape $\lambda$. If $\lambda$ has at most $r$ rows and $H$
is the set of heights of its columns, then, with $g_1=N_1=1$,
\[
 G_\lambda\ \mid\ \prod_{h\in H} h!\,g_h
 \ \mid\ \prod_{h\in H}\operatorname{lcm}(1,\ldots,N_h).
\]
Thus the greatest common divisor of the Gram entries is bounded solely
in terms of the number of rows, uniformly in their lengths.
For fixed $\lambda$, pad it to $r$ parts and put
$\lambda[k]=(\lambda_1+k,\ldots,\lambda_r+k)$. The positive integers
$G_{\lambda[k]}$ eventually stabilize as $k$ increases.
\end{corollary}
\begin{proof}
Group the columns by their height. If $m_h$ have height $h$, their
shape in isolation is the rectangle $(m_h^h)$. For each group choose
a disjoint alphabet and any pair of tableaux on it; put the groups
beside one another. The inner product of the two resulting
polytabloids equals the product of the inner products of the chosen
pairs. Indeed column permutations act separately on these groups,
and two terms have the same row tabloid precisely when their row sets
agree on every alphabet. The gcd of all these products is the product
of the rectangular Gram gcds, so $G_\lambda$ divides that product.
The widthwise chain shows
$G_{(m_h^h)}=h!\,h_h(m_h)\mid h!\,g_h$. This proves the bound.
Removing the first column of $\lambda[k+1]$ gives $\lambda[k]$.
Fayers's column-removal theorem gives
$G_{\lambda[k]}\mid G_{\lambda[k+1]}$, and the same fixed bound for
all $k$ proves stabilization.
\end{proof}

\subsection{Independent tuples and whole rows}
\begin{corollary}[Independent rows in any ambient dimension]\label{cor:ambient}
Let $d\ge r$ and let $m$ independent $r$-tuples arrive in $K^d$. If a fixed $r$-regular incidence graph $D$ of width $m$ has $U(D)\ne0$ in $K$, the tuples can be placed online on $D$ with every output independent. In particular, nonvanishing in $K$ of the Alon--Tarsi signed count in order $n$ suffices for the online $n$-square in every ambient dimension $d\ge n$. This answers the last question of Bollen and Draisma~\cite[Section~5, p.~1011]{BD}.

For $r=p=\operatorname{char}K$, there is a placement of $p-1$ independent $p$-tuples in $K^d$ respecting any one prescribed occurrence per tuple at distinct destinations. That placement accepts every last independent $p$-tuple over every extension of $K$.
\end{corollary}
\begin{proof}
Fix an $r$-by-$d$ matrix $P$ of independent indeterminates before play and work over $K(P)$. For any independent $r$-tuple $A$, the polynomial $\det(PA)$ is nonzero, since $A$ has a left inverse. Apply Lemma~\ref{lem:rooted-board} to the projected tuples. Every selected output that is independent after applying $P$ is independent in $K^d$. For the square, Bollen and Draisma's online theorem~\cite[Theorem~2.2]{BD} applies over $K(P)$ whenever the signed Latin-square count is nonzero in $K$. This use of a generic projection is the standard representation of matroid truncation. For deterministic constructions see~\cite{LMPS}.

For the last assertion apply Theorem~\ref{th:hidden} to the first $p-1$ projected tuples. For an extension $K'/K$ use the embedding $K(P)\subseteq K'(P)$ with the same indeterminates. Every independent last tuple over $K'$ projects to a basis there. The matching uses only the labels of the original last tuple.
\end{proof}

Over $K=\mathbb F_q$ the fixed projection for inputs over $K$ can be implemented over $L=\mathbb F_{q^d}$. Identify $K^d$ with $L$ over $K$ and send $x$ to $(x,x^q,\ldots,x^{q^{r-1}})$. The Moore determinant is nonzero on every $K$-independent $r$-tuple: a nonzero linearized polynomial of degree at most $q^{r-1}$ cannot vanish on its $q^r$-element span. For $r<d$ the extension degree $d$ is optimal for such a fixed projection. Indeed, if $P$ is defined over $\mathbb F_{q^t}$, every nonzero word of $\ker P$ has coordinate span over $K$ of dimension at least $r+1$. Otherwise it belongs to the extension-field span of at most $r$ independent vectors of $K^d$. Write the kernel words as $t$-by-$d$ matrices over $K$. Then $t>r$ and deleting $r$ rows is injective on this space. Counting dimensions gives $t(d-r)\le(t-r)d$, or $t\ge d$. These are the Moore construction and the Singleton bound for the rank metric~\cite{Gab}.

\begin{corollary}[Independent parts of arbitrary rows]\label{cor:preserve-ranks}
Let $V$ be any vector space over a field of characteristic $p$. In each of
$p-1$ labelled $p$-tuples designate an independent subtuple, and prescribe
at most one occurrence from each tuple in distinct columns. A placement of
the known tuples respects the prescriptions and has the following property.
Given any last $p$-tuple and any independent subtuple of it, one can place
the last tuple so that in every column all designated vectors are independent.
In particular a single placement of arbitrary known tuples accepts every
last tuple $B$ with
\[
             \sum_c\operatorname{rk} C_c\ge
              \sum_{i<p}\operatorname{rk} A_i+\operatorname{rk} B .
\]
Both assertions hold after any field extension.
\end{corollary}
\begin{proof}
Choose $p$ private auxiliary vectors for each row, all independent modulo
$V$. Replace each undesignated entry by its private auxiliary vector.
The augmented known rows are independent $p$-tuples. Apply
Corollary~\ref{cor:ambient}, using the same ambient space for the prospective
last row. When that row is designated, perform the same replacement and
complete it. Restoring the original entries preserves all designated
independent subsets in the columns. Choosing a basis among the entries of
each row gives the rank inequality. If $V$ is infinite-dimensional,
one may send a basis of $V$ and the auxiliary vectors to columns of algebraically
independent $p$-tuples over a rational function field, as in the finite-dimensional
projection proof. Each independence test involves only finitely many variables.
\end{proof}

\begin{theorem}[Whole rows from a smaller online square]\label{th:whole-prefix}
Let $k\le n\le d$. Suppose the online $k$-dimensional square can be solved over a purely transcendental extension $K(T)$ with $kd$ independent parameters. Then $k$ arriving lists of $n$ independent vectors in $K^d$ can be placed as entire rows, irrevocably, so that the $n$ columns are independent. For $n\ge2$, let $E_{n-1}$ and $O_{n-1}$ count the even and odd Latin squares of order $n-1$. If $E_{n-1}-O_{n-1}$ is nonzero in $K$, the conclusion holds for $k=n-1$. In characteristic zero one can always take $k$ equal to the greatest prime at most $n+1$, minus one, so the number of whole rows placed is $n-O(n^{0.52-c})$.
\end{theorem}
\begin{proof}
Reserve $n-k$ columns and fix the generic $k$-by-$d$ projection over $K(T)$ for the others. At row $j\le k$, each reserved column spans a $(j-1)$-space and therefore forbids at most $j-1$ of the $n$ new vectors. Even after choices for the other reserved columns, at least $n-(j-1)-(n-k-1)=k-j+2$ vectors remain available in each. Fill these columns successively. The remaining $k$ vectors stay independent under the generic projection. Feed them as the next basis to the $k$-square strategy, placing their original occurrences in its chosen order. Thus every column is independent after each row. For the final assertions apply Bollen and Draisma~\cite[Theorem~2.2]{BD}, Glynn~\cite{Glynn}, and the prime-interval estimate of Li~\cite[Theorem~3]{LiGap}.
\end{proof}

Bollen and Draisma ask in the first paragraph of their final section whether a combinatorial conjecture guarantees online success through the penultimate row in odd dimension~\cite[p.~1011]{BD}. Theorem~\ref{th:whole-prefix} gives the ordinary Alon--Tarsi conjecture one order lower as such a condition. Their odd-square adversary shows that whenever this condition holds in characteristic zero and $n\ge3$ is odd, $n-1$ is the \emph{largest} guaranteed number of whole rows over $\mathbb C$. This includes every odd $n$ for which $n$ or $n-2$ is prime, and every odd $n\le119$: Juenemann~\cite[Theorems~1.1--1.3]{Juenemann} gives the even orders through $118$. Their separately numbered Problem~5.1 concerns matroids revealed row by row without a supplied representation.

\section{Whole rows from matroid rank queries}\label{sec:rank-oracle}
In Problem~5.1 of Bollen and Draisma~\cite{BD} the player sees the ranks of all subsets revealed so far. A later extension may realize the same old restriction in a way the player could not distinguish. Pebody's example in the Polymath~12 discussion~\cite{Pebody} uses a common line to obstruct one entry of the next basis. A single intersection can prevent several matches. Its rank determines how many elements of an incoming independent set it can contain.

For one further row the relevant flats are the closures of the columns.
Their intersections give a matching criterion even when the future
basis and the columns have elements in common.

\begin{proposition}[Matching a last basis to column flats]\label{prop:last-basis-deficiency}
Let $M$ be a rank-$n$ matroid. Each of $n$ independent columns can
receive one element, and $H_c$ denotes the closure of column $c$.
For $J\subseteq[n]$ put $X_J=\bigcap_{c\in J}H_c$, taking
$X_\varnothing=E(M)$. Every incoming basis permits at least
\[
                  n-\max_{J\subseteq[n]}
                    \bigl(|J|+r(X_J)-n\bigr)
\]
independent additions to distinct columns. Some basis attains this
minimum. In particular every basis can be placed in full precisely
when $r(X_J)\le n-|J|$ for all $J$.

More generally, for an independent incoming $k$-set, $0\le k\le n$,
the worst-case maximum number of matches is
\[
 \min_{J\subseteq[n]}\bigl(n-|J|+\max(0,k-r(X_J))\bigr).
\]
If the $H_c$ are modular hyperplanes of $M$, the minimum is
$\max(0,k-r(X_{[n]}))$ in every rank-preserving matroid extension
of $M$, and an incoming $k$-set from $M$ attains it. In particular,
for a whole basis in a full vector space the minimum is the rank of
the matrix of column normals, including when it is singular. A basis
containing a basis of their common kernel attains the minimum.
\end{proposition}
\begin{proof}
Join each column $c$ to the elements of the incoming independent
set $I$ outside $H_c$. A set $J$ of columns has $k-|I\cap X_J|$
neighbours. By Hall's theorem~\cite{Hall}, the maximum matching size
is $\min_J(n-|J|+k-|I\cap X_J|)$. The largest possible intersection
with $X_J$ has size $\min(k,r(X_J))$: take an independent set of this
size in $X_J$ and extend it to $k$ elements. Minimizing over $J$ gives
the formula, whose case $k=n$ is the basis assertion.

A modular hyperplane $H$ satisfies $r(X)-r(X\cap H)\le1$ for every
flat $X$, by the modular rank equality for $H,X$. Adding a column to
$J$ therefore increases $\max(0,k-r(X_J))$ by at most one, so
$J=[n]$ is a minimizer.

Write $\overline X$ for the closure of an old flat in a rank-preserving
extension. If $H$ is modular in $M$, submodularity in the extension gives
\[
 r(\overline X\cap\overline H)\le r(X)+r(H)-r(X\vee H)=r(X\cap H).
\]
The left-hand flat contains $\overline{X\cap H}$, so they coincide.
Successive intersections therefore give
$\bigcap_{c\in J}\overline H_c=\overline{X_J}$ for every $J$.
All ranks in the formula are unchanged, and the old minimizing input
still attains the bound. All hyperplanes in a projective geometry are
modular. For vectors their full intersection is the common kernel,
and rank--nullity gives the asserted value at $k=n$.
\end{proof}

For a uniform old restriction, submodularity bounds the ranks of the common flats from the column sizes alone. An extension over any prescribed infinite field attains the bound.

\begin{theorem}[The next basis after a uniform restriction]\label{th:uniform-prefix}
Suppose that the old labelled occurrences occupy $n$ columns of sizes $n>c_1\ge\cdots\ge c_n\ge0$ and form the uniform matroid $U_{n,\sum_i c_i}$. Put
\[
 b_j=\max\{0,c_{j-1}+c_j-n\}\quad(2\le j\le n),\qquad
 D=\max\bigl(\{0\}\cup\{j-n+b_j:2\le j\le n\}\bigr).
\]
Every next basis in every rank-preserving extension admits $n-D$ independent column extensions. Some incoming basis attains this minimum even if the adversary must realize the extension over a prescribed infinite field. In particular, after $t<n$ complete uniform rows, the exact loss is $\max(0,2t-n)$.
\end{theorem}
\begin{proof}
Fix a rank-preserving extension. For a set $J$ of $j$ columns whose common flat has rank $b$, at most $b$ elements of an incoming basis are blocked by every column of $J$. Their neighbourhood therefore satisfies $j-|N(J)|\le j-n+b$ (Proposition~\ref{prop:last-basis-deficiency}). For $j\ge2$ let $C,C'$ be the two smallest selected columns. Uniformity gives
\[
 r(\operatorname{cl}C\cap\operatorname{cl}C')
 \le |C|+|C'|-\min(n,|C|+|C'|)\le b_j.
\]
A single column always has a neighbour, so Hall's theorem gives at least $n-D$ independent extensions. This is sharp when $D=0$, since the uniform restriction is representable over every infinite field.

For sharpness assume $D>0$, choose a maximizing $j$, and fix a $b_j$-space $L$ in $K^n$. Choose $c_i$-spaces $F_i$ in general position subject to $L\subseteq F_i$ for $i\le j$. Any two of the first $j$ spaces span $K^n$: their two dimensions modulo $L$ sum to at least $n-b_j$. A family with at most one of the first $j$ spaces has sum of dimension $\min(n,\sum c_i)$, since all its other spaces are unrestricted. For a collection of at most $n$ old positions these two cases verify the rank inequality for every subcollection, since at most $c_i$ positions belong to column $i$. Rado's independent transversal theorem~\cite{Rado} supplies independent representatives for any set of at most $n$ old positions, when a position in column $i$ must draw its vector from $F_i$. Simultaneous independence for all these choices is a finite intersection of nonempty Zariski-open conditions on the old vectors and holds over every infinite $K$. The resulting representation preserves the disclosed uniform restriction. Extend a basis of $L$ to the next basis. Its $b_j$ elements in $L$ are unavailable to all $j$ selected columns, giving deficiency at least $j-n+b_j=D$.
\end{proof}

At $t=\lfloor n/2\rfloor+1<n$, this realizes Pebody's half-rank upper bound over $\mathbb R$. With coordinates supplied, Theorem~\ref{th:whole-prefix} gives $n-O(n^{0.52-c})$ complete rows in characteristic zero.

For two independent columns $C,D$ of length $t$, put $F=\operatorname{cl}(C)$, $G=\operatorname{cl}(D)$, $H=\operatorname{cl}(C\cup D)$ and $L=F\cap G$. Then
\[
                 r(L)\le 2t-r(H).
\]
There are three ways to assign two elements of the next basis to this pair. To raise its union rank by two, use the rank-two truncation of $M/H$. To raise it by at least one, use the rank-two truncation of the partition matroid with loops in $L$, one class on $H\setminus L$, and singleton classes outside $H$. An independent two-set has one element outside $H$ and another outside $L$. Assign the latter to a column it extends; the former fits either column. When the union rank is already sufficient, use the transversal matroid of the two columns, with an element adjacent to each column it extends. These matroids are restricted to the incoming basis. In the third case, $X$ has rank two whenever both columns have a neighbour in $X$ and at least two elements of $X$ lie outside $L$.

\begin{figure}[tbp]
\centering
\begin{tikzpicture}[head/.style={font=\small\bfseries,anchor=west,text=inkblue},
 labela/.style={font=\footnotesize,anchor=west}, val/.style={font=\footnotesize},
 x=1cm,y=1cm]
\node[head] at (0,0) {Pair ranks after three rows in rank eleven};
\node[labela] at (0,-.52) {Each box represents two columns. The last column stands alone.};
\foreach \i/\u/\v/\b/\c in {0/6/8/2/inkblue,1/6/8/2/inkblue,2/6/7/1/softteal,3/5/6/1/softteal,4/4/5/1/softteal}{
\pgfmathsetmacro{\x}{1.38+1.27*\i}
\draw[draw=\c!80,fill=\c!11,rounded corners=1.5pt] (\x-.45,-1.23) rectangle (\x+.45,-.77);
\node[val] at (\x,-1) {$\u$};
\draw[-{Latex[length=3pt]},\c!90] (\x,-1.34)--(\x,-1.70);
\node[val,text=\c] at (\x+.35,-1.53) {\scriptsize $+\b$};
\draw[draw=\c!80,fill=\c!11,rounded corners=1.5pt] (\x-.45,-2.29) rectangle (\x+.45,-1.83);
\node[val] at (\x,-2.06) {$\v$};}
\node[labela] at (0,-1) {$t=3$};
\node[labela] at (0,-2.06) {$t=4$};
\node[val] at (8.08,-1) {$3$};
\draw[-{Latex[length=3pt]},black!55] (8.08,-1.34)--(8.08,-1.70);
\node[val] at (8.08,-2.06) {$4$};
\draw[black!25] (0,-2.64)--(11.7,-2.64);
\node[head] at (0,-3.08) {Testing the union inequality on five incoming elements};
\node[labela,anchor=east] at (1.00,-3.71) {$r_i(X)\ge$};
\foreach \i/\w/\c in {0/0/inkblue,1/0/inkblue,2/1/softteal,3/1/softteal,4/2/softteal}{
 \pgfmathsetmacro{\x}{1.38+1.27*\i}
 \node[val,draw=\c!75,fill=\c!10,rounded corners=1pt,minimum width=.65cm] at (\x,-3.71) {$\w$};}
\node[val,draw=black!50,minimum width=.65cm] at (8.08,-3.71) {$1$};
\node[labela] at (8.88,-3.71) {sum $=5$};
\node[labela] at (0,-4.34) {The pair of rank four contributes one, and the singleton brings the sum to five.};
\end{tikzpicture}
\caption{One transition in Theorem~\ref{th:oracle-half}. Each arrow gives the required increase in the rank of a pair, except at the far right, which is a single column. The bottom line tests these same groups on a set $X$ of size five. Only the last three pairs and the singleton are needed for $\sum_i r_i(X)\ge |X|$.}
\label{fig:oracle-half}
\end{figure}
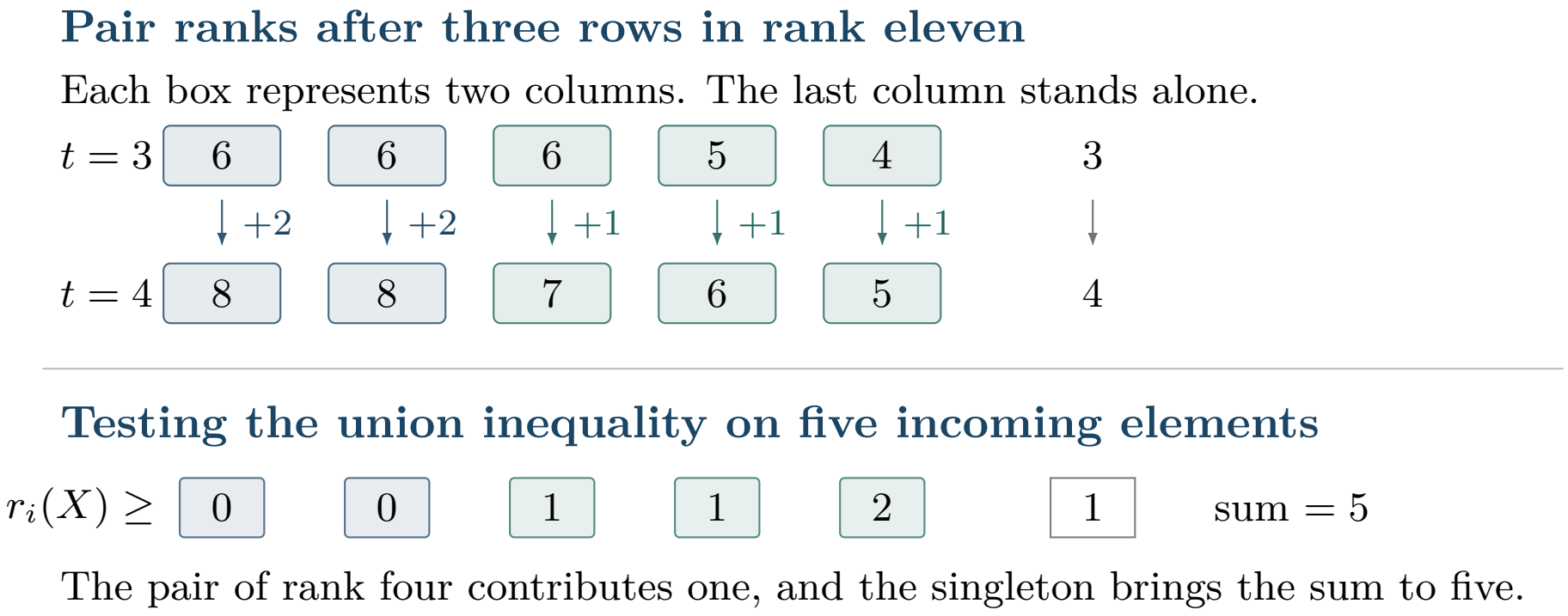

\begin{proof}[Proof of Theorem~\ref{th:oracle-half}]
Let $n=2m+1$ and $m\ge1$. Partition the columns into $m$ pairs and one singleton. After $t$ rows require $m-t+1$ pairs with $2t$ independent entries apiece. Label the remaining pairs $d=1,\ldots,t-1$ and require union rank at least $2t-d$ in pair $d$. Every first row satisfies these bounds.

For the next move give one independent pair the temporary label $0$. The $m-t$ unlabelled pairs must gain two in union rank. Each labelled pair at its bound must gain one. An already larger pair uses its two ordinary slots. For the singleton, truncate the contraction by its old column to rank one. After the move each label $d$ becomes $d+1$, giving the required bound $2(t+1)-(d+1)$. Figure~\ref{fig:oracle-half} shows one transition.

For Edmonds's union theorem we must show $\sum_i r_i(X)\ge x$ for each $X\subseteq B$ of size $x$, where $r_i$ is the rank of the matroid assigned to group $i$. Pair $d$ contributes at least one when $x>d$, since $r(L)\le d$. For $x>t$ it contributes two whenever $x>2t-d$. Indeed a pair at its bound sees an element outside $H$, and a pair above its bound has both columns available. In either case at least two members of $X$ lie outside $L$, since $d\le t-1$. The corresponding lower bounds sum as follows.
\[
\begin{array}{c|l}
 1\le x\le t & \text{the $x$ labels $0,\ldots,x-1$ each contribute one}\\
 t<x\le2t & \text{$t$ labels give one each, $x-t-1$ give a second, and the singleton gives one}\\
 x=2t+1 & \text{the $t$ labelled pairs and the singleton give $2t+1$}\\
 x\ge2t+2 & \text{every pair gives two and the singleton gives one.}
\end{array}
\]
In the last line an unlabelled pair has contraction rank at least $x-2t$. Edmonds's union theorem~\cite{Union} assigns all of $B$. The quotas sum to $n$, so every pair receives two entries. This works through $t=m$ and hence places $m+1$ rows.

The guarantee is nondecreasing in the rank. If $k$ rows are attainable in rank $s$, with $k\le s$, reserve $n-s$ columns in rank $n>s$. At row $j\le k$ each reserved column forbids at most $j-1$ elements, so it can be filled greedily after the other reserved choices. The remaining $s$ elements form a basis in the rank-$s$ truncation. Thus rank $2m-1$ yields $m$ rows in rank $2m$. Theorem~\ref{th:uniform-prefix} gives the upper bound for $n\ge3$. Rank one is immediate and rank two admits two rows by Hall's theorem. Appendix~\ref{sec:even-examples} proves the upper value in even ranks four through twelve.
\end{proof}

With one additional output column the upper value is also available at every even rank $n=2m$. Adjoin a common coloop to each arriving basis and apply the odd-rank theorem in rank $2m+1$. Remove its $m+1$ occurrences from the irrevocable assignments: they occupy distinct columns, and each row now places its $2m$ original elements in $2m+1$ columns, leaving one vacancy.
\begin{proposition}[The exact obstruction to a paired move]\label{prop:even-pair-test}
In rank $2m$ suppose the pairs meet the bounds in the preceding proof after $1\le t<m$ rows. Write $H_1,\ldots,H_{t-1}$ for the flats of the labelled pairs and $\mathcal F$ for the flats of the $m-t+1$ pairs with $2t$ independent entries. Form the following list from the disclosed restriction.
\begin{enumerate}
\item If the flats in $\mathcal F$ all coincide, list their common flat at index $0$.
\item For $1\le d<t$, list $H_d$ if $r(H_e)=2t-e$ for $1\le e\le d$ and $H_d$ is contained in every member of $\mathcal F$ and in $H_1,\ldots,H_{d-1}$.
\end{enumerate}
The listed flats form a strictly decreasing chain. In any rank-preserving extension, the prescribed paired move fails exactly when the incoming basis contains a basis of the closure of a listed flat. Its matroid-union deficiency is then one. The chain depends only on the old ranks and containments. It is empty precisely when this move works against every next basis in every extension, for any choice of the independent pair receiving label zero.
\end{proposition}
\begin{proof}
Use the odd-rank count without the singleton. It gives full rank for $x\le t$ and $x\ge2t+2$. At $x=2t+1$ at least one unlabelled pair contributes, because $t<m$. For $t<x\le2t$ the count guarantees $x-1$. Put $d=2t-x$. Equality requires zero from every unlabelled pair and exactly one from each pair $e\le d$; pairs $e>d$ already contribute two. An unlabelled pair contributes zero precisely when $X$ is in its flat. Since $x>t$, a labelled pair at index $e\le d$ contributes exactly one precisely when its old rank is $2t-e$ and its flat contains $X$. Indeed an ordinary pair supplies two, whereas a pair required to gain one can use two elements as soon as one lies outside its flat. The pair at $d$ has rank $x$, so $X$ spans its flat. These necessary conditions are also sufficient, and give exactly the stated list, regardless of the temporary choice of label zero. Each later listed flat lies in every earlier one and has smaller rank. Old ranks and containments persist in an extension. Conversely, a basis of a listed flat extends to a basis in the already disclosed matroid, so each listed obstruction can occur even there.
\end{proof}

Geelen and Humphries prove the offline square theorem for paving matroids~\cite{GH}. In the following online result only the initial labelled restriction must be paving.
\begin{corollary}[The upper value after a paving initial segment]\label{cor:even-connected-prefix}
In rank $2m$, one can place $m+1$ whole rows irrevocably if the first $s=\lceil m/2\rceil$ rows have a paving restriction on their $2ms$ labelled occurrences: every set of fewer than $2m$ occurrences is independent, with repeated elements represented by parallel copies. These $s$ rows may be placed arbitrarily. All later bases and rank-preserving extensions are unrestricted. The number $m+1$ is sharp for this class, since the uniform restriction in Theorem~\ref{th:uniform-prefix} can be disclosed through $m+1$ rows when $m\ge2$.

More generally, after $1\le s\le m$ independent rows let $P_1,\ldots,P_m$ be the unions of an ordered partition of the columns into pairs. It suffices that
\[
 r(P_i)\ge\min\{2s,s+i\}\quad(1\le i\le m),\qquad
 \forall i<m\quad \exists j>i\quad r(P_i\cup P_j)\ge2m-1.
\]
In particular, if all pairs have $2s$ independent entries, the second condition can be achieved by ordering whenever the graph of the indicated joint ranks is connected.
\end{corollary}
\begin{proof}
At time $t=s$ give pair $i<s$ label $s-i$. For $s\le t<m$, choose pair $t$ for label zero and leave $t+1,\ldots,m$ unlabelled. If flat $i\le t$ were listed by Proposition~\ref{prop:even-pair-test}, it would be contained in the flat of its later neighbour $j$, whose current rank is at most $2t\le2m-2$. Their joint rank has been at least $2m-1$ since time $s$, so the list is empty. This places the next row and gives the same labelling at time $t+1$. At time $m$, every $x$-element subset of the next basis has a neighbour in each of the first $x$ pairs in order of decreasing union rank for $1\le x\le m$. Their column intersections have ranks at most $0,\ldots,x-1$. For $x>m$ every column is available. Hall's theorem places row $m+1$.

In a connected graph, order the vertices of a spanning tree with children before parents. For the paving prefix, $2s\le2m-1$ and $4s\ge2m-1$ when $m\ge2$. Thus every pair has $2s$ independent entries and each two distinct pairs have joint rank at least $2m-1$. For $m=1$ the first row is itself a basis.
\end{proof}

For example, in rank six take the rows
\[
 (e_1,e_2\mid e_3,e_4\mid e_5,e_6),\qquad
 (e_3,e_4\mid e_1,e_2\mid e_6,e_1+e_5).
\]
The pair ranks are $4,4,3$. The first two pairs span the same four-dimensional flat. If the third row repeats the first, its first four elements receive total rank at most $0+1+2=3$ in the prescribed matroid union, whichever of the two independent pairs takes label zero. The first two rows meet the paired rank requirements. The construction of Theorem~\ref{th:oracle-six} enforces the additional condition that any two of its old pair sets span.
\begin{proposition}[Rank requirements on nested groups of columns]\label{prop:laminar-slots}
After an independent placement in each column, let a rooted tree organize
the columns into groups, with columns as leaves and each parent's children
partitioning its group. Write $S_G$ for the union of the old entries in
group $G$, and prescribe a gain $0\le g_G\le |G|$ in its union rank when
the next row is placed. Take $g_G=1$ for a single column. There is a
matroid on the arriving basis whose bases of size equal to the number
of slots are precisely the sets admitting a placement with all the
prescribed rank gains. Its rank function is obtained recursively using
matroid union and minima.
\end{proposition}
\begin{proof}
At a leaf use the rank-one truncation of $M/S_G$. At an internal
group take the union $P_G$ of the child matroids and write
$q_G(X)=r(X\cup S_G)-r(S_G)$, $h_G=|G|-g_G$.
Declare $I$ independent in $N_G$ if it is independent in $P_G$ and
$|I|-q_G(I)\le h_G$. Subsets preserve both conditions.
Whenever $I$ has fewer elements than slots, any element outside
$\operatorname{cl}(S_G\cup I)$ fits a vacant slot in a child allocation
of $I$. Along the path to that slot it increases all relevant contraction
ranks by one and leaves the differences between cardinality and rank
unchanged. Now take independent $I,J$ with $|I|<|J|$. If
$|I|-q_G(I)<h_G$, exchange in $P_G$ gives an augmentation. Otherwise
$q_G(J)>q_G(I)$, so an element of $J$ outside
$\operatorname{cl}(S_G\cup I)$ augments $I$. This proves the matroid
axioms. In fact
\[
 r_{N_G}(X)=\min\{r_{P_G}(X), h_G+q_G(X)\}.
\]
For a maximal independent $I\subseteq X$, if the bound $h_G$ is slack
then $I$ spans $X$ in $P_G$. If it is tight, either $I$ fills every
slot or no element of $X$ lies outside $\operatorname{cl}(S_G\cup I)$,
giving respectively the first or the second term. The reverse bounds
are immediate. At full occupancy of a group the cardinality condition
is precisely $q_G(I)\ge g_G$. A full root placement fills every child,
so induction proves the assertion.
\end{proof}

\begin{corollary}[Online placement from the rank function of a regular matroid]\label{cor:regular-online}\label{par:regular-oracle}
Suppose that successive bases of a regular matroid of rank $n$ are disclosed through their ranks alone. Whenever the numbers $E_n$ and $O_n$ of even and odd Latin squares of order $n$ differ, all $n$ rows can be placed irrevocably. This includes $n=p-1$ and $n=p+1$ for any odd prime $p$, and every even $n\le118$. Under $E_n\ne O_n$, only the first $n-1$ bases need belong to the regular restriction: their online placement accepts every last basis in every characteristic-zero representable rank-preserving extension. More precisely, it has a computable integer $1\le d\le n^{n/2}$ and accepts every such representable extension in characteristic $\ell\nmid d$. At $n=q-1$ for a prime $q$, one may arrange that $q\nmid d$. By retaining at most $\max(n-2,0)$ additional projective points after the prefix, the same placement accepts every last basis in every rank-preserving matroid extension of the enlarged configuration. In every rank the player can place $q-1$ whole rows, where $q$ is the largest prime at most $n+1$. Thus $n-O(n^{0.52-c})$ rows can always be placed, for a computable $c>0$.
\end{corollary}
\begin{proof}
Every online strategy for vectors over $\mathbb Q$ transfers to this setting. After each disclosure, represent the growing restriction over $\mathbb Q$. The uniqueness of representations of binary matroids over a fixed field~\cite[Proposition~6.6.5]{Oxley} identifies its old columns with the vectors used on the preceding move, up to a change of coordinates and individual nonzero scalings. Apply the change of coordinates and rescale the old columns. The resulting representation extends the one already used by the strategy. To construct it from ranks, take the first basis as coordinates. The fundamental circuits give the nonzero positions of each column. Enumerate their signings until the matrix is totally unimodular and has the disclosed ranks. Such a signing exists by regularity.

Apply Bollen and Draisma's online Alon--Tarsi implication~\cite[Theorem~2.2]{BD} over $\mathbb Q$. The stated orders follow from Glynn, Drisko and Juenemann~\cite{Glynn,DriskoPlus,Juenemann}. The all-rank bound follows from Theorem~\ref{th:whole-prefix}. The same transfer gives all the incidence graphs of Theorem~\ref{th:allranks-front} for regular matroids.

Before the last basis arrives the rational cofactor matrix must already be invertible: a rational basis containing a nonzero kernel vector would defeat the vector strategy. In a totally unimodular realization its cofactor entries lie in $\{0,1,-1\}$. Thus $d=|\det H|$ is positive and Hadamard's inequality gives $d\le n^{n/2}$. Theorem~\ref{th:regular-spectrum} gives the asserted characteristics, and a matching from rank queries places the last row. In rank $q-1$, run the strategy of Theorem~\ref{th:allranks-front} on the reduction modulo $q$ to obtain $q\nmid d$. Theorem~\ref{th:extension} gives the projective points over $\mathbb Q$; rank one is immediate.
\end{proof}

\section{Online squares with structured bases}
\label{sec:splittings}

To use the integral form $G_p$ online, it suffices to know how one
slot in each of $p-1$ unseen rows will be filtered. The remaining
vectors in those rows can still be chosen after earlier placements.

\begin{theorem}[Bases with prescribed direct summands]\label{th:split-online}
Let $V$ have prime dimension $p$ over a field of characteristic $p$.
For each of $p-1$ input colours $i$, prescribe a different output
column $c_i$ and a decomposition $V=U_i\oplus W_i$, with
$0<\dim U_i<p$. When colour $i$ arrives, its basis may be any union
of a basis of $U_i$ and a basis of $W_i$. One further colour may
present an arbitrary basis. The rows can be placed irrevocably, in
any order, so that all columns are transversal bases and colour $i$
puts a vector of $U_i$ in column $c_i$. The choice of each arriving
basis may depend on the entire placement so far.
\end{theorem}

\begin{proof}
Take first $p$ odd. Number the filtered colours and columns so that
$c_i=i$ for $i<p$, and denote by $T_i$ the projection onto $U_i$
along $W_i$. Write $T_i^{[i]}$ for the operation of applying $T_i$
to tensor slot $i$ of row $i$, and put $T_p^{[p]}=1$ on the
unrestricted row. By the evaluation of $G_p$ in
Section~\ref{sec:core-congruence}, the contraction of the $p$ row
tensors $T_i^{[i]}\Omega$ against the column determinants is
\[
             (-1)^{(p+1)/2}\prod_{i<p}\dim U_i\ne0 .
\]
Suppose the already placed rows have been fixed and the contraction
with the remaining row tensors is still nonzero. Let the next row
have basis matrix $B=(b_1,\ldots,b_p)$. Replacing its tensor by
$T_i^{[i]}B^{\otimes p}\Omega$ multiplies the contraction by
$\det B$. For a filtered row the expansion is
\[
 T_i^{[i]}B^{\otimes p}\Omega
 =\sum_{\substack{\sigma\in S_p\\ b_{\sigma(i)}\in U_i}}
       \sgn(\sigma)\,
       b_{\sigma(1)}\otimes\cdots\otimes b_{\sigma(p)} .
\]
The unrestricted row has the same expansion over all $\sigma$. At
least one placement therefore leaves a nonzero contraction for the
remaining rows. Choose it immediately. At the end the contraction
is the product of the column determinants. In dimension two, the
filtered row consists of one vector on each of two given lines.
Its assignment is prescribed before either row arrives. Every basis
of the plane can be matched to complete these two lines.
\end{proof}

In characteristic zero the same strategy applies wherever
$G_p(T_1,\ldots,T_{p-1})\ne0$. For fixed summand dimensions this is
a nonempty Zariski-open condition. Coordinate projections have integer
traces between $1$ and $p-1$, so their contraction is nonzero modulo $p$.
The same reduction proves nonvanishing for rational projections
integral at $p$ in any common basis, also after scalar extension.

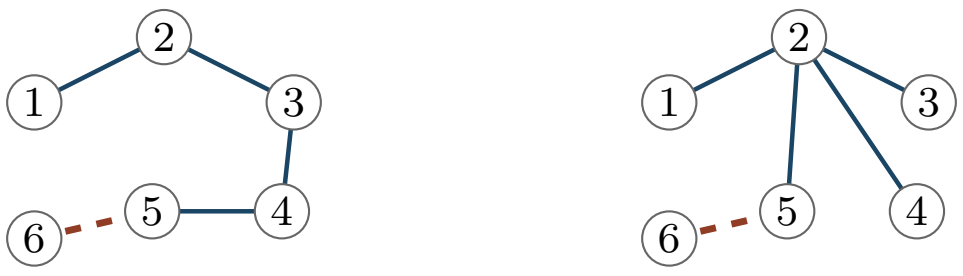
\begin{figure}[htbp]
\centering
\begin{tikzpicture}[x=0.78cm,y=0.72cm,
v/.style={circle,draw=black!60,fill=white,inner sep=1.25pt,font=\scriptsize},
ordinary/.style={draw=inkblue,line width=0.85pt},
announced/.style={draw=treered,line width=1.3pt,dashed}]
\foreach \shift/\choice in {0/1,4.2/2}{
 \begin{scope}[xshift=\shift cm]
 \coordinate (n1) at (0,1); \coordinate (n2) at (1.1,1.6);
 \coordinate (n3) at (2.2,1); \coordinate (n4) at (2.1,0);
 \coordinate (n5) at (1,0); \coordinate (n6) at (0,-.25);
 \ifnum\choice=1
   \draw[ordinary] (n1)--(n2)--(n3)--(n4)--(n5);
 \else
   \draw[ordinary] (n2)--(n1) (n2)--(n3) (n2)--(n4) (n2)--(n5);
 \fi
 \draw[announced] (n6)--(n5);
 \foreach \i in {1,...,6}{\node[v] at (n\i){\i};}
 \end{scope}}
\end{tikzpicture}
\caption{A path and a branching tree compatible with the same announcement
$(6,5)$. The dashed edge gives the line $\langle e_6-e_5\rangle$.
In either tree the solid edges span the hyperplane of edges avoiding vertex~$6$.
It is this decomposition that is needed before the tree arrives.}
\label{fig:leaf}
\end{figure}

\subsection{Spanning trees with prescribed edges}\label{sec:trees-prescribed}
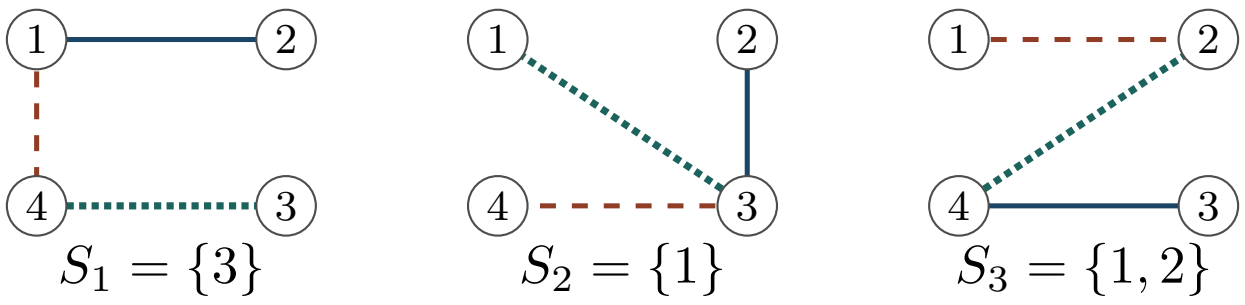
\begin{figure}[htbp]
\centering
\begin{tikzpicture}[x=1cm,y=1cm,base/.style={line width=.95pt},v/.style={circle,draw=black!70,fill=white,inner sep=1.6pt,font=\scriptsize},border/.style={draw=inkblue,line width=.85pt},late/.style={draw=softteal,line width=1.35pt,densely dotted}]
\foreach \k/\dx/\i/\j/\l/\m/\s/\t/\side in {1/0/1/2/1/4/3/4/3,2/3.05/2/3/3/4/1/3/1,3/6.1/3/4/1/2/2/4/{1,2}}{
\begin{scope}[shift={(\dx,0)}]
\coordinate (a1) at (0,1.1);\coordinate (a2) at (1.65,1.1);\coordinate (a3) at (1.65,0);\coordinate (a4) at (0,0);
\draw[base,inkblue] (a\i)--(a\j);
\draw[base,treered,dashed] (a\l)--(a\m);
\draw[late] (a\s)--(a\t);
\foreach \v in {1,2,3,4}{\node[v] at (a\v){\v};}
\node[font=\small] at (.825,-.42) {$S_{\k}=\{\side\}$};
\end{scope}}
\end{tikzpicture}
\[
 H=\begin{pmatrix}0&0&1\\1&0&0\\1&1&0\end{pmatrix},\qquad
 B=(e_1-e_3,\ e_2,\ e_3),\qquad
 HB=\begin{pmatrix}-1&0&\boldsymbol{1}\\\boldsymbol{1}&0&0\\1&\boldsymbol{1}&0\end{pmatrix}.
\]
\caption{From forests to a matching at $p=3$. The solid and dashed edges come from two known paths. In each forest $S_j$ is the component avoiding vertex $4$, so its indicator gives row $j$ of $H$. For the last tree $13,24,34$, the bold entries assign the dotted edges $34,13,24$ to the three forests. Invertibility of $H$ gives a matching for every last tree.}\label{fig:cuts}
\end{figure}

A spanning tree on $p+1$ vertices gives a basis in characteristic $p$ by taking its oriented incidence vectors and deleting one fixed vertex coordinate. Consecutive leaf deletions give determinant $\pm1$ for a tree, while a cycle gives a linear dependence. Theorem~\ref{th:hidden} therefore partitions $p-1$ arbitrary spanning trees into $p$ two-component forests that accept every last tree. Any one edge per known tree can be sent to its prescribed destination. Figure~\ref{fig:cuts} gives an example.

\begin{corollary}[Spanning trees on arrival]\label{th:unmarked-preview}
Let $p$ be an odd prime. Take $p$ spanning trees on the same $p+1$ vertices. The first tree may already be placed in any order. Before placing the second, announce one leaf and its neighbour in each of trees $3,\ldots,p-1$. Every tree can be placed irrevocably on arrival so that the outputs are $p$ rainbow spanning trees. Subject to its own announcement, each tree may be chosen after inspecting every earlier placement.
\end{corollary}

\begin{corollary}[Prescribed edges on arrival]\label{th:tree-advice}
For any prime $p$, mark any edge of the first tree when it arrives. Before placing that tree, announce one leaf and its neighbour in each of trees $2,\ldots,p-1$. Prescribe distinct destinations for the $p-1$ marked edges. There is an irrevocable placement respecting them all and accepting every last tree.
\end{corollary}

For $p=7$, the strategy of Corollary~\ref{th:unmarked-preview} uses four ordered pairs of vertex names on eight vertices. Each pair permits $7^5=16{,}807$ trees, since deleting the named leaf leaves an arbitrary tree on seven vertices. The second and seventh trees are unrestricted. Through seven vertices, spanning trees admit a fully undisclosed strategy at every feasible width (Corollary~\ref{cor:small-graphic}). At order six, precisely seven three-row configurations satisfy Bollen's conditions and still lose (Theorem~\ref{th:seven-exceptions}).

\begin{proof}[Proof of Corollary~\ref{th:tree-advice}]
Use reduced incidence vectors on the $p+1$ vertices. For each
announced leaf $x_i$ with neighbour $y_i$, the edge $x_iy_i$
spans a line complementary to the hyperplane of edges avoiding $x_i$.
All other edges of that tree must form a tree on the remaining
vertices (Figure~\ref{fig:leaf}), so these data determine its decomposition in
Theorem~\ref{th:split-online}. In the known first tree any marked edge and the span of the remaining
edges give the required complementary pair. Apply Theorem~\ref{th:split-online}
over $\mathbb F_p$ with the last row unrestricted. The same argument
allows an arbitrary internal edge in a middle tree if its two vertex
sets after deletion are announced together with the edge. The
edges internal to the two sets span the required hyperplane.
\end{proof}

\begin{proof}[Proof of Corollary~\ref{th:unmarked-preview}]
Fix the assignment of the first tree. At the arrival of the second
tree both are known, so choose an edge of each and form their two
line--hyperplane decompositions. Give the $p-1$ filtered rows
arbitrary distinct destinations for their marks, apply
Theorem~\ref{th:split-online}, and carry its strategy through the
two known rows. Relabel all output columns by the permutation
that makes the strategy's first assignment agree with the one
already fixed. The transported strategy now places the second row
immediately and continues on every subsequent input. This uses
advance information only about trees $3,\ldots,p-1$.
\end{proof}

\subsection{Prescribing grades in a flag}\label{sec:common-flags}

Let $M$ have rank $n$ and let
$F_0=\operatorname{cl}(\varnothing)\subsetneq F_1\subsetneq\cdots
\subsetneq F_b=E(M)$ be flats. Write $r_j=\operatorname{rk}(F_j)$ and $d_j=r_j-r_{j-1}$.
An adapted basis meets each $F_j$ in a basis of that flat. Its elements
of grade $j$, those in $F_j\setminus F_{j-1}$, form a basis of
the minor $(M|F_j)/F_{j-1}$.

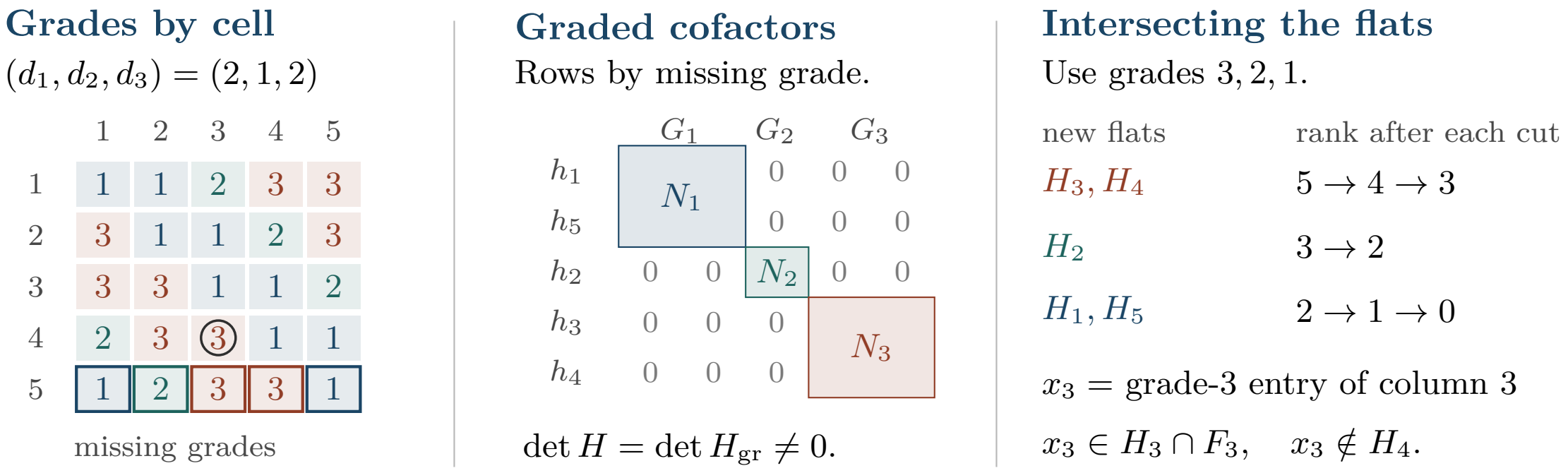
\begin{figure}[htbp]
\centering
\begin{tikzpicture}[x=1cm,y=1cm,
 title/.style={anchor=west,font=\small\bfseries,text=inkblue},
 txt/.style={font=\footnotesize}, lx/.style={font=\scriptsize,text=black!72},
 line/.style={draw=black!42,line width=.35pt}]
\node[title] at (0,0) {Grades by cell};
\node[txt,anchor=west] at (0,-.46) {$(d_1,d_2,d_3)=(2,1,2)$};
\foreach \c in {1,...,5}{\node[lx] at ({.52+.54*\c},-.98) {$\c$};}
\foreach \r in {1,...,5}{
 \node[lx,anchor=east] at (.64,{-1.00-.48*\r}) {$\r$};
 \foreach \c in {1,...,5}{
  \pgfmathtruncatemacro{\offset}{mod(\c-\r+5,5)}
  \ifnum\offset<2 \def\col{inkblue}\def\grade{1}\else
  \ifnum\offset<3 \def\col{softteal}\def\grade{2}\else
       \def\col{treered}\def\grade{3}\fi\fi
  \coordinate (p) at ({.52+.54*\c},{-1.00-.48*\r});
  \fill[\col!11] ($(p)+(-.25,-.21)$) rectangle ($(p)+(.25,.21)$);
  \ifnum\r=5\draw[\col,thick] ($(p)+(-.25,-.21)$) rectangle ($(p)+(.25,.21)$);\fi
  \node[txt,text=\col] at (p) {$\grade$};}}
\draw[black!82,line width=.65pt] ({.52+.54*3},{-1.00-.48*4}) circle[radius=.162cm];
\node[lx,anchor=west] at (.65,-3.96) {missing grades};
\draw[black!28] (4.35,.05)--(4.35,-4.13);
\begin{scope}[xshift=4.78cm]
\node[title] at (0,0) {Graded cofactors};
\node[txt,anchor=west] at (0,-.46) {Rows by missing grade.};
\foreach \j/\x in {1/1.69,2/2.58,3/3.47}{
 \node[lx] at (\x,-.98) {$G_{\j}$};}
\foreach \row/\lab in {0/1,1/5,2/2,3/3,4/4}{
 \node[lx,anchor=east] at (.92,{-1.36-.47*\row}) {$h_{\lab}$};}
\foreach \rr in {0,...,4}{\foreach \cc in {0,...,4}{
 \pgfmathtruncatemacro{\br}{ifthenelse(\rr<2,1,ifthenelse(\rr<3,2,3))}
 \pgfmathtruncatemacro{\bc}{ifthenelse(\cc<2,1,ifthenelse(\cc<3,2,3))}
 \coordinate (q) at ({1.41+.59*\cc},{-1.36-.47*\rr});
 \ifnum\br=\bc
  \ifnum\br=1\def\col{inkblue}\else\ifnum\br=2\def\col{softteal}\else\def\col{treered}\fi\fi
  \fill[\col!13] ($(q)+(-.292,-.232)$) rectangle ($(q)+(.292,.232)$);
 \else
  \node[lx,text=black!52] at (q) {$0$};
 \fi}}
\draw[inkblue] (1.11,-1.12) rectangle (2.30,-2.07);
\draw[softteal] (2.30,-2.07) rectangle (2.89,-2.54);
\draw[treered] (2.89,-2.54) rectangle (4.07,-3.48);
\node[txt,inkblue] at (1.70,-1.60) {$N_1$};
\node[txt,softteal] at (2.60,-2.31) {$N_2$};
\node[txt,treered] at (3.48,-3.01) {$N_3$};
\node[txt,anchor=west] at (.08,-3.96) {$\det H=\det H_{\rm gr}\ne0$.};
\end{scope}
\draw[black!28] (9.43,.05)--(9.43,-4.13);
\begin{scope}[xshift=9.72cm]
\node[title] at (0,0) {Intersecting the flats};
\node[txt,anchor=west] at (0,-.46) {Use grades $3,2,1$.};
\node[lx,anchor=west] at (0,-.99) {new flats};
\node[lx,anchor=west] at (2.38,-.99) {rank after each cut};
\foreach \rr/\lab/\ranks/\co in {0/{$H_3,H_4$}/{$5\to4\to3$}/treered,1/{$H_2$}/{$3\to2$}/softteal,2/{$H_1,H_5$}/{$2\to1\to0$}/inkblue}{
 \node[txt,anchor=west,text=\co] at (0,{-1.47-.60*\rr}) {\lab};
 \node[txt,anchor=west] at (2.38,{-1.47-.60*\rr}) {\ranks};}
\node[txt,anchor=west] at (0,-3.37) {$x_3=$ grade-$3$ entry of column $3$};
\node[txt,anchor=west] at (0,-3.91) {$x_3\in H_3\cap F_3,\quad x_3\notin H_4$.};
\end{scope}
\end{tikzpicture}
\caption{A rank-five schedule in which the two-dimensional grades each occupy a cycle. Rows $1$ through $4$ receive adapted bases. The outlined cells identify the grade missing from each column. For instance, columns $1$ and $5$ are each one vector short in $G_1$ and already span the other grades. Their two cofactors restrict to the independent rows of $N_1$ on $G_1$ and vanish off it. The closed grades supply nonzero determinant factors. The circled entry in cell $(4,3)$ is $x_3$: on the right, the second grade-$3$ cut removes it. Its membership in $H_3$ and exclusion from $H_4$ survive every rank-preserving extension.}
\label{fig:flag-blocks}
\end{figure}

\begin{theorem}[Prescribed grades in a flag of flats]\label{th:small-grades}
Suppose $d_j\le2$ for every $j$. Fix an $n$-by-$n$ array of grades in
which grade $j$ occurs $d_j$ times in each row and column. The first
$n-1$ bases of $M$ may arrive in succession, each adapted to the flag
and chosen after all earlier placements. They can be placed irrevocably
in the indicated grades using only the ranks on the revealed elements
and the given flag. The resulting columns accept every last basis in
every rank-preserving matroid extension. The last row of the array
records the deficits in the columns and places no condition on the last basis.

One may therefore prescribe in advance the grades of any $n-1$ or
fewer early cells, provided no row or column requests grade $j$ more
than $d_j$ times. In a complete flag each requested grade specifies
one element of its arriving basis.
\end{theorem}
\begin{proof}
The cells of grade $j$ form a simple $d_j$-regular bipartite graph on
the row and column labels. In rank one its edges form a matching.
For rank two, the first adapted basis supplies a basis of $F_{j-1}$.
Two new grade-$j$ elements are parallel in the minor precisely when
they raise the rank of that basis by one between them. Represent each
class on first occurrence by a fresh point of $\mathbb P^1(\mathbb Q)$. Each component of the graph is an even cycle
with one unordered decomposition into perfect matchings.
Lemma~\ref{lem:rooted-board} therefore gives an online strategy on
each cycle over $\mathbb Q$.

After the $n-1$ rows, every filled grade in a column has a basis of
its minor. Precisely $d_j$ columns each lack one element of grade $j$.
For $d_j=2$ the two singleton entries in these columns represent
distinct parallel classes: a last rational basis containing their
common point would have no place for that point on the cycle.

Fix any rank-preserving extension and let $H_c$ be the closure there
of the partial column $c$. Use $F_j$ also for the closure of its
original spanning set in this extension. If column $c$ lacks grade
$j$, its lower grades span $F_{j-1}$, and its higher grades are
independent over $F_j$. Consequently the column has rank $n-1$,
$r(H_c\cup F_j)=n$ and
\[
 H_c\cap F_j
   =\operatorname{cl}\bigl(F_{j-1}\cup
          \{\text{grade-$j$ entries in column $c$}\}\bigr).
\]
Indeed, submodularity bounds the rank on the left by $r_j-1$, the
rank of the flat on the right.

To apply Proposition~\ref{prop:last-basis-deficiency}, intersect any
selected column flats in descending order of deficient grade
(Figure~\ref{fig:flag-blocks}). Before the first cut at grade $j$,
every flat used so far contains $F_j$. The new flat omits an old
element of $F_j$. If a second column lacks grade $j$, the singleton
from the first lies in the first flat and all higher-grade flats,
but outside the second: the two singleton classes are distinct.
Thus each selected column lowers the intersection rank by at least
one in the extension, as required.

For partial prescriptions, assign $d_j$ separate symbols to grade $j$.
Its prescribed cells form a bipartite graph of maximum degree $d_j$
or less. K\H{o}nig's edge-colouring theorem assigns these symbols
properly. The combined cells form a partial Latin square on $n$
symbols, which the Evans completion theorem~\cite{AH,Sm} extends
when at most $n-1$ cells are given. Replacing each symbol by its grade
gives the required array.
\end{proof}

Grade three permits a prescribed schedule that fails even over
$\mathbb C$. In rank six take grades of dimensions $3,1,1,1$.
Put the three-dimensional grade in the two diagonal $3$-by-$3$
blocks and use three perfect matchings on the remaining cells for
the one-dimensional grades. In the first three rows take the
three-dimensional entries in the chosen summand. The
rank-three online adversary of Bollen and Draisma~\cite[Theorem~2.3]{BD}
forces a dependent triple in a column, which defeats every completion.

\paragraph{Larger grades over a field.}
For a represented flag put $G_j=F_j/F_{j-1}$. A prescribed grade
array works if each of its grade graphs, or each connected component
separately, admits an online strategy for bases of $G_j$. Run these
strategies on the graded images of the arriving vectors. In the
$d_j$ columns lacking grade $j$, the local cofactors are independent
in $G_j^*$, since a common kernel vector could be included in a final
$G_j$-basis. In each of those columns the other grades give nonzero
determinants. Thus ordering the rows by the missing grade makes the
graded cofactor matrix $H_{\rm gr}$ block diagonal with invertible
diagonal blocks.

For every placement of $n-1$ adapted rows, the cofactor matrix $H$
of the original vectors satisfies
\begin{equation}\label{eq:flag-cofactor}
                         \det H=\det H_{\rm gr}.
\end{equation}
Use the same volume coordinate through any splitting $V=\bigoplus_jG_j$.
Set $w_j=b-j$ and let $g_t$ act on $G_j$ by $t^{w_j}$. For an entry
$v$ of grade $j$, the polynomial vector $t^{-w_j}g_tv$ specializes at
$t=0$ to its image in $G_j$. The common change $g_t$ multiplies
$\det H$ by $(\det g_t)^{n-1}$, since
$h\mapsto(\det g_t)h g_t^{-1}$ on cofactor rows. The individual
rescalings cancel this factor because the $n-1$ early rows each have $d_j$
vectors of grade $j$, and $\det g_t=t^{\sum_j d_jw_j}$. Evaluating
at $t=1$ and $t=0$ gives \eqref{eq:flag-cofactor}. The placement
therefore accepts every last basis over every extension field.

In characteristic zero every prescribed array works with any mixture
of dimensions $1,2$ and $q-1$ for primes $q$ that may vary with the
grade. In characteristic $\ell$ one may mix $1,2$ and $\ell-1$.
Indeed, \eqref{eq:regular-glynn} gives nonvanishing modulo $q$ on
every $(q-1)$-regular graph, and hence in characteristic zero.

For a matroid whose simplified grade minors are full projective
geometries, the same descent also works in arbitrary rank-preserving
extensions whenever the graded cofactors are independent. In each
deficient grade take points dual to its cofactor basis. Each such
point lies in all the other deficient hyperplanes of that grade
and outside its own. Its original representative belongs also to
all hyperplanes of higher deficient grade, so it witnesses the
strict cut in every extension.

For example, take $n=hd$, with $d$ prime and all grade minors
projective of rank $d$ over fields of characteristic $d$. Partition
the cyclic offsets of the $n$-square into the $h$ cosets of the
subgroup of order $d$, one coset for each grade. Each grade graph
then consists of $h$ disjoint $d$-by-$d$ complete blocks. Given
the $n-1$ adapted bases together, one may prescribe up to $d-1$
individual occurrences in distinct rows and columns of each block.
Apply Theorem~\ref{th:hidden} separately in every block. A full
block has a row without a prescription, which can serve as its
last row. In a deficient block the $d$ cofactors are independent.
The dual witnesses above make the resulting placement universal
over every rank-preserving extension, allowing $h^2(d-1)$ prescribed
occurrences when all blocks use their allowance. More generally the
same proof works for unequal prime increments whenever disjoint
cosets of the corresponding orders partition the cyclic offsets.

In odd prime rank $p$ the grade dimensions can also be arbitrary
when each early colour requests a nonempty proper union of grades
in one prescribed column, distinct across colours. The corresponding
projections on the graded space are diagonal with integer entries
and traces in $[1,p-1]$. Their initial scalar in
Theorem~\ref{th:split-online} is an integer prime to $p$. The
graded strategy and \eqref{eq:flag-cofactor} then give independent
column normals in characteristic zero or $p$. As there are only
finitely many grade dimensions and requests for fixed $p$, the same
holds outside a finite exceptional set of characteristics. In
characteristic $p$, disclosing a rank-one projection in its graded
piece, extended by zero on the others, permits a particular vector
to be prescribed. In rank two Theorem~\ref{th:small-grades} applies.

\begin{theorem}[Several unrestricted rows after an adapted prefix]\label{th:coarse-flag}
Let $K$ have characteristic zero and let $n=\sum_{j=1}^b d_j$, with
each $d_j+1$ prime. Given a flag with those grade dimensions and
$0\le f\le\min_j d_j$, the first $n-f$ bases may arrive adapted
to the flag and the last $f$ may be arbitrary. Each can be placed
irrevocably on arrival, yielding $n$ rainbow bases. The grades
in all early cells can be fixed using only $d_1,\ldots,d_b,f$.
The same holds over any field in which the ordered signed counts of
the grade graphs constructed below are nonzero.
\end{theorem}
\begin{proof}
Partition the columns into sets $T_j$ of sizes $d_j$. In each column
of $T_j$, reserve its $f$ late cells for grade $j$ when testing at
adapted coordinate bases. That leaves $d_i-f\mathbf1_{i=j}$ early
cells of grade $i$. To distribute them, join grade $i$ to each column
with this multiplicity. Split the grade vertex into $d_i$ vertices
of degree $n-f$. The bipartite multigraph is now regular, so its
perfect matchings give the $n-f$ early rows. For grade $i$, add all
edges from the last $f$ rows to $T_i$. Its graph $D_i$ is simple
and $d_i$-regular. Equation~\eqref{eq:regular-glynn} makes the
ordered signed count $d_i!U(D_i)$ nonzero in characteristic zero.

On $G_i$, place each adapted row by expanding the alternating
contraction on $D_i$ and retaining a nonzero successor, as in
Lemma~\ref{lem:rooted-board}. This time alternate at the first row
as well. After the early placements, the full-table contraction
alternating in all $f$ remaining rows is $C$ times the product of
their determinants. Evaluate $C$ with coordinate bases split along
the flag. For each $j$ the $n$ input bases together have $nr_j$
entries in $F_j$. In any nonvanishing term each of the $n$ columns
has at most $r_j$ such entries, hence exactly $r_j$. The early
schedule therefore forces every late entry of a column in $T_i$
to have grade $i$. Its determinant factors into the determinants
on the grades. Ordering the late permutations by their grade slots
has a fixed sign, so $C$ is up to sign the product of the retained
nonzero grade contractions. Expanding one arbitrary arriving row
at a time now gives the required irrevocable placements.
\end{proof}

For every prime $p$, this leaves half the rows arbitrary in dimension
$2(p-1)$ when the first half adapt to a single $(p-1)$-space.
More generally, fix $0<\varepsilon<5/12$ and $11/20<\theta<1$.
For almost every even $n$, one subspace suffices and one can leave
at least $n/2-(n+2)^{7/12+\varepsilon}$ rows arbitrary. Write
$n+2=p_1+p_2$ with primes within $(n+2)^{7/12+\varepsilon}$ of its
half and take $d_i=p_i-1$. The number of exceptional $n$ in $[X,2X]$ is
$O_{\varepsilon,L}(X/(\log X)^L)$ for every $L>0$ by
Coppola and Laporta~\cite[Theorem~2]{CL}. For every sufficiently
large even $n$, two nested subspaces allow at least
$n/3-(n+3)^\theta$ arbitrary rows, using the three almost equal
primes theorem~\cite{MMS} on $n+3$.

For example, fix a nontrivial vertex cut on $p+1$ vertices. Suppose
each early tree crosses it exactly once. Its crossing edge can be sent
to a prescribed column on arrival, even when its endpoints are chosen
in response to earlier placements. The edges within the two sides span
one hyperplane $W$, and the noncrossing edges of each early tree form
a basis of $W$. The last tree may cross the cut any number of times.

More generally, in a matroid represented in characteristic $p$, a
fundamental cocircuit and its unique member in the arriving basis
determine a line and a complementary hyperplane. Theorem~\ref{th:split-online}
therefore applies with this information for each marked colour.

In another graphic application, each future colour may announce a
connected host graph with a cut vertex and then choose any spanning
tree of that host on its turn. No particular edge has to be given.
Splitting the host at the cut vertex splits its incidence space into
complementary subspaces, and every spanning tree contains a basis of
each. The hosts and their cut vertices may differ by colour. The
unrestricted colour may use the complete graph.
For another consequence, order the vertices $v_0,\ldots,v_n$ and
require each early tree to give $v_j$ one parent among
$v_0,\ldots,v_{j-1}$. Restriction to every initial vertex set is
then connected. The complete flag of the corresponding edge spans
has one grade per child, so Theorem~\ref{th:small-grades} places
these $n-1$ trees on arrival in every rank and accepts an arbitrary
last tree. A prescribed grade selects the edge to that child's parent.

\paragraph{Several bases still undisclosed.}
For odd $p$, there is also a bounded choice of early placements when
future decompositions have yet to be announced. If $t$ rows remain,
including the unrestricted final row, then $(p^2-1)^{t-1}$ placements
of all previously disclosed bases suffice. After seeing just the
$t-1$ projections, one can select a placement from this list and
continue irrevocably on all subsequent bases.

Indeed, each eligible early placement $\eta$ leaves a multilinear
contraction $L_\eta$ in the $t-1$ future endomorphisms.
Putting $I$ in any slot leaves two fully alternating rows.
Interchanging those tensors reverses the product of the $p$ column
determinants, so the contraction vanishes. Each functional thus factors through $\End(V)/K I$ in every argument.
This quotient has dimension $p^2-1$. Keep placements corresponding
to a basis of the span of the $L_\eta$. The signed sum over all eligible placements is a nonzero multiple of the product of the future traces,
by the evaluation of $G_p$. At least one retained contraction
therefore survives on every tuple of proper nonzero projections.

\subsection{Orbit bases in prime-power dimension}\label{sec:orbit-bases}

In characteristic $p$ the trace identity of Proposition~\ref{prop:trace-range} singles out dimension $p$. A group action permits a different construction in every dimension $p^e$.

\begin{theorem}[A universal last basis for orbit bases]\label{th:orbit-regular}
Let $G$ be a finite $p$-group of order $n$, and let $V=K[G]$ in characteristic $p$. Suppose the lines of each of the first $n-1$ bases are the left translates of a line. The bases can be placed on arrival so that the column hyperplanes admit normals forming a basis of $V^*$ permuted regularly by $G$. Every last basis over any extension of $K$ completes the square. In particular the first $n-1$ inputs may be independently chosen normal bases of a Galois extension of degree $p^e$ in characteristic $p$.
\end{theorem}

\begin{proof}
Write $e_g$ for the group basis and $\xi=\sum_{g\in G}e_g$. From row $i$ choose $x_i$ outside $\langle\xi,x_1,\ldots,x_{i-1}\rangle$ and place the entry on $K g x_i$ in column $g$. Each entry is used once. Write $H=\langle x_1,\ldots,x_{n-1}\rangle$ and normalize its annihilator by $h(\xi)=1$. The column hyperplanes are the $gH$. Under the equivariant isomorphism
\[
 V^*\longrightarrow K[G],\qquad h\longmapsto u_h=\sum_{g\in G}h(e_g)g ,
\]
the augmentation of $u_h$ is $1$. The augmentation ideal $I$ is nilpotent: choose a central element $z$ of order $p$ and apply induction to $G/\langle z\rangle$. Then $I^a\subseteq(z-1)$ for some $a$, and $(z-1)^p=0$ gives $I^{ap}=0$. Hence $u_h$ is a unit, and multiplication on the right by $u_h$ carries the group basis to the $n$ translated normals. Their independence gives completion by the determinant matching. In the Galois case the normal basis theorem identifies the Galois module with $K[G]$.
\end{proof}

One may also fix entries in advance in distinct early rows. Translate each prescribed line back by the inverse of its prescribed output label. If the resulting lines are independent modulo $K\xi$, reserve their span together with $K\xi$ while choosing the other pivots. The same construction respects all the prescriptions.

\subsection{Two arbitrary rows after a repeated basis}\label{sec:two-final}

Suppose the first $n-2$ bases agree up to ordering and rescaling. Use the first as the coordinate basis. In any independent placement each column omits two coordinates, and each coordinate is omitted twice. The omitted pairs therefore form a loopless $2$-regular multigraph on $[n]$. Conversely, every such graph is possible: the complementary incidences split into $n-2$ perfect matchings. Thus the player may select the cycle lengths before play.

\begin{theorem}[Fourier obstruction on the omitted pairs]\label{th:two-final-fourier}
A fixed independent placement of the repeated basis permits two further irrevocable rows over $K$ if and only if $K$ contains no primitive $s$th root of unity for any odd cycle length $s$ in its graph of omitted pairs. On one cycle the invertible penultimate bases that defeat every assignment are precisely the odd-order Fourier matrices, up to row and column scaling and column permutation, with the rows in cyclic order.
\end{theorem}

\begin{proof}
On a cycle of length $s$, number the coordinates modulo $s$ and take column $i$ to omit $i,i+1$. If column $i$ receives vector $\sigma(i)$ from the incoming matrix $A=(a_{ij})$, the new normal on these coordinates is $-a_{i+1,\sigma(i)}e_i^*+a_{i,\sigma(i)}e_{i+1}^*$. Its determinant across the cycle has just two terms. Up to sign it is
\[
 D_\sigma=\prod_i a_{i,\sigma(i)}-\prod_i a_{i+1,\sigma(i)}.
\]
This includes the double edge when $s=2$. Figure~\ref{fig:fourier-cycle} shows the two terms for the triangle.
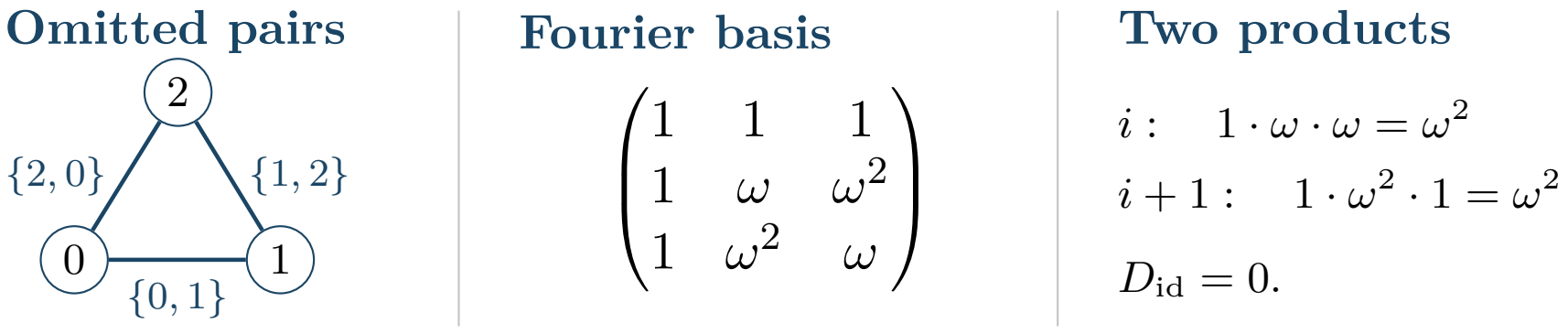
\begin{figure}[H]
\centering
\begin{tikzpicture}[titlepanel/.style={anchor=west,font=\small\bfseries,text=inkblue},
txt/.style={anchor=west,font=\footnotesize},pt/.style={circle,draw=inkblue,fill=white,inner sep=2.3pt,font=\footnotesize}]
\node[titlepanel] at (0,0) {Omitted pairs};
\node[pt] (a) at (.64,-1.65) {$0$};\node[pt] (b) at (2.13,-1.65) {$1$};\node[pt] (c) at (1.39,-.44) {$2$};
\draw[inkblue,line width=.85pt] (a)--node[below,font=\scriptsize] {$\{0,1\}$}(b)--node[right,font=\scriptsize] {$\{1,2\}$}(c)--node[left,font=\scriptsize] {$\{2,0\}$}(a);
\draw[black!23] (3.42,.15)--(3.42,-2.13);
\node[titlepanel] at (3.72,0) {Fourier basis};
\node at (5.67,-1.14) {$\displaystyle
  \begin{pmatrix}1&1&1\\1&\omega&\omega^2\\1&\omega^2&\omega\end{pmatrix}$};
\draw[black!23] (7.75,.15)--(7.75,-2.13);
\node[titlepanel] at (8.05,0) {Two products};
\node[txt] at (8.05,-.63) {$i:\quad 1\cdot\omega\cdot\omega=\omega^2$};
\node[txt] at (8.05,-1.15) {$i+1:\quad 1\cdot\omega^2\cdot1=\omega^2$};
\node[txt] at (8.05,-1.79) {$D_{\rm id}=0$.};
\end{tikzpicture}
\caption{The three open columns each omit the two coordinates of one edge. With $\omega$ a primitive cube root, shifting the selected coordinate one step along every edge multiplies each product by $1\cdot\omega\cdot\omega^2=1$, for every assignment. This explains both the Fourier adversary over $\mathbb C$ and the failure of that adversary over $\mathbb R$.}\label{fig:fourier-cycle}
\end{figure}

Suppose every $D_\sigma$ vanishes. Some permutation term of $\det A$ is nonzero. Its cyclic row shifts have the same value and together visit every entry, so $A$ has full support. Scale its first row and column to ones. For $u_{ij}=a_{i+1,j}/a_{ij}$, every permutation product of the $u_{ij}$ is one. Comparing permutations that exchange two images gives $u_{ij}u_{kl}=u_{il}u_{kj}$. Since $u_{i1}=1$, the ratio $u_{ij}=z_j$ depends only on $j$, whence
\[
             a_{ij}=z_j^i\quad (0\le i<s),\qquad
             z_j^s=1,\quad z_1=1,\quad \prod_j z_j=1.
\]
Invertibility requires $s$ distinct roots, and their product is $(-1)^{s-1}$. For even $s$ this is impossible: in characteristic two the polynomial has repeated roots. For odd $s$ the roots exist exactly when $K$ contains a primitive $s$th root; their Fourier matrix makes every $D_\sigma$ vanish.

For several cycles expand the incoming determinant by their coordinate blocks. One partition of its vectors gives an invertible square minor in every block. Place the vectors of each part on its cycle; the cofactor matrix is block diagonal. Conversely, on a forbidden cycle choose a Fourier basis and use coordinate vectors on the other cycles. An assignment leaving its block gives a zero normal; every block-preserving assignment is singular on the Fourier block. A last basis containing a nonzero common kernel vector then defeats it.
\end{proof}

Bollen and Draisma used the odd Fourier basis for their adversary and discussed uniqueness in dimension three~\cite[Theorem~2.3 and Remark~4.1]{BD}. The converse above characterizes the failing bases at every cycle length. In particular, over $\mathbb R$ \emph{every} independent placement of the repeated rows accepts two arbitrary rows on arrival. Over a general field a winning placement exists precisely when $n$ is even or some odd $3\le s\le n$ lacks a primitive $s$th root in $K$: choose double edges outside that cycle. If the last move is made over an extension field, all positive conclusions persist because the chosen cofactor determinant is already nonzero over $K$.

On the torus of matrices with all entries invertible, the same swap equations hold over any commutative ring. After fixing row and column scalings the scheme on which all $D_\sigma$ vanish is $(\mu_s)^{s-2}$, by eliminating the last $z_j$ from the displayed equations. For $s=p$ in characteristic $p$, it has length $p^{p-2}$ at the all-ones matrix and misses the invertible locus.

\section{Universal last bases in matroid extensions}\label{sec:extension-placements}

With $t$ prescribed occurrences, $0\le t\le p-1$, at least
$p^{p-1-t}$ distinct labelled early placements respect the
prescriptions and accept every last basis: choose a different unused
column for each remaining early row, then choose any label of that
row for its column. Each placement realizes exactly one choice.

If the first $p-1$ rows are integral in a common lattice and
their determinants are prime to $p$, Theorem~\ref{th:hidden} chooses
a prescribed placement with integral $\det H\not\equiv0\pmod p$.
It accepts every last basis over any characteristic-zero field.
In particular, the known bases may be arbitrary bases of one lattice.

\begin{corollary}[A universal last basis in smaller rank]\label{cor:smaller}
Let $1\le r\le p$. Given $p-1$ bases of a rank-$r$ matroid represented
in characteristic $p$, one may respect one prescribed occurrence in
each known row, at distinct destinations, and place the known rows
before the last basis is chosen. Every last basis completes these
same columns to $p$ rainbow bases. This applies to every regular
matroid of rank at most $p$, and to spanning trees on at most $p+1$
vertices.
\end{corollary}
\begin{proof}
Adjoin the same $p-r$ auxiliary coordinate vectors to every known
row and apply Theorem~\ref{th:hidden} in dimension $p$. Pad the last
basis in the same way. In every completion each column must contain
one of each auxiliary coordinate, since only those vectors span the
auxiliary summand. Erasing the auxiliary entries leaves a rank-$r$
basis in each column and preserves the destinations of the prescribed
original entries. Regular matroids are representable over
$\mathbb F_p$.
\end{proof}

\begin{theorem}[Representable extensions of a regular restriction]\label{th:regular-spectrum}
Let $A_1,\ldots,A_{n-1}$ be labelled bases of a rank-$n$ regular matroid,
and fix a placement $\sigma$. In a totally unimodular representation form its
integer cofactor matrix $H_\sigma$. Put $d_\sigma=|\det H_\sigma|$.
This integer depends only on the labelled matroid and the placement.
Over a field $K$, the placement accepts every last basis in every
$K$-representable rank-preserving extension if and only if $d_\sigma$ is
nonzero in $K$.

In prime rank $p$, a single placement respecting the prescriptions of
Theorem~\ref{th:hidden} has $1\le d_\sigma\le D_p(\mathbb R)$ and
$p\nmid d_\sigma$. Here $D_p(\mathbb R)$ is the largest absolute determinant of a real $p$-by-$p$ matrix with entries in $[-1,1]$. It accepts all such extensions in characteristic zero
and in every characteristic outside the prime divisors of $d_\sigma$.
Consequently the placement accepts the last basis of every rank-preserving
regular extension.
\end{theorem}
\begin{proof}
The ratio $\det H_\sigma/\prod_{i<n}\det A_i$ is projectively
invariant. A common coordinate change $g$ multiplies numerator and
denominator by $(\det g)^{n-1}$. Scaling a point of multiplicity
$m$ by $a$ contributes $a^m$ to both, once per occurrence.
Brylawski and Lucas proved that any two representations of a binary matroid
over the same field are projectively equivalent
\cite[Proposition~6.6.5]{Oxley}. Apply this first over $\mathbb Q$,
where every $\det A_i=\pm1$, to obtain invariance of $d_\sigma$.

A totally unimodular matrix represents its regular matroid over every field.
By the same uniqueness theorem, any representation of a later extension
restricts to a projectively equivalent copy of this representation over $K$.
If $d_\sigma\ne0$ in $K$, the cofactor matching completes every last basis.
If $d_\sigma=0$ in $K$, adjoin a nonzero vector in the common kernel of the
cofactor rows and complete it to a basis of the ambient space. The vector belongs to the span of each independent column, and a dependent column cannot be completed by adding a single vector. In prime rank, Theorem~\ref{th:hidden} chooses
$H_\sigma$ invertible modulo $p$. Each of its entries is a signed minor of the
totally unimodular matrix, giving the stated determinant bound.
\end{proof}

For a family $\Sigma$ of allowed placements, put $d_\Sigma=\gcd_{\sigma\in\Sigma}d_\sigma$. In characteristic $\ell$, at least one allowed placement accepts every representable extension exactly when $\ell\nmid d_\Sigma$. The placement may depend on $\ell$.

The hyperplanes from Theorem~\ref{th:hidden} can also be used after
the ambient matroid is enlarged. An extension here preserves the
ranks of sets of old points and has the same total rank. We identify
parallel nonzero vectors with their projective points, while retaining
a separate label for every input occurrence.

\begin{figure}[htbp]
\centering
\begin{tikzpicture}[x=.59cm,y=.53cm,sub/.style={anchor=west,font=\small},cell/.style={font=\scriptsize}]
\foreach \j in {1,...,5}{\node[cell] at (\j,1){$x_{\j}$};}
\foreach \i in {1,...,5}{
  \node[cell] at (0,{1-\i}) {$H_{\i}$};
  \foreach \j in {1,...,5}{
   \ifnum\j<4 \fill[softteal!10] (\j-.48,.53-\i) rectangle (\j+.48,1.47-\i);\fi
   \ifnum\i=\j \node[cell,treered] at (\j,1-\i) {$-$};
   \else \node[cell,inkblue] at (\j,1-\i) {$+$};\fi
  }}
\draw[softteal,line width=.8pt] (.50,-4.49) rectangle (3.50,.50);
\node[font=\scriptsize,text=softteal] at (2,-5.0){retained};
\node[sub] at (6.4,.65){$J=\{1,3,4,5\},\qquad X=\bigcap_{j\in J} H_j$};
\node[sub] at (6.4,-.65){$X\ \subsetneq\ \mathrm{cl}(X,x_1)\ \subsetneq\ \mathrm{cl}(X,x_1,x_3)$};
\node[sub] at (6.4,-2.0){$x_1,x_3\in H_4\cap H_5,\quad \mathrm{rk}(H_4\cap H_5)\le3$};
\node[sub] at (6.4,-3.5){$\mathrm{rk}(X)+2\le3,\qquad\mathrm{rk}(X)\le 5-|J|$};
\end{tikzpicture}
\caption{Why three witnesses suffice in rank five. A plus means $x_j\in H_i$ and a minus means $x_j\notin H_i$. The first three columns record retained points whose incidences persist in every extension. For the four hyperplanes in $J$, adjoining $x_1$ and $x_3$ raises rank twice inside $H_4\cap H_5$. Thus a last basis has at least four points outside $X$, precisely the neighbourhood bound that Hall's theorem needs.}\label{fig:witness}
\end{figure}
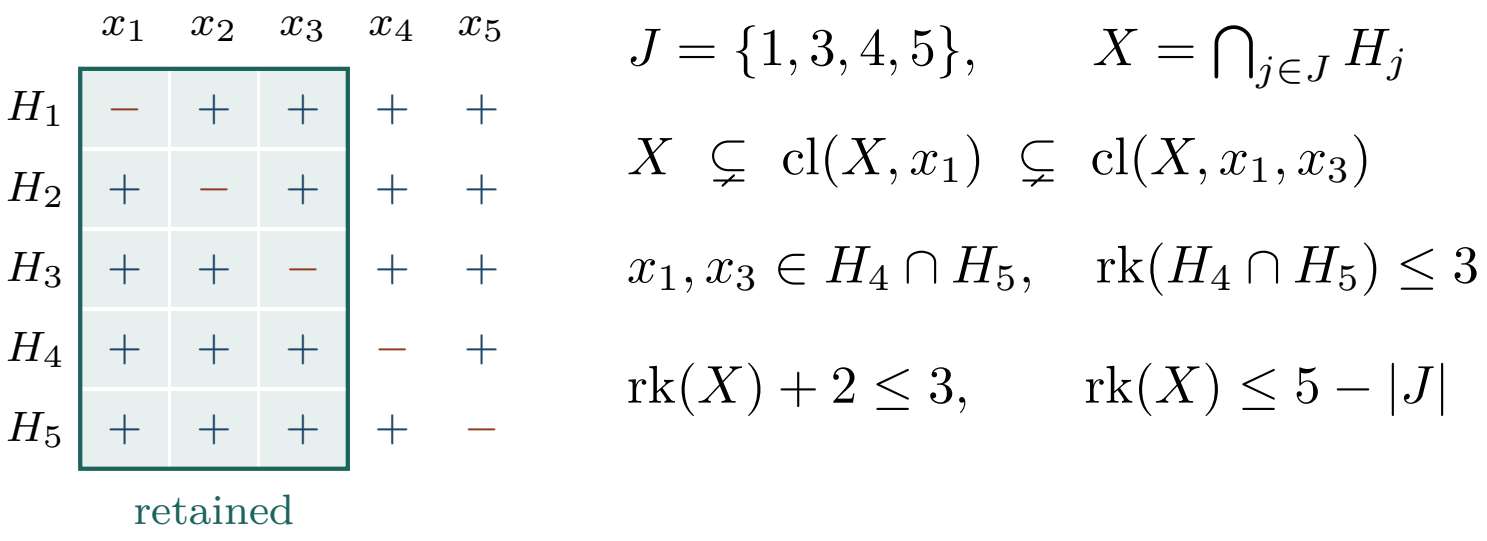

\begin{theorem}[Projective witnesses for all matroid extensions]\label{th:extension}
Let $n\ge2$. In a represented rank-$n$ configuration, suppose that $s$ column hyperplanes have independent normals, where $1\le s\le n$. At most $\max(0,s-2)$ additional projective points suffice to ensure that every last basis in every rank-preserving matroid extension of the enlarged configuration has distinct elements extending all $s$ columns. An independent partial row of size $k$ can extend at least $\max(0,k+s-n)$ of them. If the full projective geometry is retained, no points need to be added.

In particular $n-2$ points suffice for a complete last row when all $n$ normals are independent. This bound is sharp in every rank $n\ge2$ over every infinite ground field, even if the new points may be adjoined by arbitrary matroid extensions. In prime dimension and characteristic, Theorem~\ref{th:hidden} gives such a placement with the prescribed marks.
\end{theorem}
\begin{proof}
When $s=1$, an incoming basis contains an element outside the one hyperplane. Otherwise, extend $h_1,\ldots,h_s$ to a basis of the dual space and let $x_1,\ldots,x_s$ be the first $s$ dual projective points. Then $h_i(x_j)=\delta_{ij}$ after choosing representatives. Retain $s-2$ of these points, omitting the indices in a pair $D$. In any permitted extension write $H_i$ for the flat spanned by column $i$. These hyperplanes remain distinct because their original column sets distinguish them.

For a nonempty set $J\subseteq[s]$ put $O=J\cap D$ and $X=\bigcap_{i\in J}H_i$. There are at most two omitted indices, so $r(\bigcap_{i\in O}H_i)\le n-|O|$; distinct hyperplanes have intersection rank at most $n-2$. The empty intersection is the whole ground set. Adjoin the points $x_j$ for $j\in J\setminus D$ to $X$ in any order. Each such $x_j$ misses $H_j$, while $X$ and every point previously adjoined lie in $H_j$. All chosen points lie in the flats indexed by $O$. Consequently
\[
   r(X)+|J\setminus D|\le r\!\left(\bigcap_{i\in O}H_i\right)
       \le n-|O|,\qquad r(X)\le n-|J|.
\]
An incoming basis has at least $|J|$ elements outside $X$. Hall's theorem matches all $s$ columns. Extend a partial row to a basis and discard the at most $n-k$ matches using the extra elements. Figure~\ref{fig:witness} shows the two rank increases for four columns in rank five.

For sharpness, take $n-1$ generic labelled points in each of the $n$ coordinate hyperplanes over an infinite field. They form a uniform matroid of rank $n$. Indeed, any selection of at most $n$ positions in one hyperplane has size at most $n-1$, and two distinct coordinate hyperplanes span the space. Rado's theorem~\cite{Rado} gives independent representatives for each selection; finitely many nonvanishing minors can be imposed simultaneously. Taking one point from each column per input row gives $n-1$ bases and a placement with independent coordinate normals.

For $n\ge3$, even after adjoining $w\le n-3$ points at the same rank, any two of these column hyperplanes have only new points in common. Their intersection therefore has rank at most $w<n-2$. No two of them form a modular pair. Together with the whole ground set they form a modular cut, since this family is upward closed and closed under intersections of modular pairs. Crapo's extension theorem~\cite{Crapo} now adjoins a nonloop common to them all. A last basis containing it defeats the placement. The same obstruction applies to every placement of these uniform input rows, since all column sets of size $n-1$ are disjoint hyperplanes of the original restriction. The bound is zero in rank two.
\end{proof}
In particular, suppose an $n$-column placement has cofactor rank $s\ge1$. Retain the points for any $s$ columns with independent normals. The guaranteed number of matches is then $\max(0,k+s-n)$ for a partial last row of size $k$, even when the future extension is nonrepresentable. This bound is attained among the permitted extensions: in the full projective geometry choose the incoming row to contain as many independent points of the common kernel as possible.

\begin{corollary}[Several undisclosed bases]\label{cor:prime-blocks}
Let $M$ be a regular matroid of rank $r\ge1$ and
$m=p_1+\cdots+p_s$, where each $p_i$ is prime and $p_i\ge r$.
Given $m-s$ labelled bases, prescribe one occurrence of each in
distinct output columns. They admit a joint placement that accepts
any $s$ further bases, chosen and placed in succession, to form
$m$ rainbow bases. By adjoining at most $s\max(r-2,0)$ points
before play, the same placement accepts the $s$ bases even in an
arbitrary rank-preserving matroid extension chosen afterwards.
\end{corollary}
\begin{proof}
Partition the prescribed row--column pairs into groups of sizes
$p_i-1$, adding one unused column to each group. Take a totally
unimodular representation of $M$ and work in characteristic $p_i$
for group $i$. Pad its rows with $p_i-r$ common coordinate vectors
as in Corollary~\ref{cor:smaller}. Each auxiliary direction is
missing from exactly one early column. The early columns have
independent cofactors, so no column can miss two directions.
Thus $r$ columns need one native element and the others are
complete in native rank. The $r$ native cofactor normals are
independent modulo $p_i$, hence also for the same integral vectors
over $\mathbb Q$. Indeed, the other $p_i-r$ cofactors are multiples
of distinct auxiliary coordinate functionals. For $r\ge2$, retain
$r-2$ dual points for the native cofactor basis of each group in the
one rational representation. The intersection argument of
Theorem~\ref{th:extension} guarantees completion of each group
in every extension. Rank one needs no witnesses. Each new basis
can be assigned to any unused group.
\end{proof}

The first conclusion needs only that $M$ have a representation in each characteristic $p_i$: the groups can use different representations. For regular matroids the following ranges give the number of bases that can be left undisclosed. Fix $11/20<\theta<1$.
\begin{center}\small
\begin{tabular}{@{}lll@{}}\toprule
Width $m$ & Rank bound & Undisclosed bases\\\midrule
All sufficiently large odd $m$ & $r\le m/3-m^\theta$ & $3$\\
All sufficiently large even $m$ & $r\le m/4-2m^\theta$ & $4$\\
Almost all even $m$ & $r\le m/2-m^{7/12+\varepsilon}$ & $2$\\\bottomrule
\end{tabular}
\end{center}
Every known row may prescribe one occurrence at a distinct destination. The first line follows from the three almost equal primes theorem of Matom\"aki, Maynard and Shao~\cite{MMS}. For the second, apply that theorem to an odd integer within one of $3m/4$ to choose an odd prime within $m^\theta$ of $m/4$. Apply the theorem a second time to the odd remainder. The three resulting primes differ from $m/4$ by at most $2m^\theta$. In the last line, for $0<\varepsilon<5/12$ and every $L>0$, the exceptional even widths in $[X,2X]$ number $O_{\varepsilon,L}(X/(\log X)^L)$ by the binary estimate in~\cite[Theorem 2]{CL}, with both coefficients equal to one.

\section{Determinant valuations and disjoint paths}\label{sec:valued}

Let $v$ be a non-Archimedean valuation, written additively with values in
a totally ordered abelian group and with $v(0)=+\infty$. Use the same
volume coordinate for every determinant. The signed identity controls
the total valuation of the output bases.

\begin{theorem}[A determinant bound for every last basis]\label{th:valued}
Let $K$ have characteristic $p$, and take the known bases and
prescriptions of Theorem~\ref{th:hidden}. A single placement of the
known bases has the following property. For every final basis $B$,
also over a valued field extension, there is a completion with
column matrices $C_1,\dots,C_p$ satisfying
\[
            \sum_{c=1}^p v(\det C_c)
               \le \sum_{i<p} v(\det A_i)+v(\det B).
\]
In mixed characteristic $(0,p)$, for a nonzero column $x$ put
$m(x)=\min_s v(x_s)$. The same assertion holds if in a common
coordinate system the known bases satisfy
\[
 \sum_{i<p}\left(v(\det A_i)-\sum_{x\in A_i}m(x)\right)<v(p).
\]
This condition is invariant under independent rescaling of the
individual input vectors.
\end{theorem}
\begin{proof}
Put $\delta=\sum_{i<p}v(\det A_i)$. By
\eqref{eq:cofactor-sum}, at least one prescribed placement $\sigma$
has $v(\det H_\sigma)\le\delta$. In mixed characteristic,
divide each early vector $x$ by a coordinate of valuation $m(x)$.
The normalized frames are integral, and their determinant valuations
sum to the quantity in the hypothesis. Both sides of
\eqref{eq:cofactor-sum} differ integrally by a polynomial divisible
by $p$. This error has strictly larger valuation than the normalized
product, so one placement attains its valuation or less. Restoring
the vectors adds the same sum of $m(x)$ to both determinant valuations. For $p=2$ either order gives
$\det H_\sigma=\pm\det A_1$ over the integers. Now expand
$\det(H_\sigma B)$ and choose a permutation term of valuation at
most $v(\det H_\sigma)+v(\det B)$. Its factors are the output determinants. Repeated coordinate bases
attain equality.
\end{proof}

\begin{proposition}[Sharp valuation loss for a partial last row]\label{prop:partial-valuations}
Let $H\in\mathrm{GL}_n(K)$ over a valued field, and let $1\le k\le n$.
Write $\nu_j(X)$ for the minimum valuation of a $j$-rowed minor of
$X$, with $\nu_0(X)=0$. For $B\in K^{n\times k}$ of rank $k$, let
\[
 c_H(B)=\min_{\pi:[k]\hookrightarrow[n]}
               \sum_{j=1}^{k}v((HB)_{\pi(j),j}).
\]
Then, with the maximum over all such $B$,
\[
        \max_B\{c_H(B)-\nu_k(B)\}
         =-\nu_k(H^{-1})=v(\det H)-\nu_{n-k}(H).
\]
Over a discrete valuation ring, for an integral $H$ of full rank,
this number is the sum of the $k$ largest valuations of its Smith
invariant factors.
\end{proposition}
\begin{proof}
Expanding a minor of least valuation gives $c_H(B)\le\nu_k(HB)$.
Cauchy--Binet applied to $B=H^{-1}(HB)$ gives
$\nu_k(B)\ge\nu_k(H^{-1})+\nu_k(HB)$.
The coordinate vectors that forced the assignments in
Theorem~\ref{th:last-stream} also give equality here. Choose
columns $R$ of $H^{-1}$ carrying a $k$-minor of valuation
$\nu_k(H^{-1})$. For $B=(H^{-1})_{*,R}$ we have
$\nu_k(B)=\nu_k(H^{-1})$ and $HB=(e_i)_{i\in R}$, so $c_H(B)=0$. Jacobi's complementary minor identity gives the
second equality. Integral unimodular operations preserve the
minimum valuation of the minors of each order, so the Smith form
gives the last assertion.
\end{proof}

\begin{proposition}[Valuations for announced splittings]\label{prop:mixed-projectors}
In Theorem~\ref{th:split-online}, allow a valued field $K$ of mixed
characteristic $(0,p)$, with $p$ odd. Write $Q_i$ for the projection
onto the indicated summand of row $i$. Suppose that in some
coordinates, with $v(0)=+\infty$,
\[
 a_i=\max\{0,-\min_{j,k}v((Q_i)_{jk})\},
 \qquad \sum_{i<p}a_i<v(p).
\]
There is an irrevocable placement in any order, allowing adaptive
choices of all arriving bases, such that
$\sum_c v(\det C_c)\le\sum_i v(\det A_i)$.
The determinants of the arriving bases can have arbitrary valuations.
\end{proposition}
\begin{proof}
The trace evaluation gives the coefficientwise integral equality
$G_p=\lambda_p\tr^{\otimes(p-1)}+pE$, where
$\lambda_p=(-1)^{(p+1)/2}$ and $E$ is integral and multilinear.
Each $\tr Q_i$ is an integer from $1$ to $p-1$.
Every term of $pE(Q_1,\ldots,Q_{p-1})$ has valuation at least
$v(p)-\sum_i a_i>0$, so the initial contraction has valuation zero.
If the current contraction is $R$, expanding the arriving row gives
a signed sum of legal successor contractions equal to $R\det A_i$.
Choose one of valuation at most $v(R)+v(\det A_i)$.
The final contraction is the product of the output determinants
up to sign. The same induction works after extending the valuation.
\end{proof}

\begin{corollary}[Sharp volume bound for lattice bases]\label{cor:lattice-volume}
Suppose the known rows become bases of one lattice of rank $p$ after
independent rescaling of their vectors, and let
$F=\mathbb R$ or $\mathbb C$. Write $D_p(F)$ for the largest
absolute determinant of a $p$-by-$p$ matrix over $F$ with entries
of modulus at most one. A single prescribed placement accepts every
last $F$-basis $B$ with
\[
       \prod_c|\det C_c|\ \ge       D_p(F)^{-1}|\det B|\prod_{i<p}|\det A_i|.
\]
Over $\mathbb C$ the optimal denominator is $p^{p/2}$. Over $\mathbb R$ it is the maximal absolute determinant of a sign matrix.
\end{corollary}
\begin{proof}
Each vector occurs once on both sides, so its individual rescaling
cancels in the ratio. In lattice coordinates $|\det A_i|=1$. Reduction modulo $p$
gives $H$ with nonzero integral determinant, so $|\det H|\ge1$.
For $X=HB$ put $P=\max_\tau\prod_c|X_{c,\tau(c)}|$. Assignment
duality applied to the logarithms on the nonzero entries gives
positive $a_c,b_j$ with $|X_{cj}|\le a_cb_j$ and
$\prod_ca_c\prod_j b_j=P$. Dividing rows and columns by these
factors yields $|\det X|\le D_p(F)P$. A permutation attaining
$P$ gives the bound, which is invariant under coordinate change.
Hadamard's inequality is attained by the complex Fourier matrix.
Over $\mathbb R$, multilinearity attains the maximum at a sign
matrix. In fact for any fixed prefix with invertible cofactor matrix
$H$, in any dimension $n$, the worst last basis is determined exactly:
\[
\inf_{B\in\mathrm{GL}_n(F)}
 \frac{\max_{\tau}\prod_c|(HB)_{c,\tau(c)}|}{|\det B|}
       =\frac{|\det H|}{D_n(F)} .
\]
Indeed $HB$ runs over all invertible matrices, including a maximizing
Fourier or sign matrix. For sharpness of the uniform lattice bound
take repeated coordinate bases: every universal
early placement then has a signed permutation matrix $H$. Taking
$HB$ to be a maximizing Fourier or sign matrix gives equality.
\end{proof}

\paragraph{Online lattice bases.}
The sharp volume bound survives irrevocable placement of arbitrary
lattice bases if a small amount of data is announced modulo $p$.
In each of the $p-1$ early colours choose a marked vector $b$ and
prescribe distinct destinations. Before play, disclose only the
rank-one operator $\bar b\otimes\bar b^*$ on $\Lambda/p\Lambda$,
where $b^*$ is the dual vector of the arriving lattice basis and
bars denote reduction. The lattice bases may be chosen on
arrival subject to these residue data. Play
Theorem~\ref{th:split-online} on their reductions with the image
and kernel of the disclosed operator as summands. With only the last
row left, the residual contraction is $\pm\det H$ modulo $p$.
Consequently $H$ over the integers has $|\det H|\ge1$, and the
same placement attains Corollary~\ref{cor:lattice-volume} against
every last real or complex basis. Neither the real marked lines nor
their complementary hyperplanes have to be disclosed.

At width $m>p$, the valuation inequality of Theorem~\ref{th:valued} holds with the placements made
online on the graph in Theorem~\ref{thm:online-surplus} over a
valued field of residue characteristic $p$. Indeed, the initial signed
integer coefficient is a unit modulo the maximal ideal. At each step choose a
residual coefficient of valuation at most that of its predecessor
plus the valuation of the arriving determinant. The same step in
Theorem~\ref{th:split-online} gives this inequality on the square
over a valued field of characteristic $p$, since its initial scalar
is a product of units.

\begin{corollary}[Minimum-cost disjoint paths]\label{cor:linkage-cost}
Fix $p$ sinks in a finite digraph with real edge costs. For a set
$S$ of $p$ sources, let $\ell(S)$ be the minimum total cost of a
vertex-disjoint linkage to the sinks together with any packing of
vertex-disjoint directed cycles disjoint from the linkage. Set
$\ell(S)=+\infty$ if no linkage exists. When all directed cycles
have nonnegative cost, $\ell(S)$ is the usual minimum linkage cost.

Given $p-1$ linkable source sets, their sources can be assigned to
columns with the prescriptions of Theorem~\ref{th:hidden} before
the last set is known. Every linkable last set completes the same
columns to linkable rainbow sets $T_c$ with
\[
                          \sum_c\ell(T_c)\le\sum_i\ell(S_i).
\]
\end{corollary}
\begin{proof}
Give each arc $e$ of cost $w_e$ the weight $z_e t^{w_e}$ over
$\mathbb F_p(z_e:e\in E)((t^{\mathbb R}))$, with the $z_e$
algebraically independent. Let $X_{uv}$ sum the arc weights from
$u$ to $v$. The determinant $\det(I-X)$ enumerates signed packings
of vertex-disjoint directed cycles, including the empty packing.
Distinct packings have distinct arc monomials. Its valuation is
therefore their minimum cost $\kappa$.

Represent a source by its row of $(I-X)^{-1}$ restricted to the
sink set $T$. By Jacobi's complementary minor identity the determinant
on $S$ is
\[
             \pm\frac{\det (I-X)_{T^c,S^c}}{\det(I-X)} .
\]
In the numerator, the selected arcs have one entering and one leaving
each used internal vertex, one leaving each source in $S\setminus T$,
and one entering each sink in $T\setminus S$. A common endpoint
supplies a path of length zero. The resulting linkage and disjoint
cycles determine the arc monomial, so terms of equal cost cannot
cancel. The source determinant has valuation $\ell(S)-\kappa$.
Theorem~\ref{th:valued} compares $p$ such determinants on either side,
and the common $p\kappa$ cancels. In the acyclic case this is the path
determinant of Lindstr\"om~\cite{Lindstrom}.
\end{proof}

The valuation bound also holds for independent $p$-tuples in $K^d$, $d\ge p$, in characteristic $p$. Replace $v(\det A)$ by
\[
       \nu_p(A)=\min_{|I|=p} v(\det A_I).
\]
Give the indeterminates of a generic $p$-by-$d$ matrix $P$ the Gauss valuation of weight zero. Cauchy--Binet gives $v(\det(PA))=\nu_p(A)$: the polynomials $\det P_{*,I}$ for distinct $I$ have disjoint monomial supports and coefficients $\pm1$. Apply Theorem~\ref{th:valued} to the projected tuples and use the same Gauss extension for any last tuple. In particular, Corollary~\ref{cor:linkage-cost} allows any number of available sinks, provided each linkage chooses $p$ distinct sinks. The least cost is the minimum over the $p$-element sink sets.

\section{Winning positions in the spanning-tree game}\label{sec:six}
Bollen proved the fully online spanning-tree square through five vertices and proposed local rank inequalities to extend the construction~\cite[Theorem~5.8 and Conjecture~5.9]{Bollen}. At six vertices the online square still holds, but certain three-row placements satisfying every inequality have no winning continuation.

\begin{theorem}[Six vertices, without announcements]\label{th:six-online}
Every sequence of five spanning trees on the same six labelled vertices
can be repartitioned on arrival into five rainbow spanning trees.
All placements are irrevocable. The first tree may be placed in any
prescribed order, and each subsequent tree may be chosen after seeing
the placements of all its predecessors.
\end{theorem}
\begin{proof}
A state after $k$ rows records the five partitions of the vertex set
into the components of the output forests. The order in which edges
were added plays no further role. A new edge can enter a column exactly
when its endpoints lie in different parts, after which the two parts merge.
We may permute the six vertex labels and the five columns.

After four rows let $H_i$ be the set of edges internal to the two
components of column $i$. Write $r(X)=6-c(X)$ for the graphic rank
of an edge set $X$, where $c(X)$ counts components including isolated
vertices. Bollen's last-step criterion \cite[Theorem~5.6]{Bollen}, in graphic-rank notation, is
\[
 r\!\left(\bigcap_{i\in J}H_i\right)\le5-|J|
 \qquad(\varnothing\ne J\subseteq[5]).
\]
This is the zero-deficiency case of Proposition~\ref{prop:last-basis-deficiency}: the edges blocked by every column of $J$ form precisely the displayed intersection. A forest spanning it extends to a tree of $K_6$, so its graphic rank is attained by a last tree.

At the earlier stages the accompanying certificate
\texttt{six-states.txt} lists five component partitions per state.
The program \texttt{check-six.cpp} verifies the counts below.
For each representative and each incoming tree it tests the bijections
from the five edges to the columns until it finds one leading to the
next certified family. At level three it uses the displayed criterion
for the succeeding state. All $6^4=1{,}296$ trees are generated by
their Pr\"ufer words. Thus the placement found at each step depends only
on the current state and the tree just supplied.
\[
\begin{array}{c|r|r}
 \text{rows placed} & \text{state representatives} &
                        \text{state--tree pairs verified} \\ \hline
 1&6&7{,}776\\
 2&114&147{,}744\\
 3&1{,}094&1{,}417{,}824
\end{array}
\]
The first level contains every tree up to vertex and column permutations.
Transporting the responses through a column permutation permits any
prescribed first placement.
\end{proof}

\begin{corollary}\label{cor:small-graphic}
Let $2\le n\le7$, $r=n-1$. Every sequence of $m\ge r$ spanning trees on the same $n$ vertices can be repartitioned on arrival into $m$ rainbow spanning trees. For $m<r$, every input can be placed as one entire row so that all $r$ columns are forests.
\end{corollary}
\begin{proof}
At square width use Bollen's theorem through five vertices, Theorem~\ref{th:six-online} at six, and the even square of order six from Glynn and Bollen--Draisma at seven~\cite{Glynn,BD}. For $m<r$ stop the square strategy after $m$ rows. For larger widths, Theorem~\ref{th:allranks-front} applies to a characteristic-zero incidence representation in each rank $1$ through $6$.
\end{proof}
\begin{theorem}[Bollen's conditions on six vertices]\label{th:bollen-counterexample}
Bollen's Conjecture~5.9 \cite{Bollen} fails on six vertices, the least
possible order. Three successive placements satisfy all its conditions, with strict slack in (5.4) for every nontrivial proper partition at the third step.
A fourth input that is a path forces a position defeated by one of
two spanning stars.
\end{theorem}

\begin{figure}[htbp]
\centering
\begin{tikzpicture}[x=.80cm,y=.78cm,head/.style={anchor=west,font=\small\bfseries,text=inkblue},lab/.style={anchor=west,font=\small},vs/.style={circle,draw=black!65,fill=white,inner sep=1.4pt,font=\scriptsize}]
\node[head] at (0,0){Forest components};
\foreach \c/\yy/\aa/\bb in {2/-1.05/12456/3,4/-1.94/13456/2,5/-2.83/1456/23}{
 \node[lab] at (0,\yy){$F_{\c}$};
 \node[lab,draw=black!35,rounded corners=1.5pt,fill=black!3,minimum width=1.78cm] at (.85,\yy){$\aa$};
 \node[lab,draw=treered!65,fill=treered!5,rounded corners=1.5pt,minimum width=.92cm] at (3.47,\yy){$\bb$};}
\draw[black!25] (5.2,.24)--(5.2,-3.38);
\node[head] at (5.6,0){Edges of the star at $1$};
\foreach \c/\yy in {2/-1.05,4/-1.94,5/-2.83}{\node[vs] (c\c) at (6.2,\yy) {$F_{\c}$};}
\foreach \e/\yy in {12/-.68,13/-1.40,14/-2.12,15/-2.84,16/-3.56}{\node[vs] (e\e) at (9,\yy) {$\e$};}
\draw[inkblue,line width=1pt] (c2)--(e13) (c4)--(e12) (c5)--(e12) (c5)--(e13);
\node[lab] at (9.7,-1.0){eligible};
\draw[black!20] (8.5,-1.75)--(10.8,-1.75);
\end{tikzpicture}
\caption{One of the fourteen possible fourth placements, $CABED$ in the notation of the proof. The two blocks on the left are the vertex components of each forest. In the last star, $1j$ extends that forest precisely when $j$ belongs to its block avoiding $1$. Three columns can use only $12$ or $13$, so Hall's condition fails.}\label{fig:bollen}
\end{figure}
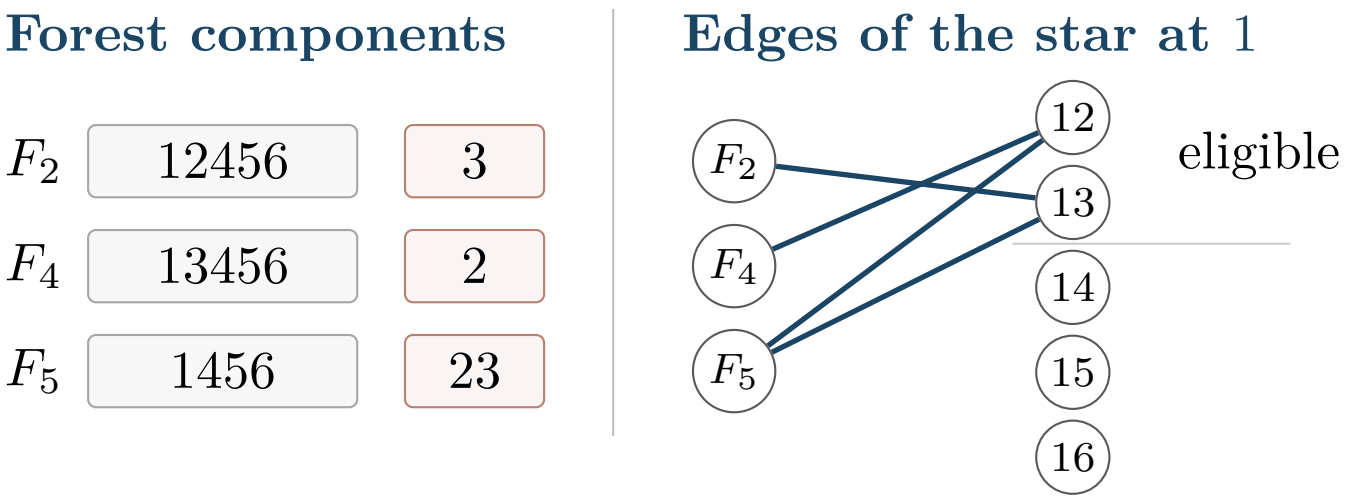

\begin{proof}
Write $H_i$ for the set of all edges internal to the components of
column $i$. After $k$ rows these sets are graphic flats of rank $k$.
For a set of columns $J$, put $j=|J|$. Bollen's conditions
(5.1), (5.2) and (5.4) read
\begin{align*}
 r\!\left(\bigcap_{i\in J}H_i\right)
    &\le \begin{cases}5-j&j\le k,\\0&j>k,\end{cases}
 &r\!\left(\bigcup_{i\in J}H_i\right)&=5\quad(j=6-k),\\
 \sum_{i=1}^5\bigl(r(H_i\cup Q)-k\bigr)
    &\ge(5-k)r(Q)&&\text{for every graphic flat $Q$ of $K_6$.}
\end{align*}
Indeed, a vertex partition represents the flat of all edges internal
to its parts. Its rank is six minus its number of parts, and
$r(H_i\cup Q)-k$ is the maximum number of edges of $Q$ that can
be added to column $i$ while retaining a forest. This is the capacity
in Bollen's Theorem~5.5.

Write $ab$ for the edge $\{a,b\}$. Place the first three trees as
\[
\begin{array}{c|ccccc}
 &1&2&3&4&5\\ \hline
1&23&26&16&46&45\\
2&14&15&24&36&23\\
3&34&12&35&15&56 .
\end{array}
\]
Each row is a spanning tree and each partial column is a forest.
The following maxima are indexed by $j=1,\ldots,5$, and the minimum
slacks of (5.4) by $r(Q)=0,\ldots,5$. The required union ranks are
five at all three steps.
\[
\begin{array}{c|c|c}
 k&\max_{|J|=j}r(\bigcap_{i\in J}H_i)&
 \min_{r(Q)=d}\{\sum_i(r(H_i\cup Q)-k)-(5-k)d\}\\ \hline
1&(1,0,0,0,0)&(0,0,0,0,0,0)\\
2&(2,1,0,0,0)&(0,0,0,0,0,0)\\
3&(3,1,0,0,0)&(0,1,1,1,1,0).
\end{array}
\]
These entries follow by taking the ranks of unions and intersections
of the displayed columns' closures. The accompanying
\texttt{check-bollen.py} evaluates the last column on all $203$
partitions of the six vertices.

Now offer the path $4,2,3,5,1,6$, and denote its edges in path order
by $A,B,C,D,E$. The table gives every acyclic fourth placement, and
each word lists the edges in output order. In its row take the last
tree to be the star at $z$. The set $N(J)$ consists of the edges of
that star eligible for at least one of the columns in $J$.
\[
\begin{array}{l|c|c|l}
\text{fourth placements}&z&J&N(J)\\ \hline
CABED,\ DABCE,\ EABCD&1&245&12,13\\
CADBE,\ CBDAE&1&12345&12,13,14,16\\
CBDEA,\ EBDCA&1&234&12,14\\
DABEC,\ DCBEA&2&135&12,26\\
DCBAE,\ ECBAD&2&12345&12,24,25,26\\
EADBC,\ EBDAC,\ ECDBA&2&145&12,25 .
\end{array}
\]
Figure~\ref{fig:bollen} gives the first obstruction at the level of the individual components. Every row violates Hall's inequality $|N(J)|\ge|J|$. Even deciding
between these two stars can be deferred until the path has been placed.
Bollen's verification through five vertices \cite[Theorem~5.8]{Bollen}
gives the asserted minimality.
\end{proof}

\paragraph{Five penultimate placements.}
For these three placed rows and this fourth path, every fifth tree
admits a completion if its identity is known before assigning the path.
In fact $CABED,CBDEA,DABEC,DCBAE,EADBC$ suffice between them for all
$6^4$ final trees, as the same checker verifies by Hall's criterion.
Five are necessary. For the following five final trees the respective
sets of possible fourth placements are pairwise disjoint:
\[
\begin{array}{l|l}
15,16,23,36,46&DABEC,\ DCBEA\\
15,23,24,45,46&CBDEA,\ EBDCA\\
15,23,35,36,45&EABCD,\ EADBC\\
15,16,23,24,35&CABED,\ DABCE,\ EBDAC,\ ECDBA\\
16,24,35,36,45&CADBE,\ CBDAE,\ DCBAE,\ ECBAD .
\end{array}
\]

\begin{theorem}[The seven exceptions on six vertices]\label{th:seven-exceptions}
For five forests on six vertices, Bollen's three conditions
characterize the winning states at levels one and two. At level three
there are precisely seven additional obstructions, up to relabelling
vertices and permuting columns. They are the rows of the table below.
At level four the last-step Hall criterion is sufficient.
Consequently an online strategy may choose any placement preserving
the three conditions and avoiding the seven listed configurations.
\end{theorem}

Here a string is one nonsingleton component of a forest. A slash
separates components, and each omitted vertex forms a singleton.
The seven rows include the losing state of
Theorem~\ref{th:bollen-counterexample}.
\[
\begin{array}{ccccc}
1234&1256&16/24/35&15/346&23/456\\
1234&156/23&146/25&15/26/34&245/36\\
1234&156/23&146/25&245/36&13/26/45\\
1234&156/23&14/256&16/24/35&13/25/46\\
145/23&136/24&146/25&135/26&12/36/45\\
145/23&136/24&146/25&125/36&13/26/45\\
145/23&136/24&16/245&15/236&12/35/46
\end{array}
\]

\begin{proof}
A $k$-edge forest determines a partition into $6-k$ components.
There are respectively $15$, $65$, and $90$ such partitions at
the first three levels. Enumerate the multisets of five partitions,
test Bollen's inequalities, and identify simultaneous permutations
of the vertices. For each representative $s$ and each of the $6^4$
incoming trees, its possible successors are obtained by the $5!$
assignments of its edges to columns. Test the last-step criterion
first, then work back from level three to level one. A state wins
precisely if every incoming tree has a winning successor.
The accompanying C++17 program \texttt{classify-six.cpp} enumerates
the multisets from the component partitions and gives the following
counts from the definitions.
\[
\begin{array}{c|r|r|r|r}
  k & \text{multisets} & \text{all orbits} &
       \text{admissible orbits} &
       \text{losing among these}\\ \hline
1&11{,}628&52&6&0\\
2&11{,}238{,}513&17{,}442&5{,}256&0\\
3&54{,}891{,}018&83{,}353&35{,}774&7
\end{array}
\]
The program prints each exceptional state and an adverse fourth tree.
Bollen proved necessity of the three conditions, so a successor
violating them cannot win. Each of the seven states can arise through
legal placements obeying the conditions at every earlier step. The file
\texttt{seven-states.json} gives three placed trees for each one.
\end{proof}

\begin{theorem}[Universal completion on six vertices]\label{th:graphic-offline-six}
For five equally long columns of forests on six vertices, Bollen's three conditions characterize the positions from which every specified sequence of remaining trees can be placed. From any such position, the final tree need only be disclosed immediately before the penultimate tree is placed. Among positions satisfying the conditions with three rows placed and the fourth tree given, the largest minimum number of fourth placements that together cover every fifth tree is five.
\end{theorem}
\begin{proof}
The necessity arguments in Bollen's Theorems~5.2, 5.3 and 5.5 already give fixed adverse continuations. A common edge can be repeated too often, an incoming tree can have too many edges internal to a common refinement, each remaining tree can cross the same cut just once, or all can attain the rank of a flat whose total column capacity is insufficient. These obstructions persist even when the entire continuation is announced.

By Theorem~\ref{th:seven-exceptions} all admissible positions already win online except for the seven orbits listed there. For each representative and each of the $1{,}296$ fourth trees, test its acyclic placements. A placement satisfying the last-step rank inequalities covers every final tree by itself. For the other fourth trees, record the subset of placements accepted by each final tree, using Hall's condition. A menu is a list of fourth placements from which the player can choose after receiving information about the last tree. It covers all last trees exactly when it meets every recorded subset. The accompanying program \texttt{check-six-menus.py} tests covering families in increasing order of their size, giving the following complete lists of menu sizes greater than one, in the order of Theorem~\ref{th:seven-exceptions}:
\[
 (5),\ (2),\ (2),\ (2),\ (4),\ (2),\ (3,3,3,3,3,3,4).
\]
Thus every specified pair has a completion, and five is sharp.
\end{proof}

\subsection{Propagation to every larger order}
\begin{figure}[htbp]
\centering
\begin{tikzpicture}[x=1cm,y=1cm,font=\small,head/.style={font=\small\bfseries,text=inkblue,anchor=west},
vertex/.style={circle,draw=black!65,fill=white,inner sep=1.7pt,font=\scriptsize}]
\node[head] at (0,0) {Reserved incidences};
\begin{scope}[shift={(.75,-.88)},x=.305cm,y=-.305cm]
\fill[black!5] (0,0) rectangle (12,12);
\fill[inkblue!35] (0,0) rectangle (5,5);
\foreach \j in {0,...,6}{\foreach \ell in {0,...,4}{
 \pgfmathtruncatemacro{\xx}{5+mod(\j+\ell,7)}
 \ifnum\ell<3\relax\fill[softteal!26] (\xx,5+\j) rectangle +(1,1);
 \else\fill[softteal!78] (\xx,5+\j) rectangle +(1,1);\fi}}
\foreach \g in {1,...,11}{\draw[black!23,line width=.2pt] (\g,0)--(\g,12) (0,\g)--(12,\g);}
\draw[black!70,line width=.48pt] (0,0) rectangle (12,12) (5,0)--(5,12) (0,5)--(12,5);
\node[above,font=\scriptsize] at (2.5,0){core};\node[above,font=\scriptsize] at (8.5,0){spokes};
\node[left,font=\scriptsize] at (0,2.5){$A$};\node[left,font=\scriptsize] at (0,8.5){$B$};
\end{scope}
\draw[black!25] (5.45,.10)--(5.45,-4.6);
\node[head] at (5.80,0) {Projection of a mixed edge};
\node[vertex] (u) at (6.55,-1.04) {$v$};
\node[vertex] (root) at (8.42,-2.14) {$1$};
\node[vertex] (l) at (10.52,-1.04) {$w$};
\draw[-{Stealth[length=1.7mm]},black!72] (u)--node[above,font=\scriptsize] {$x=e_w-e_v$}(l);
\draw[-{Stealth[length=1.7mm]},line width=.85pt,inkblue] (u)--node[below left=-2pt,font=\scriptsize] {$\pi_Ux$}(root);
\draw[-{Stealth[length=1.7mm]},line width=.85pt,softteal] (root)--node[below right=-2pt,font=\scriptsize] {$\pi_Wx$}(l);
\node[anchor=west,font=\scriptsize] at (5.92,-2.85){$A$ columns: the core inequality gives $a\dim \pi_U X$.};
\node[anchor=west,font=\scriptsize] at (5.92,-3.39){$B$ columns: each spoke pivot occurs $a$ times.};
\node[anchor=west,font=\small] at (5.92,-4.12){$a\dim X\ \le\ a\dim\pi_U X + a\dim\pi_W X$.};
\end{tikzpicture}
\caption{A rank-five core with seven new spokes. The unshaded cells split into seven perfect matchings for the initial repeated tree. The square and the five cyclic diagonals reserve the two sets of columns. After three core moves the two dark diagonals give the spoke sets $D_j$, so $a=2$. On the right, $v$ is an old vertex and $w$ a new vertex. Their edge splits at the attachment vertex~1, which lets the capacity argument apply to every graphic flat.}\label{fig:graphic-lift}
\end{figure}
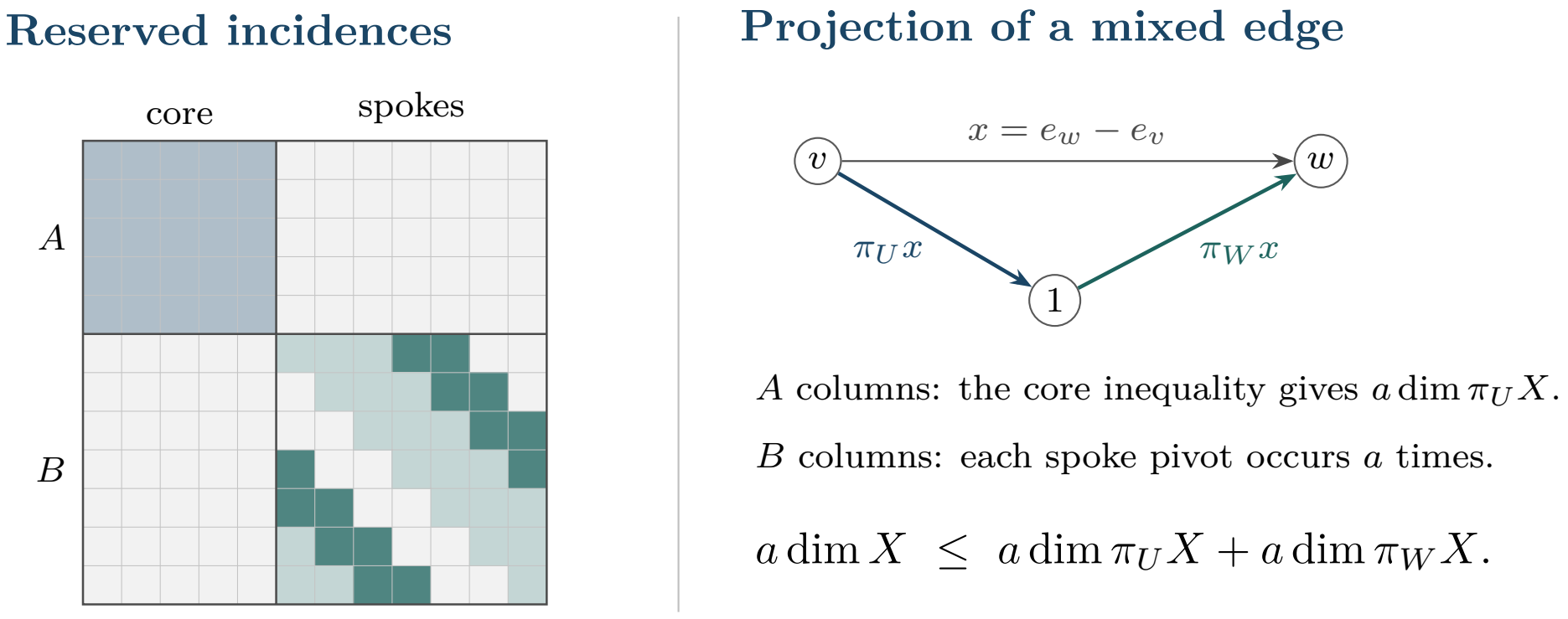

\begin{theorem}[Adding pendant vertices]\label{th:graphic-lift}
Let $h$ rows of the spanning-tree game on $s+1$ vertices have been placed, with Bollen's conditions holding at every prefix. For each $d\ge s$, these placements extend to a history of $d+h$ rows on $s+d+1$ vertices meeting the same conditions. For future trees obtained by adjoining the same $d$ pendant edges to a core tree, every legal placement projects to a legal placement of the core tree, and every sequence of legal core placements lifts online. In particular, any adversary defeating the given position defeats the larger one with the same number of remaining rows.
\end{theorem}
\begin{proof}
Write $r=s+d$. Attach the $d$ new vertices to core vertex~1. The real incidence space splits as $U\oplus W$, where $U$ is the core incidence space and $W$ has the new spokes as a basis. A fixed core tree and the spokes together form a basis of $U\oplus W$. Call $s$ columns $A$ columns and the other $d$ columns $B$ columns.

On the bipartite graph between columns and these basis coordinates, reserve every incidence between an $A$ column and a core coordinate. Index the $B$ columns and spokes by $\mathbb Z/d\mathbb Z$ and reserve the incidences $j\mapsto j+\ell$ for $0\le\ell<s$. Since $d\ge s$ the reserved graph is simple and $s$-regular, and its complement decomposes into $d$ perfect matchings. In the first $d$ rows offer the same augmented tree, using the matchings in order. After $k\le d$ rows each column spans $k$ coordinates and every coordinate belongs to $k$ columns.

For (5.1), the coordinates missing from any $j$ columns have $(r-k)j$ incidences and multiplicity at most $r-k$. At most $r-j$ coordinates are common to those columns, and none if $j>k$. The common graphic flat has the rank of this coordinate intersection, which contains the common basis vectors. Every $r-k+1$ columns span by the same multiplicity bound, proving (5.2). For (5.4), let $X$ be the span of any graphic flat. Select $\dim X$ pivot coordinates whose restrictions to $X$ are independent. The rank available in a column is its projection rank onto the missing coordinates. Summing counts each pivot at least $r-k$ times.

Figure~\ref{fig:graphic-lift} shows the reserved incidences and the two projections.

Append the given history in the $A$ columns and use the reserved cyclic matchings in the $B$ columns, one matching per row. After $u\le h$ of these rows let $k=d+u$ and $a=r-k=s-u$. Every $A$ space has the form $F_i\oplus W$, where $F_i$ is its original forest space. Every $B$ space has the form $U\oplus W_{[d]\setminus D_j}$, where $W_I$ is the span of the indicated spokes, $|D_j|=a$, and each spoke belongs to $a$ sets $D_j$.

For $c$ columns of type $A$ and $b$ of type $B$, the common graphic flat has rank equal to the rank of the common core flat of the $c$ columns, plus $d-|\bigcup_jD_j|$. For $c=0$ take the full core. Indeed a spoke present in every selected column attaches its vertex to~1 in the common refinement of the component partitions. Every other new vertex is isolated there. By the original (5.1) the core term is at most $s-c$, and the $a$-regular incidences give $|\bigcup_jD_j|\ge b$ when $a>0$. Thus the total is at most $r-c-b$. If $c+b>k$, then $c>u$ and $b>d-a$, so the common rank is zero. For (5.2), any $a+1$ columns of type $A$ span by the core condition, and any $a+1$ of type $B$ span because no spoke is omitted that often. A mixed selection contains one column spanning $W$ and one spanning $U$. These checks concern proper prefixes, where $a>0$; at a completed square all columns are trees.

For (5.4) take the span $X$ of any flat of the complete graph on $s+d+1$ vertices. Its projection $X_U$ to $U$ is spanned by core edges, since projection identifies every new vertex with vertex~1. The $A$ columns therefore contribute at least $a\dim X_U$ by the original (5.4). Each $B$ column contributes the rank of the projection of $X_W$ onto $D_j$, where $X_W$ is the projection to $W$. The pivot argument gives at least $a\dim X_W$ in total. Since $\dim X_U+\dim X_W\ge\dim X$, the inequality includes flats generated by edges between the old and new vertices.

The $A$ columns already contain all spokes, and the $B$ columns span the core. Every subsequent augmented tree thus places its core edges in the $A$ columns and its spokes in the $B$ columns. Conversely, any legal core move lifts using the next reserved cyclic matching, independently of the future.
\end{proof}

\begin{corollary}[Exact range of Bollen's criterion]\label{th:graphic-persistence}
Bollen's three conditions are sufficient at every position reachable while preserving the conditions exactly for orders $2\le N\le5$. At every order $N\ge6$, there are $N-3$ successive placements satisfying all three conditions at every prefix, followed by a tree for which every acyclic placement loses against one of two specified final trees. For $N\ge8$ every input tree can be chosen to contain the same $N-6$ pendant edges incident to a single core vertex.
\end{corollary}
\begin{proof}
Bollen proved sufficiency through order five. Theorem~\ref{th:bollen-counterexample} gives the counterexample for $N=6$, and Theorem~\ref{th:graphic-lift} gives every $N\ge11$. For $7\le N\le10$, the following finite certificates test the inequalities on the entire complete graph. The independent program \texttt{check-persistence.cpp} contains all of their input arrays. For each prefix it tests every nonempty subset of columns for (5.1) and (5.2), then every vertex partition for (5.4). For each of the $(N-1)!$ permutations of the next tree, it verifies either a dependent column or a Hall violation against one of the two final trees.
\[
\begin{array}{c|r|r|r|r}
N&\text{prefixes}&\text{partitions per prefix}&\text{acyclic replies}&\text{defeated by first tree}\\\hline
7&4&877&14&12\\8&5&4{,}140&28&14\\9&6&21{,}147&28&14\\10&7&115{,}975&28&14
\end{array}
\]
For $N=7$ the four rows, in column order, are
\[
\begin{array}{rrrrrr}
67&16&34&45&12&13\\15&24&57&23&45&16\\16&35&46&17&23&34\\26&67&17&56&14&23 .
\end{array}
\]
The next tree is $\{24,23,35,15,16,17\}$, and the two final trees are $\{15,16,17,23,36,45\}$ and $\{12,16,17,23,24,25\}$. For $8\le N\le10$ the first five columns end with the original three core forests and all the spokes. Each other column spans the core and omits two spokes. The next path and final stars are precisely those of Theorem~\ref{th:bollen-counterexample}, each with the spokes adjoined.
\end{proof}

\begin{lemma}[Assigning a spanning tree to its projected trees]\label{lem:projected-trees}
Let the vertex sets $V_1,\ldots,V_b$ meet only at a common root $o$ and let $T$ be any spanning tree of the complete graph on their union. Its edges can be partitioned as $I_1\sqcup\cdots\sqcup I_b$ so that, after all vertices outside $V_i$ are identified with $o$, the edges in $I_i$ give a spanning tree on $V_i$.
\end{lemma}
\begin{proof}
Orient $T$ away from $o$. Put an edge in $I_i$ when its child belongs to $V_i\setminus\{o\}$. In the projected graph each such child keeps its parent if that parent belongs to $V_i$, and has parent $o$ otherwise. Following parents strictly decreases the original distance to $o$ until the projected root is reached. Thus every nonroot vertex has one parent, and all reach $o$.
\end{proof}

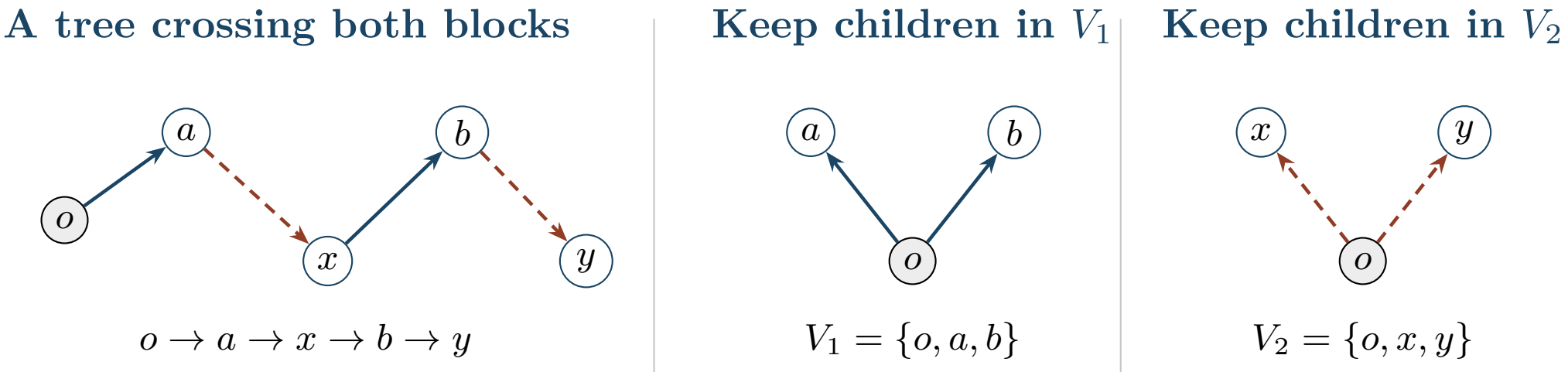
\begin{figure}[H]
\centering
\begin{tikzpicture}[head/.style={font=\small\bfseries,text=inkblue},v/.style={circle,draw=inkblue,fill=white,inner sep=1.9pt,font=\footnotesize},root/.style={v,draw=black,fill=black!7},arr/.style={-{Stealth[length=1.7mm]},line width=.85pt,inkblue},br/.style={arr,treered,densely dashed}]
\begin{scope}
\node[head] at (0,2.45) {A tree crossing both blocks};
\node[root] (o) at (-1.9,.8) {$o$};
\node[v] (a) at (-.86,1.55) {$a$};\node[v] (b) at (1.5,1.55) {$b$};
\node[v] (x) at (.35,.45) {$x$};\node[v] (y) at (2.56,.45) {$y$};
\draw[arr] (o)--(a);\draw[br] (a)--(x);\draw[arr] (x)--(b);\draw[br] (b)--(y);
\node[font=\footnotesize] at (.16,-.23) {$o\to a\to x\to b\to y$};
\end{scope}
\draw[black!22] (3.14,-.5)--(3.14,2.52);
\begin{scope}[xshift=5.35cm]
\node[head] at (0,2.45) {Keep children in $V_1$};
\node[root] (oa) at (0,.45) {$o$};\node[v] (aa) at (-.87,1.55) {$a$};\node[v] (bb) at (.87,1.55) {$b$};
\draw[arr] (oa)--(aa);\draw[arr] (oa)--(bb);
\node[font=\footnotesize] at (0,-.23) {$V_1=\{o,a,b\}$};
\end{scope}
\draw[black!22] (7.13,-.5)--(7.13,2.52);
\begin{scope}[xshift=9.2cm]
\node[head] at (0,2.45) {Keep children in $V_2$};
\node[root] (ob) at (0,.45) {$o$};\node[v] (xx) at (-.87,1.55) {$x$};\node[v] (yy) at (.87,1.55) {$y$};
\draw[br] (ob)--(xx);\draw[br] (ob)--(yy);
\node[font=\footnotesize] at (0,-.23) {$V_2=\{o,x,y\}$};
\end{scope}
\end{tikzpicture}
\caption{The child determines which block receives each edge. In the first projection the edge $x\to b$ becomes $o\to b$; in the second, $a\to x$ and $b\to y$ become edges from $o$. A column spanning all the other blocks tests exactly this projected edge. This permits the final tree to cross between blocks arbitrarily.}\label{fig:projected-trees}
\end{figure}

\begin{theorem}[An exponential number of penultimate placements]\label{th:graphic-product}
For $b\ge1$ and either $d=0$ or $d\ge5$, there is a position on $5b+d+1$ vertices satisfying Bollen's conditions at every prefix, with two trees still to come. \emph{Every} specified pair of spanning trees of the full complete graph can complete this position. For any given penultimate tree at most $5^b$ placements suffice to cover all last trees, and for one penultimate tree $5^b$ are necessary. For that tree the optimal worst-case success probability with $L\ge1$ advance messages and shared random coins is $\min(1,L/5^b)$; in particular it is $5^{-b}$ for a single unannounced choice.
\end{theorem}
\begin{proof}
Identify vertex~1 of $b$ copies of $K_6$. Their graphic incidence spaces give the direct sum $U_1\oplus\cdots\oplus U_b$. Fix a basis of tree edges in each copy and reserve a group of five columns for it. On the bipartite graph between all $5b$ columns and all $5b$ coordinates, reserve the $b$ complete five-by-five diagonal blocks. The complement is $5(b-1)$-regular. Place a repeated copy of the union of the fixed trees using a decomposition of the complement into $5(b-1)$ perfect matchings. The coordinate argument in Theorem~\ref{th:graphic-lift} verifies every prefix. For the next three rows repeat the six-vertex witness independently in each diagonal block.

After $u$ of these three rows each column contains the full spaces of the other copies, and its own forest has $u$ edges. Put $a=5-u$, $r=5b$, $k=r-a$. For (5.1), if $j_i$ columns are selected from copy $i$, the common graphic flat has rank equal to the sum of the local common-flat ranks, taking the full local rank five if $j_i=0$. Indeed a vertex in one copy can share a block of the common refinement with a vertex in another only through their shared root block. The sum is at most $\sum_i(5-j_i)=r-\sum_i j_i$. If $\sum_i j_i>k$, then every $j_i>u$ and all local common ranks vanish. For (5.2), any selection from two groups already spans the whole space, and $a+1$ columns from one group span by the local condition. For (5.4), projection $\pi_i$ onto $U_i$ identifies all vertices outside that copy with its root, so it maps each edge to zero or a core edge. The local inequalities sum to at least $a\sum_i\dim\pi_i X\ge a\dim X$ for the span $X$ of every flat of the complete graph on all vertices.

Now let $T$ be any penultimate tree of the complete graph. Partition it by its child endpoints as in Lemma~\ref{lem:projected-trees} and Figure~\ref{fig:projected-trees}. Each column in block $i$ contains $\bigoplus_{j\ne i}U_j$. Assigning an edge to it therefore tests exactly its projection to $U_i$, and after the assignment the column still contains the complementary summands. Theorem~\ref{th:graphic-offline-six} gives a menu of at most five assignments of each projected penultimate tree. Take their products. Given \emph{any} last tree, partition its edges by the same rule and choose the successful menu entry in each block. Thus $5^b$ entries suffice, even for two trees with edges crossing between all the blocks.

For the reverse bound offer the union of the $b$ distinguished six-vertex paths. Each edge must stay in its block because the columns in every other block already span it. In each block the five witness trees have pairwise disjoint sets of successful assignments. Two distinct tuples of witnesses differ in at least one block, so no penultimate assignment serves both. The $5^b$ witness tuples force $5^b$ choices.

For $d\ge5$ attach $d$ spokes at the root and reserve the five cyclic matchings on the additional $d$ columns as in Theorem~\ref{th:graphic-lift}. The complement of all reserved blocks is regular, hence gives the initial repeated rows. Use three of the spoke matchings alongside the three core moves. In the intersection-rank inequality the spokes add $d$ minus the size of the union of omitted spoke sets. In the union-rank inequality two columns from different blocks span all summands, and any $a+1$ spoke columns contain every spoke between them. In the capacity inequality the pivot-coordinate argument contributes at least $a\dim\pi_W X$ from the spoke space $W$. These are precisely the three checks in Theorem~\ref{th:graphic-lift}.

Before the penultimate move the spoke columns now omit the two unplayed cyclic matchings. Their omitted pairs form a cycle in the spoke coordinates. Lemma~\ref{lem:projected-trees} projects any incoming tree to a basis on this block, and Theorem~\ref{th:two-final-fourier} over $\mathbb R$ gives one spoke assignment accepting every last basis. The same product menus therefore work for all last trees of the larger complete graph. Adjoining the spokes to the distinguished path and witness trees retains the lower bound. At each sufficiently large order $N$, one may take $b=(N-1)/5$ when $5\mid N-1$, and $b=\lfloor(N-1)/5\rfloor-1$ otherwise.

Finally, sample a uniformly random subset of $\min(L,5^b)$ menu entries. A sender who knows the last tree and shares the coins can choose a successful member whenever the subset contains one, giving success probability at least $\min(1,L/5^b)$. Conversely, for fixed coins the $L$ messages offer at most $L$ assignments and therefore cover at most $L$ of the distinguished witness trees. Averaging over those trees proves optimality.
\end{proof}
For the distinguished tree, success with certainty therefore requires exactly $\lceil b\log_2 5\rceil$ bits in a fixed-length message about the last tree. Although every pair of trees admits a completion, this communication requirement is at least $(\log_2 5)(N-1)/5-O(1)$ bits at every sufficiently large order $N$.

\appendix

\section{Signed counts in degrees three, four and five}\label{sec:low-degree}
Here $g_r(m)$ denotes the gcd over connected simple graphs. The next
three propositions give it at every feasible width, including widths
below the exchange threshold of Theorem~\ref{th:common-primes}.
In degree two every connected graph is an even cycle with a single
unordered factorization, so $g_2(m)=1$ for every $m\ge2$.

\begin{proposition}[The exact cubic divisor at each width]\label{prop:cubic-divisor}
At every width $m\ge4$ the greatest common divisor of the signed
counts $U(D)$ of connected simple cubic bipartite graphs is $4$.
The same gcd holds when disconnected graphs are included. At width
three the only cubic graph is $K_{3,3}$ and its count is zero.
\end{proposition}
\begin{proof}
At width two the absolute multigraph counts are $2$ and $6$.
At width three a repeated edge contributes a factor of at least two
in~\eqref{eq:content-chain}. The only simple graph is $K_{3,3}$,
whose count vanishes by interchanging two inputs. Thus $4\mid h_3(3)$,
and the divisibility chain gives $4\mid h_3(m)$ thereafter.

Take a ladder with $m$ rungs, closing the two rails straight for even
$m$ and interchanging them at the closing edge pair for odd $m$.
This gives a connected simple bipartite graph for $m\ge3$.
With $a,b$ the colours entering a rung and $c,d$ those leaving it,
its transfer matrix on $\mathbb R^3\otimes\mathbb R^3$ is
\[
 T_{ab,cd}=\sum_e\varepsilon_{ace}\varepsilon_{bde}
          =\delta_{ab}\delta_{cd}-\delta_{ad}\delta_{bc}.
\]
Thus $T=Q-S$, where $S$ swaps the tensor factors and
$Q(v)=\langle v,\omega\rangle\omega$ for
$\omega=\sum_i e_i\otimes e_i$. On the scalar, symmetric traceless
and antisymmetric subspaces $T$ has eigenvalues $2,-1,1$ and
multiplicities $1,5,3$, respectively. Figure~\ref{fig:cubic-transfer} records the contraction and the signs of the closure. The straight closure contracts
to $\operatorname{tr}(T^m)$, and the crossed closure to
$\operatorname{tr}(ST^m)$. Dividing by six gives
\[
             |U(D)|=\frac{2^m+8(-1)^m}{6}.
\]
For $m\ge4$ this number has $2$-adic valuation exactly two.

At $m=4$ the ladder has count four, and for $m\ge5$
Theorem~\ref{th:stable-content} excludes every odd common prime.
The ladder valuation now proves $g_3(m)=4$.

At every $m\ge4$ a connected graph can also have absolute count
a power of two. Start with the ladders of widths four and five
(both have count four) and the width-six graph with row neighbourhoods
\[
  012,\quad013,\quad024,\quad235,\quad145,\quad345.
\]
Its six perfect matchings through $00$ contribute $2,1,1,1,1,-2$
in lexicographic order: a residual union of $h$ even cycles has
$2^{h-1}$ unordered decompositions with sign product $(-1)^{6-h}$.
Joining any seed to the four-rung ladder adds three to the width
and multiplies the absolute count by four.
\end{proof}

\begin{figure}[tbp]
\centering
\begin{tikzpicture}[capn/.style={font=\small\bfseries,text=inkblue,anchor=west},
 lab/.style={font=\footnotesize,anchor=west},
 rail/.style={draw=inkblue,line width=.9pt},
 v/.style={circle,fill=inkblue,inner sep=2.1pt}]
\node[capn] at (0,0) {A rung with colour $e$};
\draw[rail] (.50,-.78)--(2.75,-.78) (.50,-1.79)--(2.75,-1.79);
\draw[treered,line width=1.1pt] (1.58,-.78)--(1.58,-1.79);
\node[v] at (1.58,-.78) {}; \node[v] at (1.58,-1.79) {};
\node at (.22,-.78) {$a$}; \node at (.22,-1.79) {$b$};
\node at (3,-.78) {$c$}; \node at (3,-1.79) {$d$}; \node[treered] at (1.85,-1.28) {$e$};
\node[lab] at (0,-2.58) {$T_{ab,cd}=\sum_e\varepsilon_{ace}\varepsilon_{bde}$.};
\draw[black!22] (3.72,.1)--(3.72,-2.88);
\begin{scope}[xshift=4.03cm]
\node[capn] at (0,0) {The two contractions};
\draw[rail] (.30,-.66) to[out=0,in=0] (.30,-1.72);
\draw[rail] (1.72,-.66) to[out=180,in=180] (1.72,-1.72);
\node at (2.13,-1.19) {$-$};
\draw[rail] (2.6,-.66)--(3.93,-1.72);
\draw[rail,preaction={draw=white,line width=2.8pt}] (2.6,-1.72)--(3.93,-.66);
\node[font=\footnotesize] at (1.0,-2.05) {$\delta_{ab}\delta_{cd}$};
\node[font=\footnotesize] at (3.27,-2.05) {$\delta_{ad}\delta_{bc}$};
\node[lab] at (0,-2.58) {$T=Q-S$ on $\mathbb R^3\otimes\mathbb R^3$.};
\end{scope}
\draw[black!22] (8.33,.1)--(8.33,-2.88);
\begin{scope}[xshift=8.6cm]
\node[capn] at (0,0) {Closing the rails};
\node[lab,anchor=north west] at (0,-.32) {\begin{tabular}{@{}lrrr@{}}space & dim. & $T$ & $S$\\\hline
scalar & 1 & 2 & 1\\
sym. traceless & 5 & $-1$ & 1\\
alternating & 3 & 1 & $-1$
\end{tabular}};
\node[lab] at (0,-2.22) {straight\quad $\tr(T^m)$};
\node[lab] at (0,-2.58) {crossed\quad $\tr(ST^m)$};
\end{scope}
\end{tikzpicture}
\caption{Closing a ladder computes the signed colour count. Summing the rung colour gives two pairings of the four ports. The first pairing acts by three on the scalar line and vanishes on its orthogonal complement. The second exchanges the tensor factors. Crossing the closing rails multiplies just the alternating part of the trace by $-1$. Dividing by the six colour orders yields the unordered signed count.}\label{fig:cubic-transfer}
\end{figure}

\begin{proposition}[The exact quartic divisor at each width]\label{prop:quartic-divisor}
For connected simple $4$-regular bipartite graphs of width $m$, the
gcd of the signed counts is $24$ for $m=4,5$ and $8$ for every $m\ge6$.
The same values hold without the connectedness requirement.
\end{proposition}
\begin{proof}
Apply the same contraction~\eqref{eq:content-chain} with $r=4$.
At width two the absolute values are $j!(4-j)!$,
with $j$ parallel edges in each diagonal cell, and hence are all even.
Every width-three graph has a repeated edge, so its value is divisible
by four. At width four a repeated edge gives divisibility by eight.
The sole simple graph $K_{4,4}$ has absolute count $24$, as the
calculation below also shows. The reduction proves divisibility by
eight at every larger width.

For all $m\ge4$ let $D_m$ have offsets $0,1,2,3$ modulo $m$. We claim
\[
       24|U(D_m)|=
       \left|64+20(-2)^m+6\bigl((2\mathrm{i})^m+(-2\mathrm{i})^m\bigr)\right|.
\]
The transfer in~\eqref{eq:cyclic-transfer} has
$4\binom42 4=96$ states. It preserves the multiplicity vector of the
four colours. The following small blocks give its characteristic
polynomial; the transition rule above determines every entry.
\[
\begin{array}{c|r|r|l}
 \text{sorted multiplicities}&\text{blocks}&\text{size}&
      \text{characteristic polynomial of each block}\\ \hline
 0,1,2,3&24&1&x-1\\
 0,2,2,2&4&3&(x-1)^2(x+2)\\
 1,1,1,3&4&3&(x-1)^2(x+2)\\
 1,1,2,2&6&8&(x-1)^4(x+2)^2(x^2+4)
\end{array}
\]
For reproducibility, \texttt{check-characteristic.py} forms the
blocks and calculates their characteristic polynomials using the
integer traces of the first eight powers. Multiplication gives
$(x-1)^{64}(x+2)^{20}(x^2+4)^6$, proving the trace formula.
At $m=4$ the trace is $576$; for $m\ge5$ it is $64$ modulo $128$.
Thus every $U(D_m)$ has $2$-adic valuation three.

The checker also exhibits connected graphs at widths
$6,7,8,9,10$ have respective absolute counts $16,16,16,64,16$.
The width-sum-minus-one join with the width-six graph increases the
width by five and multiplies the absolute count by sixteen. Thus a
connected graph with a power-of-two count exists at every width
$m\ge6$. The cyclic witness removes all powers of two above eight
from the gcd. At widths four and five the only graphs up to labelling
are $K_{4,4}$ and $K_{5,5}$ with one matching omitted. Both are the
cyclic graphs above and have absolute count $24$.
\end{proof}
Thus rank four admits a signed certificate at every feasible width
in characteristic at least five, and precisely at widths $m\ge6$
in characteristic three. In rank three every odd characteristic
admits precisely the widths $m\ge4$. In characteristic two every
signed count in either rank vanishes.

\begin{proposition}[The quintic divisor at every width]\label{prop:quintic-divisor}
The stable divisor in degree five is $g_5=384$. More precisely the
normalized multigraph gcd is $384$ at every $m\ge7$, and the
connected-simple gcd is $384$ at every $m\ge8$. The connected-simple
counts have gcd $0,2304,3072$ at widths $5,6,7$, respectively.
\end{proposition}
\begin{proof}
At width two the multigraph counts have absolute values $j!(5-j)!$,
hence are multiples of four. At widths three and four every graph
has a repeated edge. The contraction on a repeated edge increases
the lower bound on the common $2$-adic valuation by one at each step.
The same argument gives lower bounds $5,6,7$ at widths $5,6,7$
once the simple graphs have been checked. At width five $K_{5,5}$
has zero count by input transposition. At width six the unique
simple graph has absolute count $2304$. At width seven the complement
is $2$-regular. The cycle half-lengths partition seven into parts at
least two; for $(7),(5,2),(4,3),(3,2,2)$ the absolute counts are
$3072,0,0,0$, respectively. Direct summation over matchings through
a fixed edge gives these values; the ancillary checker reproduces them.
Consequently $2^7\mid h_5(m)$ at every $m\ge7$.

For the five-offset transfer, $N_5=2500$ and
$d_2=\operatorname{rank}_{\mathbb F_2}((T\bmod2)^{2500})$ by the
proof of Theorem~\ref{th:stable-content}.
Repeated squaring and binary row reduction on the nine types of
conserved-multiplicity blocks give $d_2=1024$. The largest block has
dimension $110$; \texttt{check-characteristic.py} constructs each
block directly from the five offsets. Thus
$v_2(h_5(m))\le10-v_2(5!)=7$ at all widths.
Theorem~\ref{th:first-valuation-band} gives $v_3(h_5(m))=1$
at every $m\ge2$. The two-shift multigraph excludes every
other prime. Theorem~\ref{th:stable-content} gives equality of the
simple and multigraph gcds for $m>16$.

For $8\le m\le16$ use the five consecutive offsets and one other
graph obtained by exchanging the output endpoints of edges $(0,0)$
and $(2,6)$. Both graphs contain the shifts one and two and so are
connected. Dividing the gcd of their two counts by $384$ gives,
in increasing width order,
\[
                    1,\ 1,\ 35,\ 7,\ 1,\ 1,\ 1,\ 5,\ 7 .
\]
To verify this short table, the transfer for the second graph processes
the first three inputs with output sets $\{1,2,3,4,6\}$,
$\{1,2,3,4,5\}$ and $\{0,2,3,4,5\}$. Write $B$ for this three-row
transition, using the same insertion signs and recording completed
columns $0,1,2$. Its initial and final states have the usual
multiplicities, so the two counts are the absolute traces of
$T^m$ and $BT^{m-3}$ divided by $5!$. Relabelling the five colours
preserves closed-walk signs, so one block calculation per sorted
multiplicity vector suffices. The ancillary checker computes both
traces over the integers. At these widths Theorem~\ref{thm:online-surplus}
provides a signed witness in characteristic five (prime rank) and
in characteristic seven (degree descent). A witness for either prime
can be taken connected: the same-width exchange between two separate
components preserves simplicity and at least one term survives.
Thus neither extra factor divides the gcd, as required.
\end{proof}

\section{Whole rows in small even ranks}\label{sec:even-examples}
The uniform-prefix obstruction gives the upper bound in every case below. We use ranks in the disclosed restriction, treating repeated occurrences as labelled parallel copies.

At the last step of each construction we know joint ranks of pairs of columns. Suppose $t$ rows have been placed in rank $n\ge2t$. For $1\le x<t$ join two columns $C,D$ when
\[
                    r(C\cup D)>2t-x.
\]
An independent $x$-set $X$ cannot be blocked at both ends of such an edge, since $r(\operatorname{cl}C\cap\operatorname{cl}D)\le 2t-r(C\cup D)<x$. The columns available to $X$ therefore form a vertex cover. If every such cover has size at least $x$, Hall's inequality holds at that size. In particular, it suffices to exhibit $x$ disjoint edges. For $x=t$ every blocked column has the closure of $X$ and contains a different first-row element in that flat. There are at most $t$ blocked columns, leaving at least $n-t\ge t$ available. For $x>t$ every column is available.

For rank four split the first basis into two pairs $G,H$. On the second basis the contractions $M/G,M/H$ satisfy the union inequality, since submodularity gives
\begin{equation}\label{eq:two-block-oracle}
 [r(X\cup G)-r(G)]+[r(X\cup H)-r(H)]\ge |X|
\end{equation}
whenever $G\cup H$ is a basis and the two parts are disjoint. The four entries in each pair of columns are therefore independent. Either pair supplies the edge required by the rank test at $x=1$, so the third row can be placed.

\begin{theorem}[Four undisclosed bases of a matroid]\label{th:oracle-six}
For every $n\ge6$, the first four bases of an arbitrary rank-$n$ matroid can be placed irrevocably so that every column is independent. The algorithm uses only the rank function of the elements revealed so far. For $n=6,7$, four is the largest possible number in Bollen and Draisma's Problem~5.1.
\end{theorem}

\begin{proof}
First take $n=6$. Partition the six columns into three pairs and let $G_i$ be their first-row entries. Put $A_i=B_1\setminus G_i$. Partition the second basis as $P_1\sqcup P_2\sqcup P_3$ so that $A_i\cup P_i$ is a basis for each $i$. To see this, take $X\subseteq B_2$, $x=|X|$, and select a basis $I\subseteq B_1$ of the contraction $M/X$ restricted to $B_1$; it has size $6-x$. Each element of $I$ occurs in two of the $A_i$, so
\[
 \sum_i\bigl(r(X\cup A_i)-4\bigr)
 =3x-12+\sum_i r_{M/X}(A_i)\ge 3x-12+2(6-x)=x.
\]
Edmonds's matroid union theorem~\cite{Union}, applied on $B_2$ to the three contractions $M/A_i$, gives the partition. Each part has size two because the three ranks are at most two and the ground set has size six. Assign the two elements of $P_i$ to the column pair of $G_{i+1}$, using subscripts cyclically. Write $S_i$ for the union of the entries in column pair $i$. Since $G_{i+1}\subseteq A_i$, each $S_i$ is independent of size four. Any two of the $S_i$ span: if pair $i$ is omitted, the remaining entries contain $A_i\cup P_i$.

The common flat $\bigcap_i\operatorname{cl}(S_i)$ has rank at most two by submodularity applied to two four-element sets spanning rank six. At least one pair has neither of its columns contained in this common flat. Otherwise the common flat would contain three independent first-row elements, one from each pair. Relabel this pair as pair 3, and call its two individual columns $C,D$. Since $C\cup D=S_3$ is independent, $\operatorname{cl}(C)\cap\operatorname{cl}(D)$ has rank zero.

For the third basis, use on $B_3$ the rank-two truncations of $M/S_1$ and $M/S_2$, and the rank-one truncations of $M/C$ and $M/D$. We verify the union inequalities for $X\subseteq B_3$. Write $x=|X|$ and $u_i=r(X\cup S_i)-4$ for $i=1,2$. For $x=1$ one of $C,D$ can be extended. For $x=2$ either both can be extended or $X$ spans the flat of the blocked column. The other column can then be extended and at least one $u_i$ is positive by the choice of pair~3. For $x=3$ both individual columns can be extended, and $\operatorname{cl}(S_1)\cap\operatorname{cl}(S_2)$ has rank at most two, giving a positive $u_i$. For $4\le x\le6$ the individual columns contribute two. Since $S_1\cup S_2$ spans, submodularity on $X\cup S_1$ and $X\cup S_2$ gives $u_1+u_2\ge x-2$. Each $u_i$ is already at most two. Thus the whole third basis can be partitioned into the required parts of sizes $2,2,1,1$. Each of pairs 1 and 2 now consists of two three-element columns whose union is a basis.

Figure~\ref{fig:oracle-six} shows the two retained pairs.
\begin{figure}[tbp]
\centering
\begin{tikzpicture}[x=1cm,y=1cm,
 hd/.style={font=\small\bfseries,anchor=west,text=inkblue},
 block/.style={line width=.65pt,draw=black!52,minimum width=1.47cm,minimum height=.50cm,font=\small},
 lab/.style={font=\footnotesize,anchor=west},arr/.style={-{Latex[length=3pt]},draw=black!60}]
\node[hd] at (0,0) {After the second basis};
\foreach \i/\p in {1/3,2/1,3/2}{
 \pgfmathsetmacro{\x}{.75+(\i-1)*1.68}
 \node[block,fill=inkblue!8] at (\x,-.75) {$G_{\i}$};
 \node[block,fill=treered!10] at (\x,-1.27) {$P_{\p}$};
 \draw[black!46,line width=.6pt] (\x-.73,-1.65)--(\x-.73,-1.75)--(\x+.73,-1.75)--(\x+.73,-1.65);
 \node[font=\small] at (\x,-2.03) {$S_{\i}$};}
\node[lab] at (0,-2.64) {For example, $S_2\cup S_3$ contains};
\node[lab] at (0,-3.01) {the basis $G_2\cup G_3\cup P_1$.};
\draw[black!24] (5.28,.12)--(5.28,-3.25);
\begin{scope}[xshift=5.55cm]
\node[hd] at (0,0) {Allocating the third basis};
\foreach \x/\nm in {.65/1,2.09/2}{
  \node[block,minimum width=1.28cm,fill=inkblue!8] at (\x,-.75) {$S_{\nm}$};
  \draw[arr] (\x,-1.91)--(\x,-1.10);
  \node[font=\small,align=center] at (\x,-2.18) {$2$};}
\foreach \x/\nm in {3.42/C,4.29/D}{
 \node[block,minimum width=.75cm,fill=treered!10] at (\x,-.75) {$\nm$};
 \draw[arr] (\x,-1.91)--(\x,-1.10);
 \node[font=\small] at (\x,-2.18) {$1$};}
\node[font=\footnotesize] at (3.85,-.36) {$S_3$};
\node[lab] at (0,-2.64) {Each retained pair now spans rank $6$.};
\node[lab] at (0,-3.01) {Its two column flats meet in rank $0$.};
\end{scope}
\end{tikzpicture}
\caption{Two disjoint pairs for the fourth move in rank six. Each box on the left holds two entries. Cyclic placement of the $P_i$ makes every $S_i$ independent and every two $S_i$ spanning. After renumbering, neither column $C,D$ of $S_3$ is contained in the common flat. The arrows give the quotas in the matroid partition of the third basis. Once each retained pair is a basis, every incoming nonloop can extend at least one column in each of the two pairs.}\label{fig:oracle-six}
\end{figure}
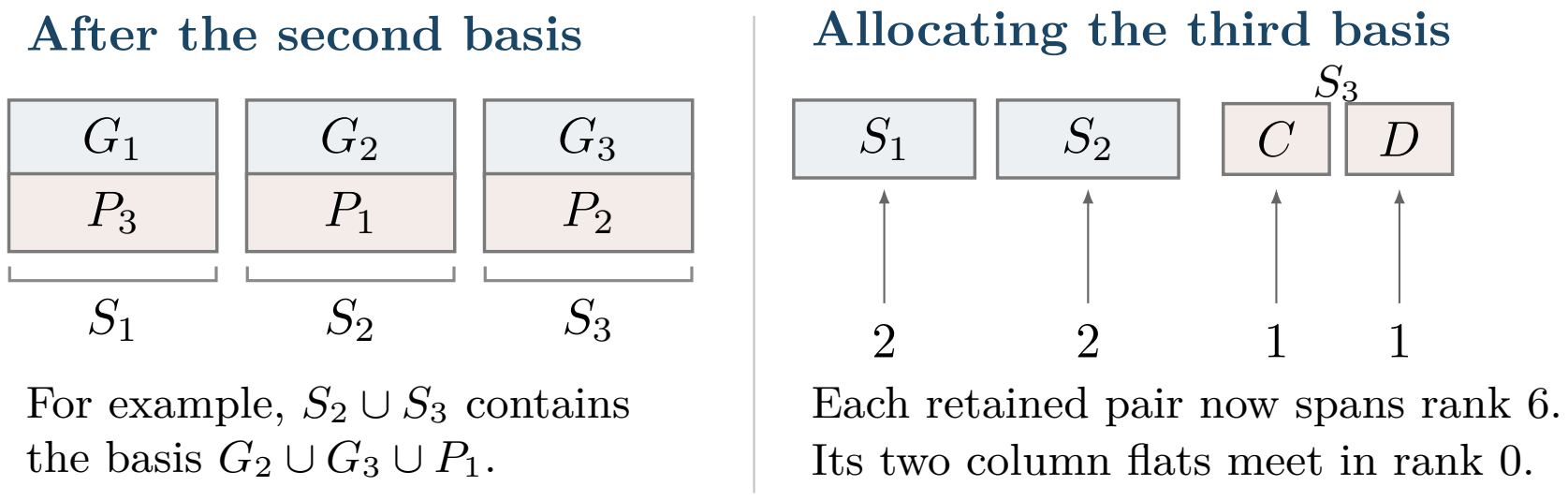

The two rank-six pairs give the required vertex covers for $x=1,2$, so the fourth row can be placed. Monotonicity in rank gives the assertion for $n>6$.

\end{proof}

\begin{theorem}[Five undisclosed bases]\label{th:oracle-eight}
An algorithm using only the rank function on the revealed entries can place five successive bases of an arbitrary rank-$n$ matroid whenever $n\ge8$. In ranks eight and nine the bound is sharp.
\end{theorem}
\begin{proof}
Take $n=8$ and divide the columns into two groups of four. By \eqref{eq:two-block-oracle}, the second basis can be distributed so that the eight entries of either group are independent.

Split each group into two pairs of columns. Write $S_i$ for the four entries in pair $i$, with the original groups indexed by $\{1,2\}$ and $\{3,4\}$.

For the third basis $B_3$ we give each pair two entries extending its entire $S_i$. For $X\subseteq B_3$, put $x=|X|$ and $u_i=r(X\cup S_i)-4$. In each original group the two ranks sum to at least $x$, as above, and $0\le u_i\le4$. Hence $\min(2,u_i)\ge u_i/2$ and the four truncated ranks sum to at least $x$. Edmonds's theorem applies, and all four pairs now have six jointly independent entries.

For the fourth basis preserve the first group's two pairs, denoting their six-element sets by $S'_1,S'_2$. The four columns in the second group will each receive one entry extending it. Take $X\subseteq B_4$, $x=|X|$. When $x=1,2$, each of the two released pairs offers at least one column, since its two column spans have intersection of rank zero. When $x=3$, at most one of the four released columns spans $X$: any two of them contain four independent entries from their first two rows. Thus at least three released columns are available. At $x=4$ all four are available. For $5\le x\le8$ these four are available, while $v_i=r(X\cup S'_i)-6$ satisfies
\[
  v_1+v_2\ge x-4,
\]
because $S'_1\cup S'_2$ contains the first group's original basis of eight entries. Both $v_i$ are at most two. The union theorem places the fourth basis. The first group's two pairs now span rank eight, and either pair of the second group still spans rank at least six.

The two rank-eight pairs and one pair of rank at least six give the required covers for $x=1,2,3$. Thus the fifth row can be placed. Monotonicity in rank gives the assertion for $n>8$.

\end{proof}

\begin{theorem}\label{th:oracle-ten}
Six whole rows are attainable from rank queries in rank ten. In particular $K(10)=6$.
\end{theorem}
\begin{proof}
Divide the ten columns into two groups of five. The two-contraction argument at the start of Theorem~\ref{th:oracle-eight} places the second row so that all ten entries of either group form a basis. Select one column $L$ in the first group. At least one of the five columns $D_i$ of the other group has $r(L\cup D_i)=4$. Indeed their ten entries form a basis, so $\sum_i r_{M/L}(D_i)\ge8$ and each term is at most two. Pair $L$ with such a column. Split the four remaining columns in each group into two pairs. All five pairs now have rank four.

Preserve the independence of each pair when the third row arrives. Inside each original group its two internal pairs have jointly independent old entries. As in Theorem~\ref{th:oracle-eight}, the two raw contraction ranks of such a pair of four-sets sum to at least $x$ on a set $X$ of $x$ input elements: the union of the four-sets has rank eight. After truncation at two, each original group contributes at least $\min(2,x)$ for $x\le4$. For $x=5$ both raw ranks are at least one and their sum is at least five, so each group contributes at least three. For $x\ge6$ all five pairs give two. Thus each pair has six independent entries after three rows.

For the fourth row release the four columns of the second group's internal pairs, and retain the other three pairs under rank-two contraction quotas. For $x=1,2$ the released pairs each contribute a neighbour. For $x=3$ at most one released column can block $X$, since any two released columns already had four jointly independent entries after row two. For $x\ge4$ all four released columns can be extended. The old six-element unions of the first group's two internal pairs together span at least eight, since they contain the eight initial entries of their four columns. Their two raw ranks therefore sum to at least $x-4$, enough after truncation for $x=5,6$. For $x=7$ each of the three retained pairs contributes at least one, and for $x\ge8$ each contributes two. The union theorem thus retains three independent pairs of eight entries. The other two pairs still have rank at least six.

Choose two of the retained pairs $A,B$ with different rank-eight closures. This is possible since all three retained pairs together contain all ten initial entries of the first original group. Name the third retained pair $C$ and the released pairs $D,E$. For the fifth row require $A$ to gain two in union rank and $B$ to gain one. Let $C$ and $E$ use their individual slots and require $D$ to gain one if its rank is six; otherwise use its individual slots too. These are exactly the three matroids used in Theorem~\ref{th:oracle-half}. For incoming $X$ of each possible size, their respective lower bounds are
\[
\begin{array}{c|rrrrrrrrrr}
 x&1&2&3&4&5&6&7&8&9&10\\\hline
 A&0&0&0&0&0&0&0&0&1&2\\
 B&1&1&1&1&1&1&1&1&2&2\\
 C&1&1&1&1&2&2&2&2&2&2\\
 D&0&0&1&1&1&1&2&2&2&2\\
 E&0&0&1&1&2&2&2&2&2&2\\\hline
 \text{sum}&2&2&4&4&6&6&7&\mathbf{7}&9&10
\end{array}
\]
At $x=8$ the displayed lower bounds sum to seven. Equality in the bound for $A$ forces $X$ to span the eight-flat of $A$, while equality for $B$ forces it to span the eight-flat of $B$. Since these flats differ, one of the two contributions increases. Consequently the fifth row can be placed, leaving pairs of ranks at least $10,9,8,7,6$ in that order.

The first $x$ of these pairs give the required cover for every $1\le x\le4$, so the sixth row can be placed.

\end{proof}

\begin{proposition}[Seven rows in rank twelve]\label{th:oracle-twelve}
In the rank-oracle game, $K(12)=7$.
\end{proposition}
\begin{proof}
After two rows form two groups of six columns, each carrying a basis,
by the two-block exchange used in rank eight. Within the first group
take three pairs $A_1,A_2,A_3$, and within the second take $P_1,P_2,E$.
Their entries are independent four-sets. We use the following demands on
the next row. A full pair must gain two in union rank. For a lower
target that requires a gain of one, use the rank-two partition matroid
in Theorem~\ref{th:oracle-half}. Once the target is met, or if a pair is
released, use its individual column slots. In all checks below, $x$
denotes the cardinality of a subset $X$ of the unassigned elements of
the arriving basis.

The ranks required at the end of each move are as follows. The last two columns track the unions that exclude a common blocking flat.
\[
\begin{array}{c|rrrrrr|rr}
\text{rows}&A_1&A_2&A_3&P_1&P_2&E&A_1\cup A_2&P_1\cup P_2\\\hline
2&4&4&4&4&4&4&8&8\\
3&6&6&6&6&6&6&10&9\\
4&8&8&8&7&7&6&11&9\\
5&10&10&9&8&8&6&12&9\\
6&12&11&10&9&8&6&12&9
\end{array}
\]
\emph{Third row.}
Choose $z_1,z_2$ independent modulo $A_1\cup A_2$, and assign one
to each $A_i$ for $i=1,2$. Choose a third basis element $w$ outside the
span of $P_1\cup P_2$ and put it in $P_1$. These choices exist since
the two old unions have rank eight in rank twelve. Fill all pairs to
rank six. The three forced pairs use the rank-one contractions by their
new five-sets; the other three use rank-two truncations of contraction
by their four-sets. The complementary old four-sets $P_2,E$ in their
eight-element union together contribute at least $\min(2,x)$.
The augmented sets $A_1\cup\{z_1\}$ and $A_2\cup\{z_2\}$ are skew,
with joint rank ten, so contribute at least one for $x\ge1$.
This covers $x\le3$. For $x=4$ we need two units in addition to
$P_2,E$. If $A_3$ contributes, the augmented $A_i$ already give one.
If $A_3$ spans $X$, both augmented $A_i$ contribute, since each
contains a four-set skew to $A_3$: its span therefore meets $\operatorname{cl}(A_3)$ in rank at most $5+4-8=1$. For $x=5$ every slot matroid
contributes at least one: a five-set containing its forced element
cannot span an independent five-set from the remaining basis.
For $x\ge6$ all nine quotas are available. Thus every pair reaches
rank six, $r(A_1\cup A_2)\ge10$ and $r(P_1\cup P_2)\ge9$.

\emph{Fourth row.}
Grow all three $A_i$ fully, require $r(P_i)\ge7$ for $i=1,2$,
and release $E$. If $r(A_1\cup A_2)<11$, force
$z\notin\operatorname{cl}(A_1\cup A_2)$ into $A_1$; the augmented
union now has rank at least eleven. If its rank was already at least
eleven, one can still force an element outside $A_1$ into $A_1$.
For $x=1,2$ both $P_i$ contribute at least one. At $x=3$ the
two individual columns of $E$ provide at least one more, since
their six-set is independent. At $x=4,5,6$ both individual slots
are available and both $P_i$ contribute at least one. For $x=5$,
one further unit comes from $A_1,A_2$, since the spans of the
augmented seven-set and the six-set have intersection of rank at most
$7+6-11=2$. At $x=6$ the unconstrained $A_2,A_3$ together contribute at least two. If one spans $X$, the other has contraction rank at least two because their joint rank is at least eight. At $x=7$ both $P_i$
contribute two, both slots of $E$ are available, and the unconstrained
$A_2,A_3$ each contribute at least one. For $x\ge8$ the eleven
quotas are available. The $A_i$ now have rank eight and the joint
rank of the first two is at least eleven.

\emph{Fifth row.}
Grow $A_1,A_2$ fully, require $r(A_3)\ge9$ and both $r(P_i)\ge8$,
and release $E$. If the joint rank of $A_1,A_2$ is eleven, force
an outside element into $A_1$; if it is twelve, force any element
outside $A_1$ there. Their old spans after this one assignment have
ranks nine and eight, and intersection of rank at most five.
For $x\le4$ use $A_3,P_1,P_2,E$: their column intersections
have ranks at most $0,1,1,2$, and each contributes at least one
when $x$ exceeds its intersection rank. For the next five sizes the four contributions to the matroid-union inequality are bounded below as follows:
\[
\begin{array}{c|ccccc}
x&5&6&7&8&9\\\hline
E&2&2&2&2&2\\
P_1,P_2&2&2&3&4&4\\
A_3&1&1&1&1&2\\
A_1,A_2&0&1&1&1&1\\\hline
\text{sum}&5&6&7&8&9
\end{array}
\]
The last line of contributions uses the intersection bound five. At $x=7$, if each $P_i$ gave only one unit, both would have rank seven and span $X$. This would give $r(P_1\cup P_2)=7$, contradicting the retained lower bound nine. For $x\ge10$ all eleven
quotas are available. Now the first two $A_i$ have rank ten and
joint rank twelve.

\emph{Sixth and seventh rows.}
The intersection $T$ of the spans of $A_1,A_2$ has rank at most
eight; choose the name $P_1$ for a pair not contained in $T$,
since $r(P_1\cup P_2)\ge9$. Grow $A_1$ fully, require ranks
$11,10,9$ for $A_2,A_3,P_1$, and release $P_2,E$.
For $x\le5$ the column intersections in $A_2,A_3,P_1,P_2,E$
have ranks at most $0,1,2,2,4$, giving at least $x$ units.
For $x=6,7$ the four individual slots and one from each of
$A_2,A_3,P_1$ suffice. At $x=8$ failure would force $X$ into
the spans of both $A_1,A_2$, and $P_1$ to be a rank-eight pair
spanning $X$, contrary to its choice. At $x=9$ the released
slots, both units of $P_1$, and one from each of $A_2,A_3$
give eight. Since $X$ is not in $T$, either $A_1$ contributes
or $A_2$ contributes two. At $x=10$, $A_3$ also contributes two,
and the same argument gives ten. At $x=11$ only the second unit
of $A_1$ could be absent, and at $x=12$ every quota is available.
This verifies all applications of the union theorem.

The pairs $A_1,A_2,A_3,P_1,P_2$ now have ranks at least $12,11,10,9,8$. The first $x$ give the required cover for $1\le x\le5$, so the seventh row can be placed.

\end{proof}

\section{Fixed-operator announcements and spanning trees}\label{sec:disclosure}

Fix $n=p+1$ labelled vertices. A collection of announcements is
fixed before any tree is chosen. Each spanning tree must admit at
least one announcement from the collection. A leaf announcement
$(v,w)$ means that $v$ is a leaf and $w$ is its neighbour.
More generally, an announcement may specify a linear operator of
nonzero trace over $\mathbb F_p$ that is diagonal in the edge basis
of every tree admitting that announcement. These are precisely the
operators that can be used as fixed linear combinations of the basis
projections on each such tree. For every $n\ge3$, let $L_n$ be the minimum number of oriented leaf announcements covering all spanning trees of $K_n$, and let $M_n$ be the minimum number of spanning cut-vertex hosts covering them. When $n=p+1$, these hosts describe exactly the announcements available from fixed nonzero-trace operators, as the proof below shows.

\begin{theorem}\label{th:disclosure}
The minimum number of fixed-operator announcements for one tree is
\[
 M_{p+1}=\begin{cases}
 3 & p=2,\\
 6 & p=3,\\
 20 & p=5,\\
 p^2-p+1 & p\ge7.
 \end{cases}
\]
Oriented leaf edges attain the minimum at every prime except $5$,
where they require $21$ announcements. Equivalently, $M_n$ is the
least number of connected graphs with a cut vertex on the given
vertices whose spanning trees cover all spanning trees of $K_n$.
For the graph covering problem the formula $n^2-3n+3$ holds at every
order $n\ge7$. At the remaining order $n=5$ the minimum is $11$.
\end{theorem}

\begin{proof}
First suppose $n\ge5$. There are $n(n-1)$ possible oriented leaf edges. If two omitted
arcs have disjoint endpoints, a Hamilton path can have them as its
two leaf edges. Thus the underlying edges of the omitted arcs are
pairwise intersecting. Such a family lies in a star or a triangle:
once two edges meet at $z$, an edge missing $z$ must join their other
endpoints. A triangle accounts for at most six omitted arcs. A star
at $z$ accounts for at most $2(n-1)-1$, since at least one inward arc
must be available for the spanning star at $z$.

This last bound is attained. Omit all arcs incident with $z$ except
one directed towards $z$. If $z$ is a leaf of a tree, a second leaf
has an edge disjoint from $z$. If $z$ is internal and every leaf is
adjacent to $z$, the farthest vertex from $z$ has distance one, so
the tree is the star at $z$. The retained inward arc handles this
tree. All other trees have a leaf edge disjoint from $z$. This proves
the formula $L_n=n^2-3n+3$ and the upper bound on $M_n$.

Let $G$ be the union of the trees admitting a given operator. Each edge vector of $G$ is an eigenvector. Along a cycle the unique linear dependence forces all edge eigenvalues to agree, the circuit argument of Proposition~\ref{prop:operator-hosts}. In a $2$-connected graph every two edges lie on a common cycle, which would make the operator scalar of trace zero in dimension $p$. Thus $G$ has a cut vertex $z$. Partition the components of $G-z$ into two nonempty groups and complete the vertices on each side, including $z$, to a clique. Conversely, the two clique spans are complementary, and projection onto either summand has rank between $1$ and $p-1$. Its trace is nonzero and every spanning tree of the host is an eigenbasis. Hence both the minimum number of operators and the minimum number of hosts can be computed using pairs of cliques meeting in one vertex.

A clique of size two gives a leaf announcement. Suppose $n\ge10$ and a smaller
collection is possible. Write $t$ for the number of oriented leaf
announcements absent and $k$ for the number of other announcements,
after enlarging each host to a pair of cliques as above. Then
$k\le T:=t-2n+2$. If $T=0$, the collection consists entirely of leaf
announcements, contrary to the formula for $L_n$. Thus $T>0$.

Let $D$ be the number of unordered pairs of vertex-disjoint absent
arcs. Each pair gives $(n-4)!$ Hamilton paths with those exact leaf
edges. All these paths require one of the $k$ other announcements.
Consider such a host with $a\le b$ vertices beyond the cut vertex on
its two sides, where $a,b\ge2$ and $a+b=n-1$. A Hamilton path in the
host traverses one side, then the cut vertex, then the other side.
Its leaf arc on the larger side must be one of the $t$ absent arcs.
Figure~\ref{fig:path-capacity} shows the count for a fixed pair of end arcs. Fixing just the arc on the larger side leaves at most $a!(b-2)!$ choices of path.
Since $a,b-2\ge2$ and their sum is $n-3$, this product is at most
$2(n-5)!$. Therefore
\[
                   D\le\frac{2kt}{n-4}\le\frac{2tT}{n-4}.
\]

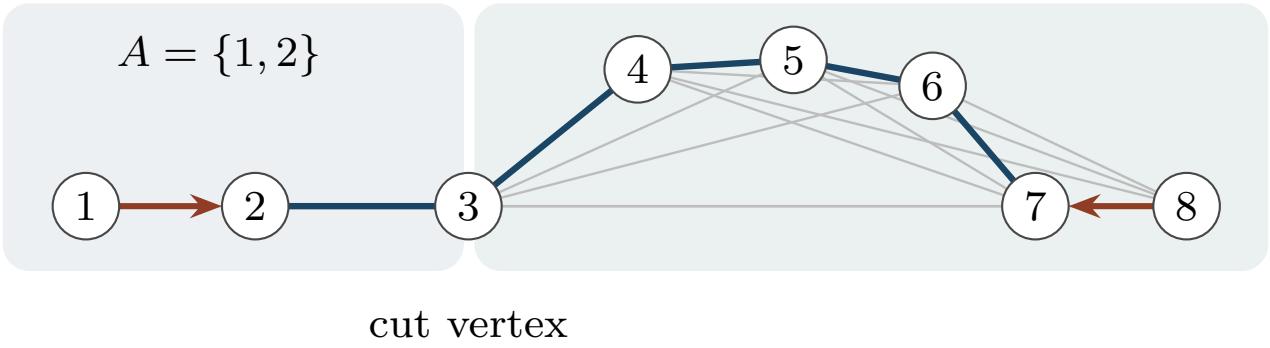
\begin{figure}[htbp]
\centering
\begin{tikzpicture}[x=1cm,y=.78cm,v/.style={circle,draw=black!72,fill=white,minimum size=4.4mm,inner sep=0pt,font=\scriptsize},arc/.style={-{Stealth[length=2.1mm]},line width=1.15pt,treered}]
\fill[inkblue!8,rounded corners=5pt] (-.55,-.55) rectangle (2.5,1.72);
\fill[softteal!9,rounded corners=5pt] (2.57,-.55) rectangle (7.82,1.72);
\coordinate (x1) at (0,0);\coordinate (x2) at (1.12,0);\coordinate (x3) at (2.53,0);\coordinate (x4) at (3.65,1.16);\coordinate (x5) at (4.68,1.24);\coordinate (x6) at (5.6,1.02);\coordinate (x7) at (6.28,0);\coordinate (x8) at (7.28,0);
\foreach \i/\j in {1/3,2/3,3/4,3/5,3/6,3/7,3/8,4/5,4/6,4/7,4/8,5/6,5/7,5/8,6/7,6/8}{\draw[black!26,line width=.45pt] (x\i)--(x\j);}
\foreach \i/\j in {2/3,3/4,4/5,5/6,6/7}{\draw[inkblue,line width=1.2pt] (x\i)--(x\j);}
\draw[arc,shorten >=2.2mm] (x1)--(x2);\draw[arc,shorten >=2.2mm] (x8)--(x7);
\foreach \i in {1,...,8}{\node[v] at (x\i){\i};}
\node[font=\scriptsize] at (.88,1.28){$A=\{1,2\}$};\node[font=\scriptsize] at (2.53,-1.00){cut vertex};
\end{tikzpicture}
\caption{One pair of missing leaf announcements, $(1,2)$ and $(8,7)$, forces $4!=24$ Hamilton paths in $K_8$. Inside this host every path from $1$ to $8$ must reach vertex $3$ immediately after $2$, so only the order of $4,5,6$ is free. The host covers $3!=6$ of the $24$ paths. The same count with side sizes $a,b$ gives $(a-2)!(b-2)!$ paths per compatible pair.}\label{fig:path-capacity}
\end{figure}

For the reverse inequality, give each undirected edge $e$ weight
$w_e\in\{0,1,2\}$, its number of absent directions. Let $B$ be the
unsigned vertex--edge incidence matrix of $K_n$ and write $\|\cdot\|$
for the Euclidean norm. Counting ordered pairs of arcs gives
\[
       2D=t^2-\|Bw\|^2+\|w\|^2.
\]
Indeed, $\|Bw\|^2$ counts each incident ordered pair once and each
pair on the same underlying edge twice. Since $BB^{\mathsf T}=(n-2)I+J$,
the squared operator norm on the subspace of edge vectors of sum zero
is $n-2$. Subtract the mean $t/\binom n2$ from each edge weight to get
\[
 \|Bw\|^2\le\frac{4t^2}{n}+
       (n-2)\left(\|w\|^2-\frac{t^2}{\binom n2}\right).
\]
Using $\|w\|^2\le2t$ yields $2D\ge (n-3)tT/(n-1)$. Comparison with
the path count, since $tT>0$, now requires
$(n-3)(n-4)\le4(n-1)$, which fails for $n\ge10$.

For $n=3$ each host contains just one of the three trees. On four
vertices every maximal host is a leaf host. At most six arcs may be
omitted: their underlying edges lie in a star or a triangle, and
the star needs an inward arc. Six omissions are possible by omitting
both orientations of one triangle. The two end edges of a Hamilton path are disjoint, so at least one lies outside the triangle. Every spanning star also has a leaf arc outside it.
The path count at the smaller orders uses both end arcs.

\paragraph{Orders five through nine.} Let $F$ be the simple graph of edges on which at least one oriented leaf announcement is absent, and write $s=|E(F)|$. Select one absent direction on each edge of $F$. Each disjoint pair in $F$ now specifies $(n-4)!$ Hamilton paths with the two selected end arcs. Write $d(F)$ for the number of disjoint pairs. A nonleaf host with sides $A,B$ of sizes $a,b$ beyond its cut vertex covers exactly
\begin{equation}\label{eq:single-orientation-capacity}
                 e_F(A)e_F(B)(a-2)!(b-2)!
\end{equation}
of these paths. Here $e_F(A)$ counts the edges internal to $A$: orient the path from $A$ towards $B$, fix its two end arcs, and order the remaining vertices on each side. The capacity is at most $a!b!/4$.

For $n=6,8$ we use the elementary bound
\begin{equation}\label{eq:small-disjoint-pairs}
            d(F)\ge (n-3)(s-n+1).
\end{equation}
To prove it, for $i<j$ replace each edge $jy$ by $iy$ whenever $y\ne i$ and $iy$ is absent, doing all these replacements together. If $i,j$ have $u,v$ exclusive neighbours, this shift increases $\sum_x\binom{\deg x}{2}$ by $uv$ and therefore does not increase $d(F)$. The sum of vertex labels over all edges decreases at every nonempty shift. At termination the smallest vertex is adjacent to all other nonisolated vertices. When all $n$ vertices are used, every edge outside its star is disjoint from $n-3$ star edges. With an isolate at $n=6$, work inside $K_5$: deleting a missing edge removes at most three of its fifteen disjoint pairs, giving $d(F)\ge15-3(10-s)$. With an isolate at $n=8$, view $F$ on seven vertices and apply the six-vertex result to each vertex deletion. Each pair survives three deletions and each edge survives five, so $3d(F)\ge3(5s-35)$.

For $n=6$ each nonleaf host has capacity at most three. If $k$ denotes the number of nonleaf hosts, then $3k\ge2d(F)\ge6(s-5)$. At most $2s$ leaf arcs are absent, so every cover has at least $30-2s+k\ge20$ hosts. Equality is attained at a fixed vertex $z$ by all ten oriented leaf arcs incident with $z$ and all ten $2+3$ splits at $z$. A tree missed by the first ten has $z$ internal and no leaf adjacent to $z$. Its components after deleting $z$ thus have sizes two and three.

On five vertices fix $z$. Its eight incident oriented arcs and the three $2+2$ splits at $z$ cover all trees by the same component argument. A leaf host contains six of the sixty Hamilton paths and a $2+2$ host contains four. Ten hosts could cover all paths only if every one were a leaf host, whereas $L_5=13$. Thus $M_5=11$. For $7\le n\le9$ the stronger result below proves the lower bound and identifies all families achieving it.

\end{proof}

The number $M_{p+1}$ measures the size of a dictionary for one tree within the fixed-operator model. Corollary~\ref{th:unmarked-preview} gives an upper bound on the number of rounds requiring advance information.

\begin{proposition}[Minimum covers by cut-vertex graphs]\label{prop:cover-classification}
For $n\ge7$, consider a cover by at most $L_n=n^2-3n+3$ cut-vertex graphs. It has exactly $L_n$ members. After each is enlarged to two cliques meeting at a cut vertex, there is a vertex $z$ such that this cover consists of all $(n-1)(n-2)$ oriented leaf hosts whose two named vertices avoid $z$, together with one host containing the spanning star centred at $z$. Every such collection covers all trees.
\end{proposition}
\begin{proof}
Write $t$ for the number of omitted oriented arcs, $k$ for the number of nonleaf hosts and $D$ for the number of disjoint omitted pairs. After enlargement discard duplicates and add maximal hosts if necessary until the family has $L_n$ members. We will prove that every cover of that size has the stated form. Each such family is irredundant: the spanning star requires the last host, and the Hamilton path $x,y,\ldots,z$ requires the leaf host $(x,y)$ whenever $x,y\ne z$. Indeed its other leaf is $z$, and a Hamilton path ending at $z$ cannot lie in a host that splits at $z$. The padding therefore added no member. At size $L_n$ we have $t=2n-3+k$. Suppose $D>0$. The $(n-4)!$ Hamilton paths with a fixed such pair must be covered by nonleaf hosts. In a host with sides $a,b\ge2$, their two leaf edges must be internal to opposite sides. The host covers at most $(a-2)!(b-2)!\le(n-5)!$ of the paths, hence $k\ge n-4$.

\smallskip\noindent\emph{Ten or more vertices.} Suppose $n\ge10$. Only hosts with an omitted arc on each side contribute. For each of them at most $t-1$ omitted arcs can lie on the larger side. The path count from Theorem~\ref{th:disclosure} therefore sharpens to $D\le2k(t-1)/(n-4)$, whereas the incidence estimate gives $2D\ge(n-3)t(k-1)/(n-1)$. Thus
\[
 \frac{(n-3)(n-4)}{4(n-1)}
 \le\frac{k(t-1)}{(k-1)t}
 =1+\frac{2n-3}{(k-1)t}.
\]
The left side is at least $7/6$. Since $k-1\ge5$ and $t\ge3n-7$, the right side is at most $1+3/20<7/6$.

\smallskip\noindent\emph{Nine vertices.} For $n=9$ we first show $D\ge12(t-16)$. For a simple graph with $s$ edges, $d(F)\ge6(s-8)$. Indeed, when $s\ge15$, summing the eight-vertex bound over the nine vertex deletions gives $d(F)\ge7s-63$. For $s\le14$ shift as in~\eqref{eq:small-disjoint-pairs}. A dominating vertex gives the result. With an isolate the eight-vertex bound suffices up to $s=13$. At $s=14$, on eight used vertices the seven edges outside the dominating star cannot be pairwise intersecting, so they add at least one pair to $35$. On seven used vertices the analogous count gives $4\cdot8+3(8-5)=41$ by the six-vertex bound. On six used vertices $K_6$ is missing just one of its fifteen edges and gives $45-6=39$ pairs. This proves the simple-graph estimate in all cases.

For weights $0\le w_e\le2$ of fixed sum, $D=\sum_{e\cap f=\varnothing}w_ew_f$ (unordered pairs) is concave along every transfer between two coordinates. Its minimum occurs with at most one coordinate strictly between zero and two. At even $t$ the minimum is therefore realized by twice an edge indicator, so $D\ge4\cdot6(t/2-8)$. At odd $t$ interpolate the two even endpoints of the exceptional coordinate. This gives $D\ge12(t-16)$.

Measure each host's capacity in units of $5!$ Hamilton paths. Write $w(A)$ for the number of omitted arcs internal to a side $A$. The capacity of a host with sides $A,B$ is
\[
 c(A,B)=w(A)w(B)\frac{(|A|-2)!(|B|-2)!}{5!}.
\]
These capacities sum to at least $D$. The largest possible capacities are $12,6,24/5$ for side sizes $2+6$, $3+5$, $4+4$, respectively. For a $2+6$ host, $w(A)\le2$ and $w(B)\le t-w(A)$, hence $c(A,B)\le 2(t-2)/5$. This bound also exceeds the two other maxima since $t=15+k\ge20$. Consequently
\[
 12(k-1)\le D\le 2k(t-2)/5,
 \qquad (k-2)(k-15)\ge0.
\]
Thus $k\ge15$. The incidence estimate $2D\ge3t(k-1)/4$, together with $D\le12k$, gives $t\le34$. The total deficit $\sum(12-c(A,B))$ is at most $12$, so at most two hosts have a split other than $2+6$.

For a six-vertex side $B$ put $\delta(B)=30-w(B)$. Its host has deficit at least $2\delta(B)/5$. Distinct six-vertex sides share at most twenty directed arcs, so $\delta(B)+\delta(B')\ge40-t\ge6$. A fixed $B$ occurs in at most three hosts, one per possible cut vertex. Choose twelve of the at least thirteen $2+6$ hosts, grouping identical six-vertex sides consecutively. Pair each of the first six with the host six places later. Each pair has distinct six-vertex sides, so their deficits sum to at least $6\cdot(2/5)\cdot6>12$. This contradicts the deficit bound.

\smallskip\noindent\emph{Seven vertices.} Consider a cover by at most $31$ maximal hosts. Use the support $F$ and the selected orientations of \eqref{eq:single-orientation-capacity}. Put $s=|E(F)|$ and $d=d(F)$. At most $2s$ leaf directions are absent, so $k\le2s-11$. The capacities at a $2+4$ and a $3+3$ split are at most twelve and nine. Each disjoint pair accounts for six paths, so
\[
       d\le 2k\le4(s-6)+2,\qquad d\ge s(s-6)/3,
\]
where the second bound is the incidence-matrix inequality at weights $2\mathbf1_{E(F)}$. In particular $s\le12$.

Suppose $F$ contains a four-clique $A$ and a disjoint edge $B$. Those seven edges have nine disjoint pairs, giving initial excess $d-4(s-6)=5$. Each of the $h$ further edges from $A$ to $B$ is disjoint from three base edges. Every edge through the remaining vertex $z$ is disjoint from at least four. Hence $h-d_H\ge3$, where $d_H$ counts disjoint pairs within the $h$ cross edges. If both endpoints of $B$ have positive cross degrees $\alpha\ge\beta$, then $d_H\ge\beta(\alpha-1)$ and $h-d_H\le2$. Thus the cross edges form a star with centre $b\in B$ and $h=3$ or $4$. The excess on these edges and the base is $5-h$. Each possible edge from $z$ to $A$ creates at least four base pairs and $h-1$ further pairs with cross edges. An edge from $z$ to $B$ creates six base pairs. Either would raise the excess above two, so $z$ is isolated. Only $A$ and $B$ give a host of capacity twelve: every other four-clique contains $b$, and its complement is independent. The other hosts have capacity at most ten. Yet $5-h\ge1$ gives $6d\ge12(2s-11)-6$, whereas these hosts cover at most $10(2s-11)+2$ paths. This is impossible since $s\ge10$.

Without a disjoint four-clique and edge, each capacity is at most ten. Thus $d\le5(2s-11)/3$, which with the spectral inequality gives $s\le10$: at $s=11$ equality would give $d=55/3$. For clarity, the bounds on the possible supports in the four remaining cases are recorded below. A star means the set of edges incident with a vertex of maximum degree $\Delta$.
\begin{center}
\begin{tabular}{ccl}
\toprule
$s$&Upper bound for $d$&Necessary form of $F$\\
\midrule
7&5&A six-edge star and one further edge\\
8&8&A six-edge star and two intersecting further edges\\
9&11&No graph\\
10&15&A five-clique and two isolates\\
\bottomrule
\end{tabular}
\end{center}
Indeed for $\Delta\le3$, $d\ge\binom{s}{2}-2s$. For $\Delta\ge4$ the pairs across the star give $d\ge(\Delta-2)(s-\Delta)$. At $(s,\Delta)=(8,4),(10,5)$ equality would require $\Delta$ pairwise-intersecting edges among $\Delta$ neighbours, which is impossible. At $(9,4)$ the five outside edges have at least two disjoint pairs: an intersecting subfamily of four would be a star, and the fifth edge misses at least two of its edges since its centre already has degree four. If every intersecting subfamily has size at most three, deleting one endpoint per disjoint pair gives the same bound. At $(10,4)$ the formula $d=45-\sum_v\binom{\deg v}{2}\ge45-\tfrac32\sum_v\deg v=15$ forces all nonisolated vertices to have degree four. These observations give the table.

For a six-edge star plus one or two further edges the largest host capacities are respectively six and eight. On the side avoiding the centre only further edges can occur. If the two-vertex side has such an edge then the four-vertex side has at most three star edges and at most one remaining edge. A $3+3$ split has capacity at most three or six, respectively. The required $6d$ is at least $24$ or $48$, while the $k$ hosts cover at most $3\cdot6$ or $5\cdot8$. On a five-clique a $2+4$ host has capacity at most six and a $3+3$ host at most three, again insufficient since $6d=90$ and $k\le9$.

It follows that $s\le6$ and $k\le1$. If two edges of $F$ were disjoint, they would require six paths, of which one nonleaf host covers at most two for this particular pair. Thus $F$ is pairwise intersecting. At least eleven orientations are absent, so $s=6$ and $F$ is a star. Every oriented leaf host avoiding its centre is present, and one further host must cover the spanning star at the centre. This proves $M_7=31$ and describes all the extremal families.

\smallskip\noindent\emph{Eight vertices.} Consider a cover by at most $43$ maximal hosts. With the notation of \eqref{eq:single-orientation-capacity} we have $k\le2s-13$. The capacities are at most $60$ for a $2+5$ split and $36$ for a $3+4$ split, so $24d(F)\le60k$ gives $d(F)-5(s-7)\le2$. A disjoint five-clique and edge already give excess $25-5(11-7)=5$, and each additional edge is disjoint from at least six of these eleven edges. Such a pair cannot occur in $F$. The largest $2+5$ capacity is therefore at most $54$. By \eqref{eq:small-disjoint-pairs},
\[
             120(s-7)\le24d(F)\le54(2s-13),
\]
so $s\le11$.

If $s=8,9,10,11$, the respective upper bounds for $d(F)$ are $6,11,15,20$. Each possibility forces a seven-edge star with $h=s-7$ further edges, apart from two exceptional graphs: a five-clique at $s=10$, and, at $s=11$, two adjacent vertices each joined to the same five other vertices. To see this, let $\Delta\le6$ be the maximum degree and count pairs across a maximum star, as in the seven-vertex calculation. For $\Delta=6$ the bound $4(s-6)$ suffices except at $s=11$, where equality forces the five other edges to be a star on the six neighbours. For $\Delta=5$ the bound $3(s-5)$ suffices through $s=9$. At $s=10$ equality would require five pairwise-intersecting edges on five neighbours. At $s=11$ one also counts pairs within the six outside edges. These contribute at least three: an outside maximum degree of five or four gives at least three or four pairs across its own star, and at degree at most three the degree sum gives at least $\binom62-12=3$. For $\Delta\le4$ and $s=10,11$ use $d(F)\ge\binom{s}{2}-3s$ with equality only if every nonisolated vertex has degree four. For $s=8,9$ and $\Delta=4$ use $2(s-4)$ pairs across the star, and at $s=9$ add the two pairs among the five outside edges as above. At $\Delta\le3$ the bound $\binom{s}{2}-2s$ suffices.

For the star with $1\le h\le4$ further edges, the capacity of a $2+5$ host is at most $6(h+3)$: if the two-side edge avoids the centre, at most four star edges and $h-1$ further edges occur on the other side. If it contains the centre, only further edges can occur there. For a $3+4$ host the bound is $\min(36,12h)\le6(h+3)$, since the side avoiding the centre has at most $h$ edges. But $6(h+3)(2h+1)<120h\le24d(F)$ for $1\le h\le4$. In the five-clique a $2+5$ host has capacity at most $18$, and in the two-centre graph it has capacity at most $24$ since both sides must contain a centre. The bound $36$ for the other type then gives at most $7\cdot36$ or $9\cdot36$ paths, below $24d(F)$ in both cases.

We conclude $s\le7$, $k\le1$. A disjoint pair of edges in $F$ would require twenty-four paths. One nonleaf host contains at most six with these fixed end arcs. Thus $F$ is pairwise intersecting, and the at least thirteen missing directions force it to be a seven-edge star. All forty-two oriented leaf hosts avoiding its centre are present, as is one host containing the spanning star there. Hence $M_8=43$ and this is the unique form of an extremal family.

We have proved $D=0$. Since $t\ge2n-3>6$, the pairwise intersecting omitted arcs lie in a star about some vertex $z$. All leaf hosts on pairs avoiding $z$ therefore occur. These hosts cover every tree except the spanning star at $z$, and the one remaining host covers that star.
\end{proof}

\begin{proposition}[The covers on at most six vertices]\label{prop:small-minimizers}
On three vertices the unique minimum cover consists of the three paths.
For $n=4,5,6$ choose one vertex $z$. The unique minimum cover with this
centre consists of all oriented leaf hosts on pairs incident with $z$ and
all nonleaf hosts split at $z$. There are respectively $4,5,6$ labelled
minimum covers in these orders.
\end{proposition}
\begin{proof}
Write $G$ for the simple graph of underlying omitted arcs, $m=|E(G)|$, and
$d(G)$ for the number of its unordered disjoint edge pairs. At order four the
six omitted arcs must be the two orientations of a triangle: omitting all
orientations of a star would leave its spanning star uncovered.

At order five, $k=t-9$ and each leaf host contains six Hamilton paths and
each nonleaf host contains four. Counting all sixty
paths gives $60\le6(20-t)+4k$, hence $k\le3$. Each disjoint pair of omitted
edges needs its unique $2+2$ host, so $d(G)\le k$. Five edges contain at
least two disjoint pairs: given $ab,cd$, any three other edges that meet
both include disjoint edges among $ac,ad,bc,bd$. This excludes $k=1$, for
which $t=10$. In $K_5$ every edge has three disjoint partners, so
\[
        d(G)=3(m-5)+d(K_5-G).
\]
This excludes $k=2$, which requires $m\ge6$. At $k=3$ it forces $m=6$
and $d(K_5-G)=0$. The four edges of $K_5-G$ form a star, and the
support $G$ is the complementary $K_4$. Every edge of $G$ is doubled and
all three $2+2$ hosts are forced. A leaf-only list is larger.

At order six the twenty hosts give $k=t-10$. The selected-orientation count in Theorem~\ref{th:disclosure} gives $3k\ge2d(G)\ge6(m-5)$. Since $t\le2m$, equality holds throughout:
\[
       t=2m,\qquad d(G)=3(m-5),\qquad k=2m-10 .
\]
Every omitted edge therefore loses both orientations, and every nonleaf host attains its full capacity. In particular its disjoint $K_2$ and $K_3$ are contained in $G$. A leaf-only cover requires $21$ hosts, so $k>0$.
Equality in the six-vertex bound implies that the neighbourhoods of any
two vertices, with these two vertices removed, are nested: otherwise their
compression strictly decreases $d(G)$. Let $v$ have maximum degree.
If a nonneighbour $u$ has a neighbour $w$, comparing $u$ to $v$ forces $vw$,
and comparing $w$ to $v$ then forces $vu$. Thus $v$ is universal or $G$ has
an isolated vertex.

If $v$ is universal, deletion gives $d(G-v)=0$. If its remaining edges lie
in a star, every triangle of $G$ meets every edge, which prevents a $2+3$
host. If the remaining edges form a triangle, only its two disjoint edges at
$v$ can partner it in such a host, giving at most two of the required
$k=6$. If $z$ is isolated, write $F$ for the complement of $G-z$ in $K_5$.
The five-vertex formula shows that $d(F)=0$. All allowable $2+3$ hosts have
separator $z$ and must split every edge of $F$ across their two sides. A
triangle admits no such split. If $F$ is a star of $f=1,2,3,4$ edges, the
numbers of possible splits are $6,3,1,0$, respectively, whereas
$k=10-2f$. Thus $F$ is empty. All ten $2+3$ hosts at $z$ must occur.

The displayed covers do cover all trees, by the constructions in
Theorem~\ref{th:disclosure}. At orders $4,5,6$ the sum of the Hamilton-path
counts of their hosts equals $n!/2$. Each of these paths belongs to a unique
host, and each edge of a host lies on one of its Hamilton paths. Thus all
host edges remain necessary before enlargement. On three vertices each host
is itself one of the three paths.
\end{proof}

\subsection{The individual graphs and linear operators}
\begin{theorem}[All minimum covers]\label{th:original-hosts}
For $n\ge7$ every minimum cover of the spanning trees of $K_n$ by connected graphs with a cut vertex has the following form. Choose a vertex $z$ and a graph $H$ that contains the spanning star at $z$ and for which $H-z$ is disconnected. Include $H$. For each ordered pair of distinct vertices $x,y\ne z$, include the graph obtained from $K_n-x$ by adjoining $x$ with sole neighbour $y$. Its edge $yz$ may be deleted whenever $xy\in E(H)$. Each permitted deletion can be chosen independently.
\end{theorem}
\begin{proof}
Enlarge the hosts and apply Proposition~\ref{prop:cover-classification}. Only the remaining host $H$ can contain the spanning star at $z$, so $H$ itself contains it. Deleting any other vertex leaves that star connected, hence $H-z$ is disconnected.

Fix a leaf host indexed by $(x,y)$ and let $R$ be the vertices other than $x,y,z$. Every Hamilton path
\[
                    x,\ y,\ \pi(R),\ z
\]
with $\pi(R)$ an ordering of $R$ must lie in this host. Its other leaf is $z$, and a Hamilton path ending at $z$ cannot traverse the components of $H-z$. As $\pi$ varies, these paths use every edge of the maximal leaf host except $yz$. If $yz$ is deleted, replace $zx$ by $xy$ in the spanning star at $z$. Its only leaf edge avoiding $z$ is $(x,y)$. The tree must therefore belong to $H$, so $xy\in E(H)$.

Conversely, root a tree at $z$. If a leaf $x$ has distance at least three, its parent $y$ is not adjacent to $z$ in the tree. The $(x,y)$ host accepts it with either choice for $yz$. If every vertex has distance at most two, each edge outside the star joins a leaf $x$ to its parent $y$. If any such edge $xy$ is missing from $H$, the $(x,y)$ host retains $yz$ and accepts the tree. Otherwise every edge belongs to $H$.
\end{proof}

The same description counts the minimum covers of a labelled vertex set.
The vertex $z$ has degree greater than one in every host, whereas each
$x\ne z$ occurs as the sole leaf of some host. Thus $z$ is unique,
and $H$ is determined by the spanning star at $z$. Each edge $xy$ of $H-z$
permits two independent deletions, one for each ordering of $x,y$. The
number of minimum covers by cut-vertex graphs is consequently
\[
              n\sum_{G\text{ disconnected on }[n-1]}4^{|E(G)|}.
\]
If all the hosts are inclusion-maximal among connected graphs with a cut
vertex, $H-z$ consists of two nonempty cliques. In this case the count is
$n(2^{n-2}-1)$.

\begin{corollary}[Minimum alphabets of linear operators]\label{cor:operator-alphabets}
Let $p\ge7$ be prime, $n=p+1$, and $K$ a field of characteristic $p$.
Every minimum alphabet of nonzero-trace operators for spanning trees on
$[n]$ has a unique vertex $z$. For each ordered pair $x,y\ne z$ with
$x\ne y$, the alphabet contains an operator
\[
                 aI+bP_{xy},\qquad a\in K,\quad b\in K^\times,
\]
where $P_{xy}$ projects onto the edge $xy$ along the edge span on
$[n]\setminus\{x\}$. The remaining operator is diagonal in the edge basis
of the star at $z$, with any diagonal entries of nonzero sum.
Every such choice gives a minimum alphabet. Figure~\ref{fig:host-eigenvalues} illustrates the test for the remaining operator.
On a labelled vertex set, the number of minimum alphabets with distinct
families of admissible trees is
\[
 (p+1)(B_p-2)\quad\text{for }K=\mathbb F_p,\qquad
 (p+1)(B_p-1)\quad\text{for }K\supsetneq\mathbb F_p,
\]
where $B_p$ is the number of set partitions of a $p$-element set.
\end{corollary}
\begin{proof}
Take as each operator's host the union of the trees for which it is diagonal.
By Theorem~\ref{th:original-hosts}, the host indexed by $(x,y)$ contains the
clique on $[n]\setminus\{x\}$ with at most the edge $yz$ removed. The latter
graph is $2$-connected. Its edge vectors therefore have a common eigenvalue
by the cycle argument in Theorem~\ref{th:disclosure}. They span a
hyperplane complementary to $xy$, giving $aI+bP_{xy}$ with trace $b$.
The remaining operator accepts the entire $z$-star. In its basis
$u_i=e_i-e_z$ write $Tu_i=\lambda_i u_i$. The edge $ij$ is an eigenvector
precisely when $\lambda_i=\lambda_j$, since its vector is $u_i-u_j$.
Hence the admissible trees determine the partition of $[n]\setminus\{z\}$
into eigenspaces on the star edges: replacing $zi$ by $ij$ in the star
tests whether $i,j$ are in the same block. Conversely these operators
cover every tree by Theorem~\ref{th:original-hosts}.

In the leaf hosts, $x$ is the unique vertex of degree one. Every $x\ne z$
occurs in this manner and $z$ has degree greater than one in every host,
so $z$ is uniquely determined. A one-block partition has trace zero.
For a partition with $2\le r<p$ blocks, two block sizes differ, since their
sum is the prime $p$. Assign distinct scalars to the $r$ blocks. Interchanging
the values on unequal-sized blocks changes the trace by a nonzero amount,
so either assignment or its interchange realizes the partition. For the
partition into singletons the eigenvalues over $\mathbb F_p$ would use the
whole field, whose sum is zero. Over a proper extension replace one of these
$p$ eigenvalues by an element outside $\mathbb F_p$. This accounts for
every partition with nonzero trace.
\end{proof}

\begin{figure}[htbp]
\centering
\begingroup
\definecolor{hubblue}{RGB}{29,66,105}
\definecolor{hubgreen}{RGB}{11,98,85}
\definecolor{hubochre}{RGB}{143,72,15}
\begin{tikzpicture}[x=1cm,y=1cm,
 hv/.style={circle,draw=black!68,fill=white,inner sep=1.7pt,font=\footnotesize},
 hn/.style={anchor=west,font=\footnotesize},
 hh/.style={anchor=west,font=\small\bfseries,text=hubblue}]
\node[hh] at (0,.04) {The star operator in $\mathbb F_7$};
\coordinate (z) at (1.73,-2.11);
\coordinate (1) at (.82,-.99);
\coordinate (2) at (1.49,-.65);
\coordinate (3) at (2.16,-1.00);
\coordinate (4) at (3.00,-1.92);
\coordinate (5) at (2.94,-2.79);
\coordinate (6) at (1.02,-3.37);
\coordinate (7) at (.47,-2.70);
\foreach \i in {1,...,7} {\draw[black!52] (z)--(\i);}
\draw[hubgreen,line width=1.05pt] (1)--(2)--(3)--cycle;
\draw[hubgreen,line width=1.05pt] (4)--(5) (6)--(7);
\foreach \i in {1,...,7}{\node[hv] at (\i){$\i$};}
\node[hv,draw=hubblue,fill=hubblue!12] at (z){$z$};
\node[hn] at (0,-3.97) {$\lambda=(0,0,0,1,1,2,2),\quad\operatorname{tr}T=6$.};
\draw[black!25] (5.05,.14)--(5.05,-4.15);
\begin{scope}[xshift=5.39cm]
\node[hh] at (0,.04) {One edge tests a pair of star eigenvalues};
\node[hn] at (0,-.56) {$S_{xy}=\operatorname{Star}(z)-zx+xy$};
\node[hn] at (0,-1.14) {$u_x-u_y$ is an eigenvector $\Longleftrightarrow\lambda_x=\lambda_y$.};
\node[hn] at (0,-1.83) {Moved leaf};
\node[hn] at (1.96,-1.83) {$S_{xy}\subset H$};
\node[hn] at (3.73,-1.83) {edge $yz$ in host $(x,y)$};
\draw[black!35] (0,-2.06)--(7.50,-2.06);
\node[hn] at (0,-2.40) {$1\to2$};
\node[hn,text=hubgreen] at (1.96,-2.40) {yes};
\node[hn] at (3.73,-2.40) {may be deleted};
\node[hn] at (0,-2.99) {$1\to4$};
\node[hn,text=hubochre] at (1.96,-2.99) {no};
\node[hn] at (3.73,-2.99) {must be retained};
\node[hn] at (0,-3.97) {$H-z=K_3\sqcup K_2\sqcup K_2$.};
\end{scope}
\end{tikzpicture}
\endgroup
\caption{The hub and the permitted edge deletions on eight vertices. The seven spokes are the eigenbasis $u_i=e_i-e_z$. The five edges joining equal-eigenvalue pairs complete the operator's host $H$. Reattaching the leaf $x$ to $y$ tests one such pair. If $xy\notin H$ then the $(x,y)$ leaf host must retain $yz$ to cover the reattached star.}\label{fig:host-eigenvalues}
\end{figure}

For $p=2,3,5$, Proposition~\ref{prop:small-minimizers} gives respectively $1,4,6$ minimum alphabets up to equality of their families of admissible trees on the labelled vertex set. Every host is a pair of cliques meeting at a cut vertex. Its operators act by two distinct scalars on the complementary edge spans of the cliques. Indeed the cycle argument makes the eigenvalue constant on each clique, and the two ranks are $a,p-a$, so the trace is $a(\lambda_1-\lambda_2)\ne0$. An edge joining different sides has nonzero components in both eigenspaces. This recovers precisely the indicated host for every choice of distinct scalars.

\subsection{Joint announcements}

A single announcement can encode a tuple of certificates for several
trees. The limiting number of messages per tree, in the multiplicative sense below, is $\binom n2$. Let $N_h$ denote the least size of a
list of $h$-tuples of fixed-operator announcements that covers every
ordered list of $h$ trees. All $h$ certificates are decoded before
the corresponding rows are placed. For $h=p-3$, such a message may
specify the certificates for trees $3,\ldots,p-1$ together.

\begin{lemma}[Products of finite covers]\label{lem:host-powers}
Let $\mathcal H$ be a finite cover of a finite nonempty set $\mathcal B$, with fractional covering number $\tau^*$. Let $N_h$ be the number of members of $\mathcal H^h$ in a smallest cover of $\mathcal B^h$. Then
\[
 (\tau^*)^h\le N_h\le\left\lceil(\tau^*)^h(1+h\log|\mathcal B|)\right\rceil,
 \qquad \lim_{h\to\infty}N_h^{1/h}=\tau^*.
\]
For one random host tuple chosen before the input tuple, the greatest worst-case probability of covering it is $(\tau^*)^{-h}$.
\end{lemma}
\begin{proof}
Fractional covering weights $w_H$ and dual packing weights both tensor, so the fractional optimum on $h$ coordinates is $(\tau^*)^h$. Sampling each host coordinate with probabilities $w_H/\tau^*$ covers a fixed input tuple with probability at least $(\tau^*)^{-h}$, and the dual packing gives the matching upper bound. The probability of missing some tuple in $t$ independent samples is at most $|\mathcal B|^h\exp(-t/(\tau^*)^h)$, which proves the integer bound.
\end{proof}
\begin{proposition}[The optimal fractional cover]\label{prop:fractional-advice}
Let $n\ge5$ and $C=\binom n2$. Among the maximal cut-vertex hosts,
the unique minimum fractional cover of all $h$-tuples of trees gives
weight $2^{-h}$ to each tuple of oriented leaf hosts. Its total weight
is $C^h$. For integral covers,
\[
 N_{h+k}\ge C^kN_h\quad(h,k\ge1),\qquad
 N_h\ge C^{h-2}(C M_n+1)\quad(h\ge2).
\]
\end{proposition}
\begin{proof}
A fractional cover assigns nonnegative weights to host tuples so
that the weights covering each tree tuple sum to at least one.
Every tree has at least two leaves, giving the asserted feasible
weight. Against a uniform Hamilton path, a host with sides $a,b$
has probability $2a!b!/n!\le1/C$, with equality precisely for leaf
hosts. Testing against independent uniform paths therefore forces
total weight at least $C^h$. At equality all positive weights are on
leaf tuples and every path tuple has coverage exactly one.

Index the columns of a matrix $A$ by directed arcs and its rows by
Hamilton paths. Each row indicates the two oriented leaf arcs of
that path. Every pair of arcs on disjoint edges occurs. A vector in
$\ker A$ has opposite values on any two such arcs. Two orientations
of the same edge have the same value by comparison with any disjoint
edge. The graph on unordered edges with adjacency given by
disjointness is connected: two distinct intersecting edges have a
common disjoint edge. It contains the odd cycle with consecutive
edges $12,34,15,23,45$. Hence $A$ has full column rank over
$\mathbb R$, as does $A^{\otimes h}$. The equality constraints on
path tuples determine the weights uniquely.

Finally fix $k$ Hamilton paths in a cover of $h+k$ coordinates.
At least $N_h$ compatible host tuples are required to cover the
remaining coordinates. Averaging over the $k$ paths proves the
first inequality. If $N_2=CM_n$, equality in the averaging proof in
both coordinates forces every host in the cover to be a leaf host.
For each first path, exactly $M_n$ host pairs are compatible. The
integer vector of first-coordinate multiplicities $b$ therefore
solves $Ab=M_n\mathbf1$. Full column rank forces every entry of $b$
to be $M_n/2$. For $n=5$ and for $n\ge7$, $M_n$ is odd. For $n=6$,
the $M_6=20$ compatible second hosts are all leaf hosts, but a
one-tree cover of that kind requires $L_6=21$. Thus
$N_2\ge CM_n+1$, which iterates as stated.
\end{proof}

\begin{corollary}\label{cor:joint-disclosure}
With $C=\binom n2$ one has, for $h\ge1$,
\[
       C^h\le N_h\le
       \left\lceil C^h\bigl(1+h(n-2)\log n\bigr)\right\rceil,
       \qquad \lim_{h\to\infty}N_h^{1/h}=C .
\]
\end{corollary}
\begin{proof}
Proposition~\ref{prop:fractional-advice} gives $\tau^*=C$ for $n\ge5$. At $n=3,4$ the same value follows by assigning weight $1/2$ to each oriented leaf and testing against a uniform Hamilton path: each maximal host covers at most $(n-2)!$ of the $n!/2$ paths. Apply Lemma~\ref{lem:host-powers} with the $n^{n-2}$ spanning trees of $K_n$.
\end{proof}

\subsection{Fixed operators on a represented matroid}\label{sec:matroid-advice}

Let $M$ be a finite matroid of positive rank $r$ represented over $K$, and discard loops. All operators act on the $r$-dimensional span of the representation. Call a set of its bases admissible for a fixed operator if the same endomorphism of nonzero trace is diagonal in all of them. The following description uses only the ranks of connected components of restrictions and the characteristic of $K$.

\begin{proposition}[Fixed operators and spanning restrictions]\label{prop:operator-hosts}
A nonempty set of bases is admissible if and only if the restriction to its union has a connected component of rank nonzero in $K$. In particular, if $\operatorname{char}K$ does not divide $r$ (including characteristic zero), one operator accepts every basis. In characteristic $\ell$ dividing $r$, the minimum number of announcements is the least number of spanning restrictions with a component of rank prime to $\ell$ whose bases cover all bases of $M$.
\end{proposition}
\begin{proof}
All the vectors in the union are eigenvectors. Applying the operator to the unique dependence of a circuit shows that their eigenvalues agree around each circuit, hence on every connected component. The trace is $\sum_C r(C)\lambda_C$. Conversely the component spans form a direct sum. Projection onto any component of rank nonzero in $K$ has nonzero trace and is diagonal in all bases of the restriction. For a rank invertible in $K$, take the identity on the whole space.
\end{proof}

Apply Lemma~\ref{lem:host-powers} to the bases and their admissible restrictions. For $U_{r,N}$ in characteristic $\ell\mid r$, each admissible spanning restriction consists of a single basis, since every restriction on more than $r$ points is connected. Thus $N_h=\binom{N}{r}^{h}$. For a basis-transitive matroid, take all admissible spanning restrictions and let $b_{\max}$ be the largest number of bases in one. Then $\tau^*=|\mathcal B|/b_{\max}$: the uniform basis gives the lower bound, and averaging the orbit of a maximizing restriction gives equality. Proposition~\ref{prop:operator-hosts} ensures that matroid automorphisms preserve admissibility, whether or not an automorphism lifts to the chosen representation.

\begin{corollary}[Projective bases in arbitrary dimension]\label{cor:projective-rate}
For $M=\operatorname{PG}(r-1,q)$ in its native representation over $\mathbb F_q$, with $r\ge2$, if $\operatorname{char}\mathbb F_q\mid r$, then
\[
 \tau^*=\lim_{h\to\infty}N_h^{1/h}
   =\frac{q^{r-1}(q^r-1)}{r(q-1)} .
\]
In all other dimensions one operator suffices.
\end{corollary}
\begin{proof}
The number of unordered projective bases in dimension $d$ is
$b_d=|\mathrm{GL}_d(q)|/((q-1)^d d!)$. A host lies in a union of complementary projective subspaces of dimensions $a$ and $r-a$ as vector spaces: take one nonzero-rank component modulo the characteristic and the sum of the others. Such a union admits $b_a b_{r-a}$ bases. The ratios $b_{d+1}/b_d=q^d(q^{d+1}-1)/((q-1)(d+1))$ strictly increase. Thus $b_a b_{r-a}\le b_1b_{r-1}$, attained by a line and a complementary hyperplane. Basis transitivity gives $b_r/b_{r-1}$ as claimed.
\end{proof}

\vspace*{\fill}\bigskip
\noindent\begin{minipage}{\linewidth}
\textbf{AI-use statement.}
The author developed the original results and main methods. ChatGPT and OpenAI's Codex assisted with proofs, computational checks, literature searches, and language editing. The author verified the arguments and results and takes full responsibility for the manuscript.

\medskip
\noindent Eren Ercan\quad\href{mailto:eren321@gmail.com}{\texttt{eren321@gmail.com}}
\end{minipage}
\end{document}